\documentclass[3p]{elsarticle}
\usepackage[T1]{fontenc}
\usepackage{lmodern}
\usepackage{amsmath,amssymb,amsthm}
\usepackage{array}
\usepackage{booktabs}
\usepackage{graphicx}
\usepackage{epstopdf}
\usepackage{enumitem}
\usepackage{placeins}
\usepackage{rotating}
\usepackage{todonotes}
\usepackage{tikz}
\usepackage{lineno}
\usepackage[colorlinks=true,linkcolor=blue,citecolor=blue,urlcolor=blue,hypertexnames=false]{hyperref}

\newtheorem{theorem}{Theorem}
\newtheorem{proposition}{Proposition}
\newtheorem{lemma}{Lemma}
\newtheorem{corollary}{Corollary}
\theoremstyle{remark}
\newtheorem{remark}{Remark}

\newcommand{\bx}{\mathbf{x}}
\newcommand{\bxi}{\boldsymbol{\xi}}
\newcommand{\bJ}{\mathbf{J}}
\newcommand{\bC}{\mathbf{C}}
\newcommand{\bA}{\mathbf{A}}
\newcommand{\cW}{\mathcal{W}}
\newcommand{\cU}{\mathcal{U}}
\newcommand{\cR}{\mathcal{R}}

\newcommand{\PP}{\mathbb{P}}
\newcommand{\QQ}{\mathbb{Q}}
\newcommand{\YY}{\mathbb{Y}}
\newcommand{\bet}{\boldsymbol{\eta}}
\newcommand{\hT}{\widehat{T}}
\newcommand{\hd}{\hat{\partial}}
\newcommand{\dJ}{\det\bJ}
\allowdisplaybreaks[1]
\journal{Computer Methods in Applied Mechanics and Engineering}

\begin{document}

\begin{frontmatter}

\title{Div-curl-grad compatible CG-DG spaces on mixed unstructured straight and curved isoparametric elements in two and three space dimensions}

\author[UniZH,UniTN,SUSTech]{R. Abgrall}
\ead{remi.abgrall@math.uzh.ch}

\author[UniTN,SUSTech]{M. Dumbser\corref{cor1}}
\ead{michael.dumbser@unitn.it}
\cortext[cor1]{Corresponding author}

\author[Inria]{M. Ricchiuto}
\ead{mario.ricchiuto@inria.fr} 

\address[UniZH]{Institute of Mathematics, University of Z{\"u}rich, Winterthurerstrasse 190, CH-8057 Z{\"u}rich, Switzerland}
\address[UniTN]{Laboratory of Applied Mathematics, DICAM, University of Trento, via Mesiano 77, 38123 Trento, Italy}
\address[SUSTech]{Department of Mathematics, Southern University of Science and Technology, \\ Xueyuan Avenue 1088, 518055 Shenzhen,
Guangdong, China}
\address[Inria]{Inria, Universit{\'e} de Bordeaux, CNRS, Bordeaux INP, IMB UMR 5251, \\ 200 Avenue de la Vieille Tour, 33405 Talence
Cedex, France}

\begin{abstract}
The compatible continuous-discontinuous Galerkin (CG-DG) schemes of Abgrall, Dumbser and Maire \cite{CompatibleDG1} are based on two compatible approximation spaces in which one ansatz space is the one of classical continuous finite elements of degree $N+1$ and the other one is a compatible discontinuous Galerkin finite element space of degree $N$. The schemes fulfill a discrete version of the Schwarz theorem and hence, as a direct consequence, they satisfy discrete analogues of the two vector calculus identities 
$\nabla\times\nabla=0$ and $\nabla\cdot\nabla\times=0$ exactly on unstructured simplex meshes, since the gradient of every function of a continuous finite
element space of degree $N+1$ belongs to an associated discontinuous space of degree $N$. On general straight quadrilaterals and on curved
isoparametric elements a polynomial DG space does not contain this gradient, since the physical gradient contains the inverse of
the Jacobian matrix of the element mapping. 

We show that the DG polynomials of a suitable degree divided by the determinant of the
Jacobian matrix exactly contain the physical gradient of continuous finite elements of degree $N+1$ on straight and curved triangles and quadrilaterals, and that the same holds with
the determinant of the element mapping on tetrahedra, hexahedra, prisms and pyramids in 3D. If the mass matrix and the stiffness tensor of this DG space are computed with
a suitable quadrature formula that satisfies two simple conditions, the primary discrete nabla operator is the exact gradient, and the
discrete Schwarz theorem, and with it the two discrete vector calculus identities, hold exactly also on general elements. Applied element by element to
the coordinate functions, the argument of the discrete Schwarz theorem also yields free-stream preservation on curved elements,
without the need to impose
discrete metric identities. Since the DG space is chosen
element by element, straight and curved elements of all types can be mixed in one mesh. The resulting schemes for linear acoustics,
the vacuum Maxwell equations and the Maxwell-GLM system conserve a discrete total energy exactly and preserve the curl-free and the
divergence-free involutions up to machine precision. This is confirmed by numerical experiments on curved and on mixed straight
and curved meshes in two and three space dimensions, together with numerical convergence studies for smooth solutions, in which the continuous fields converge
with the order $N+2$. Wall and absorbing far-field boundary conditions act only on the continuous field; they keep the involutions
exact and lead to an exact discrete energy balance, as shown by the scattering of a plane wave at a circular cylinder, for which the exact time-harmonic solutions of
acoustics and of the Maxwell equations are reproduced.
\end{abstract}

\begin{keyword}
compatible CG-DG schemes \sep curved isoparametric elements \sep mixed unstructured meshes \sep
discrete vector calculus identities \sep discrete Schwarz theorem \sep free-stream preservation \sep exact energy conservation \sep
Maxwell-GLM system
\end{keyword}

\end{frontmatter}

\section{Introduction}\label{sec:intro}

Many first order hyperbolic systems of continuum physics are endowed with involutions, i.e. with stationary differential
constraints which hold for all times if they hold for the initial data. The velocity field of linear acoustics remains curl-free,
and the magnetic field of the Maxwell equations and of the equations of magnetohydrodynamics (MHD) remains divergence-free. At the
continuous level these properties follow from the identities $\nabla\times\nabla Z=0$ and $\nabla\cdot\nabla\times\mathbf{A}=0$,
which are consequences of the symmetry of second derivatives. A discretization preserves the involutions exactly if its discrete
operators satisfy discrete counterparts of these two identities. The first scheme with this property is the staggered scheme of
Yee \cite{Yee66} for the Maxwell equations, in which the discrete divergence of the magnetic field remains zero if it is zero initially. On unstructured simplex meshes,
compatible continuous-discontinuous Galerkin (CG-DG) schemes with this property were introduced in \cite{CompatibleDG1}; this
paper extends them to general straight and curved elements.

Discrete gradient, curl and divergence operators which satisfy both identities on structured and unstructured meshes are the basis
of the mimetic finite difference methods
\cite{HymanShashkov1997,Shashkov1996,Margolin2000,Lipnikov2014,BeiraoLipnikovManzini2014}. In finite volume schemes for MHD a
divergence-free magnetic field is obtained by constrained transport on staggered meshes
\cite{EvansHawley1988,BalsaraSpicer1999,Balsara2004}, which has been extended to unstructured meshes with multidimensional Riemann
solvers \cite{BalsaraDumbser2015}, to semi-implicit schemes for viscous and resistive MHD
\cite{DumbserBalsaraTavelliFambri2019,Fambri2021} and to computational electrodynamics in material media \cite{BalsaraCED}.
Schemes which preserve curl-free vector fields have been developed later, see e.g.
\cite{MortonRoe2001,JeltschTorrilhon2006,SIGPR,SIST,Dhaouadi2023,BalsaraCurlFree,JungPerrier2024,CurlFreeTwoFluid}. More recently,
spurious vorticity in Eulerian and Lagrangian methods has been analysed in \cite{Sidilkover2025}, a vorticity preserving finite
volume method for linear acoustics on unstructured grids, with fluxes which are conservative around the nodes, has been
constructed in \cite{BarsukowLoubereMaire2025}, and a multidimensional framework for embedding general conservation constraints in
discretizations of hyperbolic systems on arbitrary meshes has been given in \cite{AbgrallMaireRicchiuto2026}.

Compatible discrete operators are also at the heart of Lagrangian hydrodynamics, where the discrete divergence of the velocity has
to be compatible with the motion of the mesh and the total energy has to be conserved. This holds for staggered schemes
\cite{Caramana1998,LoubereMaireRebourcet2016} as well as for cell-centered schemes with nodal solvers
\cite{DespresMazeran2003,DespresMazeran2005,Maire2007,Maire2009,Carre2009,Sambasivan2013,Maire2020}, which have been extended to
hyperelasticity \cite{BoscheriLoubereMaire2022}, to ideal MHD \cite{BoscheriLoubereMaire2024} and to thermodynamically compatible
schemes for gas dynamics and continuum mechanics \cite{BoscheriDumbserMaire2024,BoscheriDumbserLoubereMaire2026}. The nodal fluxes
of these schemes are closely related to genuinely multidimensional Riemann solvers
\cite{BalsaraDumbserAbgrall2014,Balsara2014,BalsaraDumbser2015b,Gallice2022,Delmas2025,DelGrosso2026,GaburroRicchiutoDumbser2026,barsukowetal2026}.

In the finite element context, the Whitney forms \cite{Bossavit1988} and the edge and face elements of N{\'e}d{\'e}lec
\cite{Nedelec1980,Nedelec1986} and of Brezzi, Douglas and Marini \cite{BDM1985} form discrete de Rham complexes, on which
computational electromagnetism is built \cite{Hiptmair2002,Monk2003}. The finite element exterior calculus (FEEC)
\cite{AFW2006,AFW2010} provides the general framework for these complexes; see also
\cite{AlonsoValli2015,BruniBrunoZampa2022,ZampaAlonsoRapetti2023} for finite element potentials and physical degrees of freedom,
\cite{CamposPintoSonnendrucker2016} for Gauss-compatible Galerkin schemes for the time-dependent Maxwell equations, and
\cite{Zampa2024,Fambri2023,WuBai2021,CarlierCamposPintoFambri2025} for structure-preserving schemes for the incompressible MHD
equations, for the Hodge wave equation and for the incompressible Navier-Stokes equations. Discrete de Rham (DDR) complexes of
arbitrary degree on general polygonal and polyhedral meshes have been introduced in
\cite{DiPietroDroniouRapetti2020,DiPietroDroniou2023}, with applications to magnetostatics \cite{DiPietroDroniou2021}, an exterior
calculus framework for polytopal methods \cite{Bonaldi2025} and an extension to manifolds with application to the Maxwell
equations \cite{DroniouHanotOliynyk2025}; virtual element spaces with the same structure are found in
\cite{BeiraoBrezziDassiMariniRusso2018}. High order compatible spaces on mapped geometries are provided by isogeometric discrete
differential forms \cite{BuffaRivasSangalliVazquez2011} and by mimetic spectral element methods
\cite{PalhaGerritsma2014,Hiemstra2014}. In standard conforming FEEC formulations, the consistent mass matrices of the edge and
face spaces couple degrees of freedom across elements, and their inverses are generally nonlocal \cite{LeeWinther2018}. In the
present CG-DG formulation, the mass matrix of the discontinuous fields is block diagonal by element, which permits their local
elimination. The same consideration underlies the conforming/non-conforming Galerkin (Conga) method of \cite{CamposPintoSonnendrucker2016}
and the broken-FEEC schemes of \cite{CarlierCamposPintoFambri2025}, in which the solutions are computed in fully discontinuous spaces with
block-diagonal mass matrices.

Discontinuous Galerkin (DG) methods \cite{CockburnHouShu1990,CockburnShu1998,HesthavenWarburton2002,HesthavenWarburton2008} are
well suited for hyperbolic systems on unstructured meshes, but since their functions jump across the element interfaces the two
vector calculus identities do not carry over to the discrete level in a straightforward way. The involutions are therefore usually
controlled by locally divergence-free bases \cite{CockburnLiShu2004,LiShu2005}, by hyperbolic divergence cleaning
\cite{MunzGLM,Dedner2002}, by globally constraint-preserving DG, $P_NP_M$ and flux reconstruction schemes
\cite{BalsaraKaeppeli,HazraBalsara}, or by locally structure-preserving div-curl operators \cite{BoscheriDimarcoPareschi2023}. DG
schemes which are part of a discrete de Rham complex with a discontinuous space for the velocity have been developed by Perrier
\cite{Perrier2025,Perrier2026} and they satisfy the involutions in a weak form.

Curved elements are needed for the high order approximation of curved boundaries: as shown in \cite{BassiRebay1997}, high order DG
schemes require a high order representation of curved walls. Isoparametric finite elements
\cite{ErgatoudisIronsZienkiewicz1968,CiarletRaviart1972,Lenoir1986} and their counterparts in DG methods on curvilinear meshes
\cite{Kopriva2006,Warburton2013,ChanHewettWarburton2017} are the standard tool for this purpose. The element mapping, however,
destroys the polynomial structure of the spaces: already on straight quadrilaterals which are not parallelograms, the
approximation properties of mapped scalar and vector finite element spaces depend on the reference space in a more complicated way
than on affine elements \cite{ArnoldBoffiFalk2002,ArnoldBoffiFalk2005}. For finite element differential forms on multilinearly
mapped cubes, the standard spaces of forms of the highest degree, which are transformed with the inverse of the Jacobian
determinant like the functions of the DG spaces constructed below, lose one order of accuracy in two and two orders in three
space dimensions unless the reference space is enlarged \cite[Theorem~4 and Section~7.2]{ArnoldBoffiBonizzoni2015}.

The compatible discontinuous Galerkin schemes of \cite{CompatibleDG1} combine a continuous finite element space of degree $N+1$
with a discontinuous space of degree $N$ on straight simplex meshes. The variables are assigned to the two spaces according to
the variational structure of the equations, see also \cite{MaxwellGLM} for the Maxwell-GLM system, and pointwise conservative
CG-DG schemes for nonlinear hyperbolic systems with the same pair of spaces have been introduced in \cite{CompatibleDG2}. The
discrete vector calculus identities of these schemes rest on one property of this pair of spaces: the gradient of every function of the continuous space is contained in the discontinuous one, so
that the primary discrete nabla operator is the exact gradient. On a quadrilateral with straight but not parallel edges, and in
general on curved isoparametric triangles and quadrilaterals, the gradient of a function of the continuous space is no longer a
polynomial, since it contains the inverse of the Jacobian matrix of the element mapping, and a polynomial DG space does not
contain it.

This paper gives the construction of the DG space for these elements and proves that the discrete Schwarz theorem of
\cite{CompatibleDG1}, and with it the two discrete vector calculus identities, remain valid. The results are the following:
\begin{enumerate}
\item The gradient with respect to the physical coordinates $\bx$, called the physical gradient in the following, is a
      polynomial on the reference element divided by the determinant of the Jacobian matrix. The DG space which contains it is
      therefore the space of these polynomials divided by the determinant; its degree depends only on the type of the element,
      see Proposition~\ref{prop:gradient} and Table~\ref{tab:spaces}.
\item The mass matrix and the stiffness tensor of this space are integrals of rational functions, which a Gauss formula does not
      integrate exactly. If both are computed with the same quadrature formula, and if a function of the DG space which vanishes in
      all quadrature points is zero, the primary discrete nabla operator is nevertheless the exact gradient, see
      Proposition~\ref{prop:exact}. If the formula is in addition exact for polynomials of a degree which depends only on $N$, the
      discrete Schwarz theorem holds exactly for all basis functions which vanish on the boundary, and for all basis functions in
      the periodic case, see Theorem~\ref{thm:schwarz}. The reason is that in the antisymmetric combination of derivatives which
      enters the theorem the Jacobian matrix drops out, see Lemma~\ref{lem:jacobian}. The theorem states that the discrete
      counterparts of $\nabla\times\nabla$ and $\nabla\cdot\nabla\times$ vanish; whether the discrete spaces form an exact sequence,
      which also depends on the topology of $\Omega$, is not studied here. Applied element by element to the coordinate functions,
      the argument of the theorem shows that the primary and the dual discrete nabla operators vanish for constants, so that
      the schemes are free-stream preserving on curved elements without the need to impose discrete metric identities, see
      Corollary~\ref{cor:freestream}.
\item The DG space may be chosen element by element according to Table~\ref{tab:spaces}, so that straight and curved triangles
      and quadrilaterals can be used in one mesh.
\item All fields are written in the physical Cartesian components. Since the same scalar DG space is used for every component, it
      contains the gradient of every scalar and the curl of every vector field of the continuous space at the same time. This is
      needed for systems in which a DG field is driven by a discrete curl and by a discrete gradient simultaneously, such as the
      Maxwell-GLM system of \cite{MunzGLM}.
\item In three space dimensions the same construction applies to straight and curved tetrahedra, hexahedra, prisms and pyramids,
      which are all regarded as images of the unit cube in collapsed coordinates, see Section~\ref{sec:3d}. The pyramid has its own
      continuous space, which is conforming with the other three elements. In the antisymmetric combination of derivatives only
      the determinant of the Jacobian matrix drops out, so that the quadrature formula has to account for the geometry of the
      element, see Lemma~\ref{lem:jacobian3d} and Theorem~\ref{thm:schwarz3d}.
\item The compatible schemes of \cite{CompatibleDG1} for linear acoustics, the vacuum Maxwell equations and the Maxwell-GLM
      system carry over to these meshes with the new operators and keep their properties: the discrete total energy is conserved exactly
      and the involutions are preserved up to machine precision, see Section~\ref{sec:schemes}. Wall and absorbing far-field
      boundary conditions act only on the continuous field, so that the involutions hold also in the rows of the basis functions
      on the boundary, once the boundary integral of the field over $\partial\Omega$ is taken into account, see Section~\ref{sec:bc}.
\end{enumerate}
Numerical experiments on curved and on mixed straight and curved meshes in two and three space dimensions, with convergence
studies in which the space-time continuous Galerkin method of \cite{DumbserPerugiaZampa} is used in time, long-time energy conservation and the curl and divergence errors,
the scattering of a plane wave at a circular cylinder with wall and far-field boundary conditions, and a standing wave at a
re-entrant corner of the wall on a graded mesh are reported in Section~\ref{sec:experiments}. The
statements on the spaces are verified at the level of the rounding errors in \ref{sec:numerics} on meshes of straight general
quadrilaterals, of curved quadrilaterals and of curved triangles, and on a hybrid mesh which contains all four element types, and
in \ref{sec:numerics3d} on meshes of straight and curved hexahedra, prisms, pyramids and tetrahedra, including a hybrid mesh of all
four.

The paper is organized as follows. The elements, the continuous space, the physical gradient and the DG space are introduced in
Section~\ref{sec:gradient}, the discrete nabla operators with quadrature in Section~\ref{sec:operators}, and the discrete Schwarz
theorem is proved in Section~\ref{sec:schwarz}. Section~\ref{sec:noncompatible} discusses DG spaces which do not contain the
physical gradient, Section~\ref{sec:3d} extends the construction to three space dimensions, and Section~\ref{sec:schemes} presents
the compatible schemes and the boundary conditions. The numerical experiments follow in Section~\ref{sec:experiments}, and
Section~\ref{sec:conclusions} concludes the paper with an outlook to future work.

\section{Elements, pair of compatible continuous and discontinuous ansatz spaces and their relation to the exact representation of the physical gradient of the continuous space in the DG space}\label{sec:gradient}

Let the domain $\Omega$ be covered by a conforming mesh of triangles and quadrilaterals. Each element $T$ is the image of a
reference element $\hT$, the unit triangle or the unit square with the coordinates $\bxi=(\xi_1,\xi_2)$, under a mapping
$\bx=\bx_T(\bxi)$ whose components belong to $\PP_M(\hT)$ for a triangle and to $\QQ_M(\hT)$ for a quadrilateral, where the
degree $M$ may differ from element to element. Here
$\PP_m(\hT)$ is the space of the polynomials of total degree at most $m$ and $\QQ_m(\hT)$ the space of the polynomials of degree
at most $m$ in each of the two variables. An element with $M=1$ is called straight; this is the affine triangle and the general
quadrilateral with straight edges, whose mapping is bilinear. An element with $M>1$ is called curved, and in the isoparametric
case we have $M=N+1$. The computation of integrals and of the physical derivatives requires the Jacobian matrix of the mapping
and its determinant,
\begin{equation}\label{eq:jac}
J_{i\alpha} = \frac{\partial x_i}{\partial\xi_\alpha}, \qquad
\dJ = \frac{\partial x_1}{\partial\xi_1}\frac{\partial x_2}{\partial\xi_2}-\frac{\partial x_1}{\partial\xi_2}\frac{\partial x_2}{\partial\xi_1} > 0,
\qquad i,\alpha\in\{1,2\},
\end{equation}
and for a function $w$ on $T$ we write $\hat{w}(\bxi)=w(\bx_T(\bxi))$ and $\hd_\alpha=\partial/\partial\xi_\alpha$. The continuous
space of degree $N+1$ is
\begin{equation}\label{eq:W}
\cW_h^{N+1} = \left\{\, w\in C^0(\Omega)\ :\ \hat{w}\in\PP_{N+1}(\hT) \textnormal{ on triangles}, \ \
\hat{w}\in\QQ_{N+1}(\hT) \textnormal{ on quadrilaterals} \,\right\},
\end{equation}
with the nodal basis functions $\psi_r$. The continuity across an edge requires that the two adjacent elements share the nodes of
this edge and that their mappings, restricted to the edge, coincide up to the orientation of the edge parameter, which is the
case if the edge is the interpolation polynomial through the same nodes from both sides; this includes the edges between a
triangle and a quadrilateral and between a straight and a curved element. Since $M\le N+1$ on all elements considered here, the
coordinate functions $x_1$ and $x_2$ belong to $\cW_h^{N+1}$.

Two space dimensions are understood as three space dimensions for fields which do not depend on $x_3$. All vector fields have
three Cartesian components, the gradient, the curl and the divergence are the three-dimensional operators with $\partial_3=0$,
the tensor indices $i$, $j$, $k$ and $m$ run from one to three, and the indices $\alpha$ and $\beta$ of the reference
coordinates from one to two. The Einstein summation convention is used for both kinds of indices, while the sums over
degrees of freedom, elements and quadrature points are written explicitly.

By the chain rule the physical gradient of a function $\psi\in\cW_h^{N+1}$ on the element $T$, i.e. its gradient with respect to
the physical coordinates $\bx$, is
\begin{equation}\label{eq:grad}
\partial_i\psi = \frac{\partial\xi_\alpha}{\partial x_i}\,\hd_\alpha\hat{\psi} = \frac{1}{\dJ}\,C_{i\alpha}\,\hd_\alpha\hat{\psi},
\qquad
\bC = \left( \begin{array}{rr} \partial x_2/\partial\xi_2 & -\partial x_2/\partial\xi_1 \\[1mm]
                               -\partial x_1/\partial\xi_2 & \partial x_1/\partial\xi_1 \end{array} \right),
\end{equation}
for $i\in\{1,2\}$, where $\bC=\dJ\,\bJ^{-T}$ is the matrix of the cofactors of $\bJ$. 

The core idea of the present work is detailed in the proposition and definition below.

\begin{proposition}[Physical gradient]\label{prop:gradient}
Let $\psi\in\cW_h^{N+1}$ and let $T$ be an element whose mapping has the degree $M$. Then the functions $\dJ\,\partial_i\psi$,
$i\in\{1,2\}$, belong to
\begin{equation}\label{eq:R}
\cR(\hT) = \left\{ \begin{array}{l@{\quad}l@{\ \ }l}
   \PP_{N+M-1}(\hT) & \textnormal{if} & T \textnormal{ is a triangle}, \\[1mm]
   \QQ_{N+M}(\hT)   & \textnormal{if} & T \textnormal{ is a quadrilateral}.
   \end{array} \right.
\end{equation}
\end{proposition}

\begin{proof}
By \eqref{eq:grad} the function $\dJ\,\partial_i\psi$ is the sum of the two products $C_{i\alpha}\,\hd_\alpha\hat{\psi}$. On a
triangle the entries of $\bC$ belong to $\PP_{M-1}(\hT)$ and the derivatives $\hd_\alpha\hat{\psi}$ to $\PP_N(\hT)$. On a
quadrilateral $\partial x_i/\partial\xi_2$ has at most the degree $M$ in $\xi_1$ and $M-1$ in $\xi_2$, while $\hd_1\hat{\psi}$
has at most the degree $N$ in $\xi_1$ and $N+1$ in $\xi_2$, so that their product has at most the degree $N+M$ in each variable;
the same holds for the product of $\partial x_i/\partial\xi_1$ with $\hd_2\hat{\psi}$.
\end{proof}

The proposition above suggests the definition of the following local discontinuous approximation space on the element $T$
\begin{equation}\label{eq:U}
\cU_h(T) = \left\{\, u\ :\ \hat{u} = \frac{\hat{q}}{\dJ}, \ \ \hat{q}\in\cR(\hT) \,\right\},
\end{equation}
and the global
space $\cU_h^N$ consists of the functions which belong to $\cU_h(T)$ on each element, without any continuity
requirement across the element boundaries.
This new space is used here for
every Cartesian component of the fields evolved by
the DG scheme, and it has several interesting features.

The most remarkable property is a direct consequence of
Proposition~\ref{prop:gradient}, which is a generalization of the key property of \cite{CompatibleDG1}: 
\begin{equation}\label{eq:key}
\partial_i w \in \cU_h(T) \qquad \forall\, w\in\cW_h^{N+1}, \qquad \forall\, T,
\end{equation}
holds by construction. Table~\ref{tab:spaces} lists the space \eqref{eq:R} and the number $N_U$ of functions of $\cU_h(T)$ for
the straight and for the isoparametric elements. On a straight triangle $\dJ$ is constant and \eqref{eq:U} is the space
$\PP_N(T)$ of \cite{CompatibleDG1}; on a straight quadrilateral $\dJ$ is a polynomial of degree at most one in $\bxi$, and on curved
elements it belongs to $\PP_{2M-2}(\hT)$ and $\QQ_{2M-1}(\hT)$, respectively.

\begin{table}[htbp]
\centering
\caption{Reference polynomials $\cR(\hT)$ of the DG space \eqref{eq:U} and number $N_U$ of its functions per Cartesian
component, for a continuous space of degree $N+1$.}\label{tab:spaces}
\begin{tabular}{lccc}
\toprule
element & $M$ & $\cR(\hT)$ & $N_U$\\
\midrule
straight triangle       & $1$   & $\PP_{N}(\hT)$    & $\frac{1}{2}(N+1)(N+2)$\\[1mm]
curved triangle         & $N+1$ & $\PP_{2N}(\hT)$   & $(N+1)(2N+1)$\\[1mm]
straight quadrilateral  & $1$   & $\QQ_{N+1}(\hT)$  & $(N+2)^2$\\[1mm]
curved quadrilateral    & $N+1$ & $\QQ_{2N+1}(\hT)$ & $(2N+2)^2$\\
\bottomrule
\end{tabular}
\end{table}

\begin{figure}[htbp]
\centering
\input{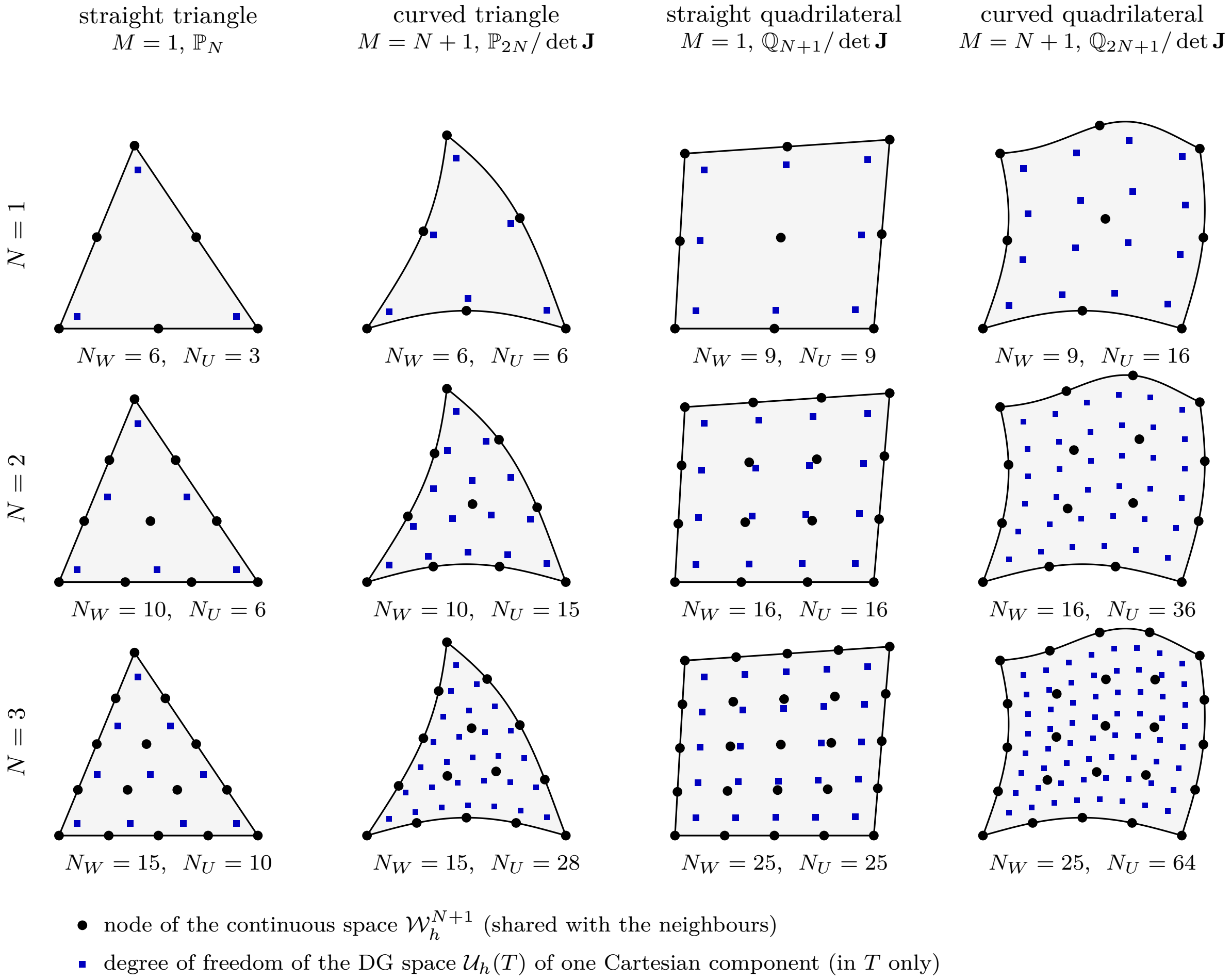}
\caption{Degrees of freedom on the four element types of Table~\ref{tab:spaces} for $N=1$ (top), $N=2$ (middle) and $N=3$ (bottom):
nodes of the
continuous space $\cW_h^{N+1}$ (black dots, shared with the neighbouring elements) and the $N_U$ functions of the DG space
$\cU_h(T)$ of one Cartesian component (blue squares). The DG functions $\hat{q}_c/\dJ$ have no nodes; they are drawn at the
equidistant points of degree $m$ of $\cR(\hT)$, moved towards the centre of the element. The curved elements are isoparametric,
$M=N+1$.}\label{fig:dofs}
\end{figure}

Figure~\ref{fig:dofs} shows the four element types of Table~\ref{tab:spaces} for $N=1$, $N=2$ and $N=3$, with the nodes of the
continuous space and with one symbol for each function of the DG space of one Cartesian component. On a straight triangle the DG space has
fewer functions than the continuous space has nodes, as in \cite{CompatibleDG1}, and on a straight quadrilateral both numbers
coincide. On curved elements the DG space is larger than on straight ones by the factors $2$ (triangle) and $1.78$
(quadrilateral) for $N=1$, $2.5$ and $2.25$ for $N=2$, and $2.8$ and $2.56$ for $N=3$. The nodes on the edges and in the vertices are shared with the
neighbouring elements, while the DG functions belong to one element alone.

\subsection{Some approximation properties in $\cU_h^N$}\label{sec:app}
As Table~\ref{tab:spaces} and Figure~\ref{fig:dofs} show, the number of functions in $\cU_h(T)$ is the same as in $\cR(\hT)$. On curved elements, this involves a number of degrees of freedom considerably larger than that of the usual DG approximation of degree $N$ used, e.g., in  
 \cite{CompatibleDG1}. 
 This choice is already 
 largely justified by the compatibility implied by property \eqref{eq:key}. However, in this section we show that this choice also leads to an enhanced approximation accuracy.

To begin with, let $\hat{q}_c$, $c=1,\dots,N_U$, be a basis of $\cR(\hT)$, so that the functions $\phi_c$ with
$\hat{\phi}_c=\hat{q}_c/\dJ$ are a basis of $\cU_h(T)$. Since $d\bx=\dJ\,d\bxi$, the moments of a function $u$ with respect to
$\cU_h(T)$ are the moments of $\hat{u}$ with respect to $\cR(\hT)$,
\begin{equation}\label{eq:moments}
b_c = \int\limits_T u\,\phi_c\,d\bx = \int\limits_{\hT} \hat{u}\,\hat{q}_c\,d\bxi.
\end{equation}
The $L^2$ projection $\Pi_T u=\sum_c u^c\,\phi_c$ onto $\cU_h(T)$ solves $\sum_d \left(\int_T \phi_c\,\phi_d\,d\bx\right) u^d = b_c$ with
\begin{equation}\label{eq:L2-coeffs}
\int\limits_T \phi_c\,\phi_d\,d\bx = \int\limits_{\hT} \frac{\hat{q}_c\,\hat{q}_d}{\dJ}\,d\bxi,
\end{equation}
which differs from the mass matrix of $\cR(\hT)$ unless $\dJ$ is constant. Since
$\int_T (u-v)^2\,d\bx = \int_{\hT} (\hat{u}\,\dJ-\hat{q})^2/\dJ\,d\bxi$ for $\hat{v}=\hat{q}/\dJ$, the projection is given by
$\widehat{\Pi_T u}=\hat{q}/\dJ$, where $\hat{q}$ is the projection of $\hat{u}\,\dJ$ onto $\cR(\hT)$ in the scalar product weighted
with $1/\dJ$.

A first consequence of \eqref{eq:U} is that constants belong to $\cU_h(T)$. The determinant $\dJ$ belongs to $\PP_{2M-2}(\hT)$ on
triangles and to $\QQ_{2M-1}(\hT)$ on quadrilaterals, hence to $\cR(\hT)$ whenever $M\le N+1$, which covers all elements
considered here, and $\hat{q}=\dJ$ in \eqref{eq:U} gives $u=1$.

Finally, we derive a consistency estimate, following Ciarlet and Raviart \cite{CiarletRaviart1972}, under the assumptions
(2.16), (2.17) of \cite{CR72a} on the element mappings, which we use for triangles and quadrilaterals: with the diameter $h_T$
of $T$,
\begin{equation}\label{eq:H}
\left\| \bJ^{-1} \right\|_{L^\infty(\hT)} \le C\,h_T^{-1}, \qquad \left\| \hd^m x_i \right\|_{L^\infty(\hT)} \le C\,h_T^m
\quad \forall\, m\ge 1, \quad i\in\{1,2\},
\tag{H}
\end{equation}
where $\hd^m$ denotes any derivative $\hd_{\alpha_1}\cdots\hd_{\alpha_m}$ of order $m$ with respect to $\bxi$. The estimate
consists of four steps, the projection on $\hT$, the estimate on $\hT$, the mapping back to $T$ and the scaling of the error,
see \ref{sec:cons}. The main result is that, despite the division by $\dJ$, the estimate in $\cU_h(T)$ follows essentially the
one associated with the approximation in $\cR(\hT)$, and in particular the estimate on the $L^2$ error norm
\begin{equation}\label{eq:L2-error}
 \|u-P_Tu\|_{L^2(T)}\le C\,h_T^{p_{\cR}}\|u\|_{H^{p_{\cR}}(T)}
\end{equation}
where $P_T$ is the projection onto $\cU_h(T)$ defined in \ref{sec:cons}, with $p_{\cR}=N+M$ for curved triangles and
$p_{\cR}=N+M+1$ for curved quadrilaterals; the same estimate holds for the $L^2$ projection $\Pi_T$, the best approximation
in $L^2(T)$.
 For isoparametric elements this gives the orders $2N+1$ on triangles and $2N+2$ on quadrilaterals, with $(N+1)(2N+1)$ and
$(2N+2)^2$ functions per element, compared with the order $N+1$ and $\frac{1}{2}(N+1)(N+2)$ functions of the polynomials of
degree $N$ on straight triangles.

The estimate \eqref{eq:L2-error} concerns the approximation of a given smooth function. The DG fields of the schemes of
Section~\ref{sec:schemes} are driven by the derivatives of the continuous fields, so that their order is also limited by the
continuous fields. In the experiments of Section~\ref{sec:conv2d} they converge with the order $N+2$ on curved meshes and with
the order $N+1=p_{\cR}$ on straight triangles. The assumptions \eqref{eq:H} concern only the estimate \eqref{eq:L2-error}:
the exact representation of the physical gradient and the discrete Schwarz theorem below hold on all elements considered here,
also on meshes which do not satisfy \eqref{eq:H} uniformly under refinement, such as the randomly perturbed quadrilateral
meshes of Section~\ref{sec:experiments}.

\section{Discrete nabla operators with quadrature}\label{sec:operators}

With the basis functions $\phi_c$, $\hat{\phi}_c=\hat{q}_c/\dJ$, of $\cU_h(T)$ of Section~\ref{sec:app}, the products
$\phi_c\,\phi_d$ and $\phi_c\,\partial_m\psi_r$ are, except on straight triangles, in general
rational functions of $\bxi$, which a quadrature formula that is exact for polynomials does not integrate exactly. We use on each
element one quadrature formula
with the points $\bxi_g\in\hT$ and the positive weights $\omega_g$, $g=1,\dots,n_G$, which defines the discrete scalar product
\begin{equation}\label{eq:product}
\left< u, v \right>_T = \sum_{g=1}^{n_G} \omega_g\,\dJ(\bxi_g)\,\hat{u}(\bxi_g)\,\hat{v}(\bxi_g) \ \approx \ \int\limits_T u\,v\,d\bx,
\end{equation}
and we compute the mass matrix of the DG space and the stiffness tensor of \cite{CompatibleDG1} with it,
\begin{equation}\label{eq:DK}
D_{cd} = \left< \phi_c, \phi_d \right>_T, \qquad K_{crm} = \left< \phi_c, \partial_m\psi_r \right>_T.
\end{equation}
The quadrature formula has to satisfy two conditions:
\begin{enumerate}[label=(Q\arabic*)]
\item no polynomial of $\cR(\hT)$ other than zero vanishes in all quadrature points;
\item the formula is exact for the polynomials of $\PP_{2N}(\hT)$ on triangles and of $\QQ_{2N+1}(\hT)$ on quadrilaterals.
\end{enumerate}
On quadrilaterals both conditions are met by the tensor product of the Gauss-Legendre formula with $N+M+1$ points per
direction, and on triangles by every formula with positive weights which is exact for $\PP_{2(N+M-1)}(\hT)$. Condition (Q1)
makes the matrix $D_{cd}$ symmetric and positive definite, since for the function $u$ with the coefficients $u^c$ and
$\hat{u}=\hat{q}/\dJ$ one has
\begin{equation}\label{eq:spd}
\sum_{c,d=1}^{N_U} u^c\,D_{cd}\,u^d = \sum_{g=1}^{n_G} \omega_g\,\frac{\hat{q}(\bxi_g)^2}{\dJ(\bxi_g)} > 0 \qquad \textnormal{for } \hat{q}\neq 0.
\end{equation}
Condition (Q2) does not concern the integrands of \eqref{eq:DK}, which are not polynomials, but the integrand of
\eqref{eq:exactint} below.

\begin{proposition}[Exact gradient]\label{prop:exact}
If (Q1) holds, the primary discrete nabla operator of \cite{CompatibleDG1}, computed with the matrices \eqref{eq:DK}, is the exact
gradient,
\begin{equation}\label{eq:exact}
\partial_m\psi_r = \sum_{c=1}^{N_U} G_{crm}\,\phi_c \quad \textnormal{on } T, \qquad G_{crm} = \sum_{d=1}^{N_U} \left(D^{-1}\right)_{cd} K_{drm}.
\end{equation}
\end{proposition}

\begin{proof}
By \eqref{eq:key} there are coefficients $g_c$ with $\partial_m\psi_r=\sum_c g_c\,\phi_c$. Inserting this into the second
relation of \eqref{eq:DK} gives $K_{drm}=\sum_c D_{dc}\,g_c$, and since $D_{cd}$ is regular, $g_c=G_{crm}$.
\end{proof}

A function $Z_h\in\cW_h^{N+1}$ with the degrees of freedom $Z^s$ and a function $u_h\in\cU_h^N$ with the coefficients $u^c$ on
the element $T$ read
\begin{equation}\label{eq:fields}
Z_h = \sum_{s} Z^s\,\psi_s, \qquad u_h = \sum_{c=1}^{N_U} u^c\,\phi_c \quad \textnormal{on } T,
\end{equation}
where the index $s$ refers to the global degrees of freedom of the continuous space and $K_{crm}=0$ for the basis functions which
vanish on $T$. As in \cite{CompatibleDG1} the dual discrete nabla operator is the negative transpose of the stiffness tensor,
without the inverse of the mass matrix of the continuous space. Applied to $u_h$, and applied to the discrete gradient of $Z_h$,
it yields for each basis function $\psi_r$ of the continuous space the numbers
\begin{eqnarray}
\left(\tilde{\partial}_j u_h\right)_r &=& -\sum_{T}\sum_{c=1}^{N_U} K_{crj}\,u^c \ = \ -\sum_{T} \left< \partial_j\psi_r, u_h \right>_T, \label{eq:dual}\\
\left(\tilde{\partial}_j\partial_k Z_h\right)_r &=& -\sum_{T}\sum_{c=1}^{N_U}\sum_{s} K_{crj}\,G_{csk}\,Z^s. \label{eq:dualprimary}
\end{eqnarray}
In the third space direction all quantities vanish, $K_{cr3}=0$ and $G_{cr3}=0$.

\section{Discrete Schwarz theorem}\label{sec:schwarz}

\begin{lemma}[The Jacobian matrix drops out]\label{lem:jacobian}
For two functions $\psi$ and $Z$ of $\cW_h^{N+1}$ and every point of an element $T$
\begin{equation}\label{eq:invariance}
\left( \partial_1\psi\,\partial_2 Z - \partial_2\psi\,\partial_1 Z \right) \dJ
 = \hd_1\hat{\psi}\,\hd_2\hat{Z} - \hd_2\hat{\psi}\,\hd_1\hat{Z}.
\end{equation}
\end{lemma}

\begin{proof}
The bracket on the left-hand side is the determinant of the $2\times 2$ matrix whose columns are the gradients of $\psi$ and
$Z$. By \eqref{eq:grad} this matrix is the product of $\bJ^{-T}$ with the matrix whose columns are the reference gradients
$\hd_\alpha\hat{\psi}$ and $\hd_\alpha\hat{Z}$, and the determinant of $\bJ^{-T}$ is $1/\dJ$.
\end{proof}

\begin{theorem}[Discrete Schwarz theorem]\label{thm:schwarz}
Let the mesh be conforming, let the DG space on each element be \eqref{eq:U} with the degree $M$ of the mapping of this element,
and let the quadrature formula of each element satisfy (Q1) and (Q2). Then for every $Z_h\in\cW_h^{N+1}$ and for every basis
function $\psi_r$ of $\cW_h^{N+1}$ which vanishes on the boundary of $\Omega$
\begin{equation}\label{eq:schwarz}
\left(\tilde{\partial}_j\partial_k Z_h\right)_r = \left(\tilde{\partial}_k\partial_j Z_h\right)_r
\end{equation}
for all tensor indices $j$ and $k$. For periodic boundary conditions \eqref{eq:schwarz} holds for all basis functions.
\end{theorem}

\begin{proof}
By Proposition~\ref{prop:exact} the sum over $s$ and $c$ in \eqref{eq:dualprimary} reproduces the function $\partial_k Z_h$,
so that with the second form of \eqref{eq:dual}
\begin{equation}\label{eq:weak}
\left(\tilde{\partial}_j\partial_k Z_h\right)_r = -\sum_{T} \left< \partial_j\psi_r, \partial_k Z_h \right>_T.
\end{equation}
For $j=k$ and for $j=3$ or $k=3$ there is nothing to show, hence let $j=1$ and $k=2$. In the difference of the two sides of
\eqref{eq:schwarz} the weights $\dJ(\bxi_g)$ of \eqref{eq:product} cancel by Lemma~\ref{lem:jacobian}, and the contribution of the
element $T$ becomes
\begin{eqnarray}
\left< \partial_1\psi_r, \partial_2 Z_h \right>_T - \left< \partial_2\psi_r, \partial_1 Z_h \right>_T
 &=& \sum_{g=1}^{n_G} \omega_g \left( \hd_1\hat{\psi}_r\,\hd_2\hat{Z}_h - \hd_2\hat{\psi}_r\,\hd_1\hat{Z}_h \right)\!(\bxi_g) \nonumber \\
 &=& \int\limits_{\hT} \left( \hd_1\hat{\psi}_r\,\hd_2\hat{Z}_h - \hd_2\hat{\psi}_r\,\hd_1\hat{Z}_h \right) d\bxi. \label{eq:exactint}
\end{eqnarray}
The last equality holds because of (Q2): the integrand is a polynomial which does not depend on the geometry of the element, of
$\PP_{2N}(\hT)$ on a triangle and of $\QQ_{2N+1}(\hT)$ on a quadrilateral. By the classical Schwarz theorem for polynomials this
integrand is equal to $\hd_1(\hat{\psi}_r\,\hd_2\hat{Z}_h)-\hd_2(\hat{\psi}_r\,\hd_1\hat{Z}_h)$, and the theorem of Gauss on the
reference element, followed by the substitution of the edge parameter by the arc length of the physical edges, yields
\begin{equation}\label{eq:boundary}
\int\limits_{\hT} \left( \hd_1\hat{\psi}_r\,\hd_2\hat{Z}_h - \hd_2\hat{\psi}_r\,\hd_1\hat{Z}_h \right) d\bxi
 = \int\limits_{\partial T} \psi_r\,\partial_\tau Z_h\,dS,
\end{equation}
where $\partial_\tau$ is the derivative along the boundary of $T$ in the counterclockwise direction. An edge of the mesh which
does not lie on the boundary of $\Omega$ belongs to two elements. Since the mesh is conforming, the boundary-extrapolated values
of $\psi_r$ and of $Z_h$ on this edge are the same from both sides, hence also the derivative of $Z_h$ along the edge, and the two
elements run through the edge in opposite directions. The two contributions \eqref{eq:boundary} of this edge therefore cancel in
the sum over the elements, and the edges on the boundary of $\Omega$ do not contribute, because $\psi_r$ vanishes there.
\end{proof}

\begin{corollary}[Discrete vector calculus identities]\label{cor:identities}
Under the assumptions of Theorem~\ref{thm:schwarz} let $Z_h\in\cW_h^{N+1}$ be a scalar potential and let $\bA_h$ be a vector
potential whose three components $A_k$ belong to $\cW_h^{N+1}$ and have the degrees of freedom $A_k^s$. Then the discrete
analogues of $\nabla\times\nabla Z=0$ and of $\nabla\cdot\left(\nabla\times\bA\right)=0$ hold for every basis function $\psi_r$
of $\cW_h^{N+1}$ which vanishes on the boundary of $\Omega$,
\begin{eqnarray}
\epsilon_{ijk}\left(\tilde{\partial}_j\partial_k Z_h\right)_r &=& -\epsilon_{ijk}\sum_{T}\sum_{c=1}^{N_U}\sum_{s} K_{crj}\,G_{csk}\,Z^s \ = \ 0, \label{eq:rotgrad}\\
\epsilon_{ijk}\left(\tilde{\partial}_i\partial_j A_k\right)_r &=& -\epsilon_{ijk}\sum_{T}\sum_{c=1}^{N_U}\sum_{s} K_{cri}\,G_{csj}\,A_k^s \ = \ 0, \label{eq:divrot}
\end{eqnarray}
where $\epsilon_{ijk}$ is the Levi-Civita tensor.
\end{corollary}

\begin{proof}
Theorem~\ref{thm:schwarz} holds for $Z_h$ and for each component of $\bA_h$, so that the brackets in \eqref{eq:rotgrad} and
\eqref{eq:divrot} do not change when the two indices of the derivatives are exchanged; contracted with the antisymmetric
Levi-Civita tensor they vanish, since the contraction of a symmetric tensor with an antisymmetric one yields zero.
\end{proof}

With $\partial_3=0$ only the third component of \eqref{eq:rotgrad} is different from zero term by term, and \eqref{eq:divrot}
contains only the component $A_3$, because $A_1$ and $A_2$ contribute to the third component of the curl alone, which the
divergence does not see. In both cases what remains is the difference of the two sides of \eqref{eq:schwarz} for $j=1$ and
$k=2$.

\begin{corollary}[Free-stream preservation]\label{cor:freestream}
Under the assumptions of Theorem~\ref{thm:schwarz} the constants belong to $\cU_h(T)$ on every element, and the primary and the
dual discrete nabla operators vanish for constants: for every basis function $\psi_r$ of $\cW_h^{N+1}$ which vanishes on the
boundary of $\Omega$, and for periodic boundary conditions for all basis functions,
\begin{equation}\label{eq:freestream}
\sum_{s} G_{csk} = 0, \qquad \left(\tilde{\partial}_j 1\right)_r = -\sum_{T} \left< \partial_j\psi_r, 1 \right>_T = 0,
\end{equation}
for all tensor indices $j$ and $k$.
\end{corollary}

\begin{proof}
Since $M\le N+1$, the restrictions of the coordinate functions to an element $T$ belong to the continuous space on $T$, see
Section~\ref{sec:gradient}, so that by Proposition~\ref{prop:gradient} the constant $1=\partial_1 x_1$ belongs to $\cU_h(T)$. The
constant $1$ belongs to $\cW_h^{N+1}$ with all degrees of freedom equal to one, and by Proposition~\ref{prop:exact} the numbers
$\sum_s G_{csk}$ are the coefficients of $\partial_k 1=0$. For $j=3$ the second relation of \eqref{eq:freestream} holds because
$K_{cr3}=0$. For $j\in\{1,2\}$ let $l\in\{1,2\}$, $l\neq j$, without summation over $l$. Since $\partial_l x_l=1$ and
$\partial_j x_l=0$ in $T$, Lemma~\ref{lem:jacobian} with $Z=x_l$ shows that $\dJ\,\partial_j\psi_r$ is, up to the sign, the
integrand of \eqref{eq:exactint} with $x_l$ in the place of $Z_h$, a polynomial of $\PP_{2N}(\hT)$ resp. $\QQ_{2N+1}(\hT)$, which
the quadrature formula integrates exactly by (Q2). Hence, with the outward unit normal vector $\mathbf{n}$ of $T$,
\begin{equation}\label{eq:fslocal}
\left< \partial_j\psi_r, 1 \right>_T = \int\limits_T \partial_j\psi_r\,d\bx = \int\limits_{\partial T} \psi_r\,n_j\,dS.
\end{equation}
In the sum over the elements the two contributions of an interior edge cancel, since $\psi_r$ is continuous and the two normal
vectors are opposite, and the edges on the boundary of $\Omega$ do not contribute, because $\psi_r$ vanishes there; with periodic
boundary conditions the two edges of a periodic pair cancel in the same way. This gives $\left(\tilde{\partial}_j 1\right)_r=0$.
\end{proof}

The second relation of \eqref{eq:freestream} is a discrete metric identity in weak form, which holds without being imposed
separately. In DG methods on curvilinear meshes, in contrast, free-stream preservation requires discrete metric terms which are
computed such that they satisfy these identities \cite{Kopriva2006}.

\begin{remark}[DG space depending on the element type]\label{rem:hybrid}
The DG space has no coupling between the elements, and the proof uses on each element only its own mapping, its own DG space
and its own quadrature formula; the elements are linked by the conformity of the continuous space alone. The spaces of
Table~\ref{tab:spaces} can therefore be mixed in one mesh, and the larger spaces of the curved elements are needed only where
the mesh is curved, for instance along a curved boundary. An element is curved as soon as one of its edges is curved.
\end{remark}

\begin{remark}[Values in the quadrature points]\label{rem:points}
Instead of \eqref{eq:U} one may use the values in the quadrature points as the degrees of freedom of the DG fields. With the
basis functions defined by $\hat{\phi}_c(\bxi_g)=\delta_{cg}$ the matrix $D_{cd}=\omega_c\,\dJ(\bxi_c)\,\delta_{cd}$ is diagonal,
$G_{crm}=\partial_m\psi_r(\bx_c)$ is the value of the physical gradient in the quadrature point, relation \eqref{eq:weak} holds by
construction, and Theorem~\ref{thm:schwarz} requires only (Q2), which is met on quadrilaterals by the Gauss-Legendre formula
with $N+1$ points per direction, independently of $M$. This variant reproduces the physical gradient only in the quadrature
points. With $N+1$ points per direction the discrete gradient of a function which is not constant can vanish: for
$\hat{Z}=L_{N+1}(\xi_1)\,L_{N+1}(\xi_2)$ on a quadrilateral, where $L_{N+1}$ is the Legendre polynomial of degree $N+1$ on the
unit interval, both derivatives vanish in all quadrature points. With $N+2$ points per direction the discrete gradient vanishes
only for constants.
\end{remark}

\begin{remark}[Relation with covariant vectors and with the Piola transforms]\label{rem:piola}
Relation \eqref{eq:grad} is the transformation of a covariant vector, which is known in the finite element literature as the
covariant Piola transform, and \eqref{eq:invariance} states that the antisymmetric product of two covariant vectors transforms
with the factor $1/\dJ$, which is cancelled by the factor $\dJ$ of the volume element. For the same reason the curl of a covariant
vector field in curvilinear coordinates contains no Christoffel symbols: for the mapping $\bx_T$ these are
$\Gamma_{\alpha\beta}^{\gamma}=\left(\bJ^{-1}\right)_{\gamma i}\hd_\alpha\hd_\beta x_i$, which are symmetric in $\alpha$ and
$\beta$. The symmetric products $\partial_j\psi\,\partial_j Z$, in contrast, involve the metric of the mapping and remain rational
functions of $\bxi$, which is why a Gauss formula does not integrate the matrices \eqref{eq:DK} exactly, while it integrates
\eqref{eq:exactint} exactly.
\end{remark}

\begin{remark}[Pointwise involutions]\label{rem:pointwise}
By Proposition~\ref{prop:exact} the DG fields $\nabla Z_h$ and $\nabla\times\bA_h$ which the primary discrete nabla operator
generates from $Z_h$ and $\bA_h$ of Corollary~\ref{cor:identities} are the exact gradient and the exact curl inside each element,
also on curved elements. The first one is therefore curl-free and the second one divergence-free in every point of every element,
and, since the tangential component of $\nabla Z_h$ and the normal component of $\nabla\times\bA_h$ are continuous across the edges
of a conforming mesh, also in the sense of distributions.
\end{remark}

\section{DG spaces which do not contain the physical gradient}\label{sec:noncompatible}

Two simpler choices of the DG space suggest themselves. The first one consists of the polynomials $\hat{u}\in\cR(\hT)$
themselves, which are not divided by $\dJ$; its matrices \eqref{eq:DK} are integrals of polynomials and can be integrated
exactly. The second one uses in \eqref{eq:U} the polynomials of the straight element, i.e. the first and the third row of
Table~\ref{tab:spaces}, also on the curved elements. In both cases \eqref{eq:key} is violated on curved elements, and the primary
discrete nabla operator is only the projection of the gradient onto the DG space with respect to the discrete scalar product
\eqref{eq:product}. Whether the discrete Schwarz theorem holds then depends on the quadrature formula. If the formula satisfies
(Q1) and has as many points as the DG space has functions, this projection takes the values of the gradient in the quadrature
points, the operators are those of Remark~\ref{rem:points}, and the theorem holds if (Q2) is satisfied, although the gradient is
reproduced only in the quadrature points. If the matrices are computed with more quadrature points, in particular if they are
integrated more accurately, \eqref{eq:weak} is lost, and the numerical results of \ref{sec:numerics} show that the
discrete Schwarz theorem then does not hold on curved elements. On straight general quadrilaterals the first choice is an
exception.

\begin{proposition}[Polynomial DG space on straight quadrilaterals]\label{prop:straightquad}
On a conforming mesh of straight quadrilaterals let the DG space on each element consist of the functions $u$ with
$\hat{u}\in\QQ_{N+1}(\hT)$, and let the matrices \eqref{eq:DK} be integrated exactly. Then \eqref{eq:schwarz} holds for the
functions $Z_h$ and $\psi_r$ of Theorem~\ref{thm:schwarz}, although the primary discrete nabla operator is not the exact gradient.
\end{proposition}

\begin{proof}
For $M=1$ the determinant $\dJ$ has at most the degree one in $\xi_1$ and in $\xi_2$, and $\dJ\,\partial_m\psi_r$ belongs to
$\QQ_{N+1}(\hT)$ by Proposition~\ref{prop:gradient}. On the reference element the integrands $\dJ\,\hat{\phi}_c\,\hat{\phi}_d$ and
$\hat{\phi}_c\,\dJ\,\partial_m\psi_r$ of the two matrices \eqref{eq:DK} therefore belong to $\QQ_{2N+3}(\hT)$, and the
Gauss-Legendre formula with $N+2$ points per direction integrates them exactly. This formula satisfies (Q1) and has as many
points as $\QQ_{N+1}(\hT)$ has functions, so that $\sum_c G_{crm}\,\phi_c$ takes the values $\partial_m\psi_r(\bx_g)$ in its points
and \eqref{eq:weak} holds with the scalar product \eqref{eq:product} of this formula. Since the formula is exact for
$\QQ_{2N+1}(\hT)$, the proof of Theorem~\ref{thm:schwarz} applies from \eqref{eq:exactint} on.
\end{proof}

Between the quadrature points the function $\sum_c G_{crm}\,\phi_c$ differs from $\partial_m\psi_r$, see mesh A in
Table~\ref{tab:noncompatible}. The proposition does not extend to curved quadrilaterals, where $\dJ$ has a higher degree and the
exactly integrated matrices are not those of a formula with as many points as DG functions.

\section{Extension to three space dimensions}\label{sec:3d}

In three space dimensions the fields depend on all three coordinates, the tensor indices and the indices of the reference
coordinates run from one to three, and the mesh consists of tetrahedra, hexahedra, prisms and pyramids. The construction of the
previous sections carries over, if every element is regarded as the image of the unit cube.

\subsection{Elements, collapsed coordinates and continuous space}\label{sec:elements3d}

Each element $T$ is the image of its reference element under a mapping $\bx=\bx_T(\bxi)$ with $\bxi=(\xi_1,\xi_2,\xi_3)$. The
reference elements are the unit tetrahedron, the unit cube, the prism over the unit triangle in $(\xi_1,\xi_2)$ with
$0\le\xi_3\le 1$, and the pyramid $0\le\xi_1,\xi_2\le 1-\xi_3$, $0\le\xi_3\le 1$, whose base is the unit square and whose apex is
the point $(0,0,1)$. Each of them is in turn the image of the unit cube with the collapsed coordinates
$\bet=(\eta_1,\eta_2,\eta_3)\in[0,1]^3$,
\begin{equation}\label{eq:collapse}
\bxi(\bet) = \left\{ \begin{array}{l@{\qquad}l}
   \left( \eta_1,\ \eta_2,\ \eta_3 \right)                                          & \textnormal{for the hexahedron}, \\[1mm]
   \left( \eta_1(1-\eta_2),\ \eta_2,\ \eta_3 \right)                                & \textnormal{for the prism}, \\[1mm]
   \left( \eta_1(1-\eta_2)(1-\eta_3),\ \eta_2(1-\eta_3),\ \eta_3 \right)            & \textnormal{for the tetrahedron}, \\[1mm]
   \left( \eta_1(1-\eta_3),\ \eta_2(1-\eta_3),\ \eta_3 \right)                      & \textnormal{for the pyramid}.
   \end{array} \right.
\end{equation}
In this section the unit cube is the reference element $\hT$ of all elements, the hat denotes functions of $\bet$,
$\hat{w}(\bet)=w(\bx_T(\bxi(\bet)))$, $\hd_\alpha=\partial/\partial\eta_\alpha$, and $J_{i\alpha}=\partial x_i/\partial\eta_\alpha$
is the Jacobian matrix of the mapping from the unit cube onto $T$. Its determinant is positive in the interior of the cube and has
the form
\begin{equation}\label{eq:kappa}
\dJ = \kappa\,d, \qquad
\kappa = \left\{ \begin{array}{l@{\qquad}l}
   1                             & \textnormal{for the hexahedron}, \\[1mm]
   1-\eta_2                      & \textnormal{for the prism}, \\[1mm]
   (1-\eta_2)(1-\eta_3)^2        & \textnormal{for the tetrahedron}, \\[1mm]
   (1-\eta_3)^2                  & \textnormal{for the pyramid},
   \end{array} \right.
\end{equation}
where $\kappa$ is the determinant of the collapse \eqref{eq:collapse} and $d$ is the determinant of the Jacobian matrix of the
element mapping $\bx_T$.

As functions of $\bxi$ the functions of the continuous space $\cW_h^{N+1}$ are polynomials of $\PP_{N+1}$ on a tetrahedron, of
$\QQ_{N+1}$ on a hexahedron and of $\PP_{N+1}(\xi_1,\xi_2)\otimes\PP_{N+1}(\xi_3)$ on a prism, i.e. of total degree at most $N+1$
in $(\xi_1,\xi_2)$ and of degree at most $N+1$ in $\xi_3$. On a pyramid they belong to the space
\begin{eqnarray}
\YY_{N+1}(\hT) &=& \textnormal{span}\left\{\, \eta_1^{\lambda}\,\eta_2^{\mu}\,(1-\eta_3)^{\max(\lambda,\mu)}\,\eta_3^{\nu} \,\right\}, \nonumber \\
&& 0\le\lambda\le N+1, \quad 0\le\mu\le N+1, \quad 0\le\nu\le N+1-\max(\lambda,\mu), \label{eq:pyramid}
\end{eqnarray}
of the dimension $\frac{1}{6}(N+2)(N+3)(2N+5)$, with the nodes $\bxi=(\lambda,\mu,\nu)/(N+1)$, $0\le\nu\le N+1$, $0\le\lambda,\mu\le N+1-\nu$. On all
four elements the functions of $\cW_h^{N+1}$ are thus polynomials of $\bet$. On the base $\eta_3=0$ of the pyramid the functions
of \eqref{eq:pyramid} are the polynomials of $\QQ_{N+1}(\xi_1,\xi_2)$, and on each of its four triangular faces they are the
polynomials of degree $N+1$ of the face; on the face $\eta_1=1$, for instance, the basis functions of \eqref{eq:pyramid} become
$\xi_2^{\mu}\,(1-\xi_3)^{\max(\lambda,\mu)-\mu}\,\xi_3^{\nu}$, which span $\PP_{N+1}(\xi_2,\xi_3)$. The pyramid is therefore conforming
with tetrahedra and prisms across its triangular faces and with hexahedra and prisms across its base. As functions of $\bxi$ the
functions of \eqref{eq:pyramid} are rational, for $N=0$ they contain $\xi_1\xi_2/(1-\xi_3)$; nodal pyramidal elements of arbitrary
degree for hybrid meshes are studied in \cite{BergotCohenDurufle}. By \eqref{eq:collapse} the pyramid is a hexahedron whose face
$\eta_3=1$ is collapsed into the apex, but it is not the hexahedral element: the space of all functions of $\QQ_{N+1}(\hT)$ which
are constant on the collapsed face is larger than \eqref{eq:pyramid} for $N\ge 1$, its boundary values on the triangular faces are
then not polynomials of the face, and it is not conforming with tetrahedra and prisms.

The components of the element mapping, as functions of $\bet$, belong to the space of the same kind with the degree $M$ in the
place of $N+1$. The straight elements, $M=1$, are the affine tetrahedron, the trilinear hexahedron, whose faces are in general
not planar, the prism with two triangular and three bilinear faces, and the pyramid
$\bx=(1-\eta_3)\,\mathbf{B}(\eta_1,\eta_2)+\eta_3\,\mathbf{a}$ with the bilinear base $\mathbf{B}$ and the apex $\mathbf{a}$. The
continuity of $\cW_h^{N+1}$ again requires that two adjacent elements share the nodes of their common face and that their
mappings, restricted to this face, coincide.

\subsection{Physical gradient and DG space}\label{sec:gradient3d}

Relation \eqref{eq:grad} holds with the $3\times 3$ Jacobian matrix, $\partial_i\psi=C_{i\alpha}\,\hd_\alpha\hat{\psi}/\dJ$ with
$\bC=\dJ\,\bJ^{-T}$, but the cofactors $C_{i\alpha}$ are now products of two first derivatives of the mapping.

\begin{proposition}[Physical gradient in three space dimensions]\label{prop:gradient3d}
Let $\psi\in\cW_h^{N+1}$ and let $T$ be an element whose mapping has the degree $M$. Then the functions $d\,\partial_i\psi$,
$i\in\{1,2,3\}$, belong to
\begin{equation}\label{eq:R3}
\cR(\hT) = \left\{ \begin{array}{l@{\quad}l@{\ \ }l}
   \PP_{N+2M-2}(\bxi)                                         & \textnormal{if} & T \textnormal{ is a tetrahedron}, \\[1mm]
   \QQ_{N+2M}(\bet)                                           & \textnormal{if} & T \textnormal{ is a hexahedron}, \\[1mm]
   \PP_{N+2M-1}(\xi_1,\xi_2)\otimes\PP_{N+2M}(\xi_3)          & \textnormal{if} & T \textnormal{ is a prism}, \\[1mm]
   \QQ_{N+2M-1}(\eta_1,\eta_2)\otimes\PP_{N+2M-2}(\eta_3)     & \textnormal{if} & T \textnormal{ is a pyramid}.
   \end{array} \right.
\end{equation}
\end{proposition}

\begin{proof}
On the first three elements we use the chain rule in the coordinates $\bxi$, so that $d\,\partial_i\psi$ is a sum of products of
a cofactor of the Jacobian matrix of $\bx_T$ with a derivative $\partial\psi/\partial\xi_\alpha$ of $\psi$ as a function of $\bxi$. On a tetrahedron the
cofactors belong to $\PP_{2M-2}$ and the derivatives to $\PP_N$. On a hexahedron the cofactor which multiplies
$\partial\psi/\partial\xi_1$ is a sum of products of a derivative of the mapping with respect to $\xi_2$ and one with respect
to $\xi_3$; it has at most the degree $2M$ in $\xi_1$ and $2M-1$ in $\xi_2$ and in $\xi_3$, while
$\partial\psi/\partial\xi_1$ has at most the degree $N$ in $\xi_1$ and $N+1$ in $\xi_2$ and in $\xi_3$, and the same holds for
the other two directions. On a prism let $(m_1;m_3)$ denote the total degree in $(\xi_1,\xi_2)$ and the degree in $\xi_3$. The
derivatives of the mapping with respect to $\xi_1$ and $\xi_2$ have at most the degrees $(M-1;M)$ and the one with respect to
$\xi_3$ has $(M;M-1)$, hence the cofactors which multiply $\partial\psi/\partial\xi_1$ and
$\partial\psi/\partial\xi_2$ have $(2M-1;2M-1)$ and the one which multiplies $\partial\psi/\partial\xi_3$ has
$(2M-2;2M)$; with the degrees $(N;N+1)$ and $(N+1;N)$ of the derivatives of $\psi$ all products have at most $(N+2M-1;N+2M)$.

On a pyramid we use the coordinates $\bet$. By \eqref{eq:pyramid} every function $f$ of $\YY_m(\hT)$ can be written as
$f=f_0(\eta_3)+(1-\eta_3)\,g$ with a polynomial $f_0$ of degree $m$ and with $g\in\QQ_m(\eta_1,\eta_2)\otimes\PP_{m-1}(\eta_3)$,
because $\max(\lambda,\mu)\ge 1$ unless $\lambda=\mu=0$; furthermore the coefficient of $\eta_1^m$ in $g$ is $(1-\eta_3)^{m-1}$
times a polynomial of $\eta_2$ alone, because $\lambda=m$ implies $\max(\lambda,\mu)=m$ and $\nu=0$. We apply this to the mapping
with $m=M$, $\bx=\bx_0(\eta_3)+(1-\eta_3)\,\boldsymbol{\chi}$, and to $\hat{\psi}=\psi_0(\eta_3)+(1-\eta_3)\,\omega$ with
$m=N+1$, and obtain
\begin{equation}\label{eq:pyrderiv}
\hd_1\bx = (1-\eta_3)\,\hd_1\boldsymbol{\chi}, \qquad \hd_2\bx = (1-\eta_3)\,\hd_2\boldsymbol{\chi}, \qquad
\hd_3\bx = \mathbf{s} = \hd_3\bx_0 - \boldsymbol{\chi} + (1-\eta_3)\,\hd_3\boldsymbol{\chi},
\end{equation}
and the same relations for $\hat{\psi}$ with $\omega$ and $t=\hd_3\psi_0-\omega+(1-\eta_3)\,\hd_3\omega$ in the place of
$\boldsymbol{\chi}$ and $\mathbf{s}$. Hence $\dJ=(1-\eta_3)^2\,d$ with
$d=\det\left(\hd_1\boldsymbol{\chi},\hd_2\boldsymbol{\chi},\mathbf{s}\right)$, and \eqref{eq:grad} becomes
\begin{equation}\label{eq:pyrgrad}
d\,\nabla\psi = \left(\hd_2\boldsymbol{\chi}\times\mathbf{s}\right)\hd_1\omega
              + \left(\mathbf{s}\times\hd_1\boldsymbol{\chi}\right)\hd_2\omega
              + \left(\hd_1\boldsymbol{\chi}\times\hd_2\boldsymbol{\chi}\right) t.
\end{equation}
The components of $\boldsymbol{\chi}$ and $\mathbf{s}$ belong to $\QQ_M(\eta_1,\eta_2)\otimes\PP_{M-1}(\eta_3)$ and $\omega$ and $t$
to $\QQ_{N+1}(\eta_1,\eta_2)\otimes\PP_N(\eta_3)$, so that the right-hand side of \eqref{eq:pyrgrad} has at most the degree $N+2M$
in $\eta_1$ and in $\eta_2$ and $N+2M-2$ in $\eta_3$. Its terms of the degree $N+2M$ in $\eta_1$ cancel: if
$(1-\eta_3)^{M-1}\,\mathbf{b}(\eta_2)$ and $(1-\eta_3)^{N}\,a(\eta_2)$ are the coefficients of $\eta_1^M$ in $\boldsymbol{\chi}$ and
of $\eta_1^{N+1}$ in $\omega$, then those in $\mathbf{s}$ and in $t$ are $-M(1-\eta_3)^{M-1}\,\mathbf{b}$ and $-(N+1)(1-\eta_3)^{N}\,a$,
and the coefficient of $\eta_1^{N+2M}$ in \eqref{eq:pyrgrad} is $(1-\eta_3)^{N+2M-2}$ times
\begin{equation}\label{eq:cancel}
-M(N+1)\,a\left(\hd_2\mathbf{b}\times\mathbf{b}\right) - M^2\,\hd_2 a\left(\mathbf{b}\times\mathbf{b}\right)
-M(N+1)\,a\left(\mathbf{b}\times\hd_2\mathbf{b}\right) = 0.
\end{equation}
The same holds for the terms of the degree $N+2M$ in $\eta_2$.
\end{proof}

The DG space on the element $T$ is defined as in \eqref{eq:U}, with $d$ in the place of the determinant,
\begin{equation}\label{eq:U3}
\cU_h(T) = \left\{\, u\ :\ \hat{u} = \frac{\hat{q}}{d}, \ \ \hat{q}\in\cR(\hT) \,\right\},
\end{equation}
and by Proposition~\ref{prop:gradient3d} the key property \eqref{eq:key} holds for $i\in\{1,2,3\}$. On a pyramid the functions of \eqref{eq:U3} are bounded, although $\dJ$ vanishes at the apex, provided that $d$ is
bounded away from zero on the closed reference element, i.e. that the element mapping is regular after the removal of the collapse
factor $\kappa$. Table~\ref{tab:spaces3d} lists the space \eqref{eq:R3} and
the number $N_U$ of functions of \eqref{eq:U3} for the straight and for the isoparametric elements; on a straight tetrahedron $d$
is constant and \eqref{eq:U3} is the space $\PP_N(T)$ of \cite{CompatibleDG1}. In our tests with general straight and isoparametric
elements none of the degrees in \eqref{eq:R3} can be lowered by one without losing \eqref{eq:key}, and for the larger space of the
collapsed hexahedron mentioned in Section~\ref{sec:elements3d} the degree $N+2M$ in $\eta_1$ and $\eta_2$ is needed. The space \eqref{eq:U3} is sufficient for \eqref{eq:key}, but it is not
the smallest space with this property: on a curved hexahedron with $N=2$ it has $729$ functions per Cartesian component, while the
three derivatives of the $64$ functions of the continuous space span at most $3\cdot63=189$ functions on the element.

\begin{table}[htbp]
\centering
\caption{Reference polynomials $\cR(\hT)$ of the DG space \eqref{eq:U3} in three space dimensions and number $N_U$ of its
functions per Cartesian component, for a continuous space of degree $N+1$.}\label{tab:spaces3d}
\begin{tabular}{lccc}
\toprule
element & $M$ & $\cR(\hT)$ & $N_U$\\
\midrule
straight tetrahedron & $1$   & $\PP_{N}(\bxi)$                                  & $\frac{1}{6}(N+1)(N+2)(N+3)$\\[1mm]
curved tetrahedron   & $N+1$ & $\PP_{3N}(\bxi)$                                 & $\frac{1}{2}(N+1)(3N+1)(3N+2)$\\[1mm]
straight hexahedron  & $1$   & $\QQ_{N+2}(\bet)$                                & $(N+3)^3$\\[1mm]
curved hexahedron    & $N+1$ & $\QQ_{3N+2}(\bet)$                               & $27\,(N+1)^3$\\[1mm]
straight prism       & $1$   & $\PP_{N+1}(\xi_1,\xi_2)\otimes\PP_{N+2}(\xi_3)$  & $\frac{1}{2}(N+2)(N+3)^2$\\[1mm]
curved prism         & $N+1$ & $\PP_{3N+1}(\xi_1,\xi_2)\otimes\PP_{3N+2}(\xi_3)$ & $\frac{9}{2}(N+1)^2(3N+2)$\\[1mm]
straight pyramid     & $1$   & $\QQ_{N+1}(\eta_1,\eta_2)\otimes\PP_{N}(\eta_3)$ & $(N+1)(N+2)^2$\\[1mm]
curved pyramid       & $N+1$ & $\QQ_{3N+1}(\eta_1,\eta_2)\otimes\PP_{3N}(\eta_3)$ & $(3N+1)(3N+2)^2$\\
\bottomrule
\end{tabular}
\end{table}

\begin{figure}[htbp]
\centering
\input{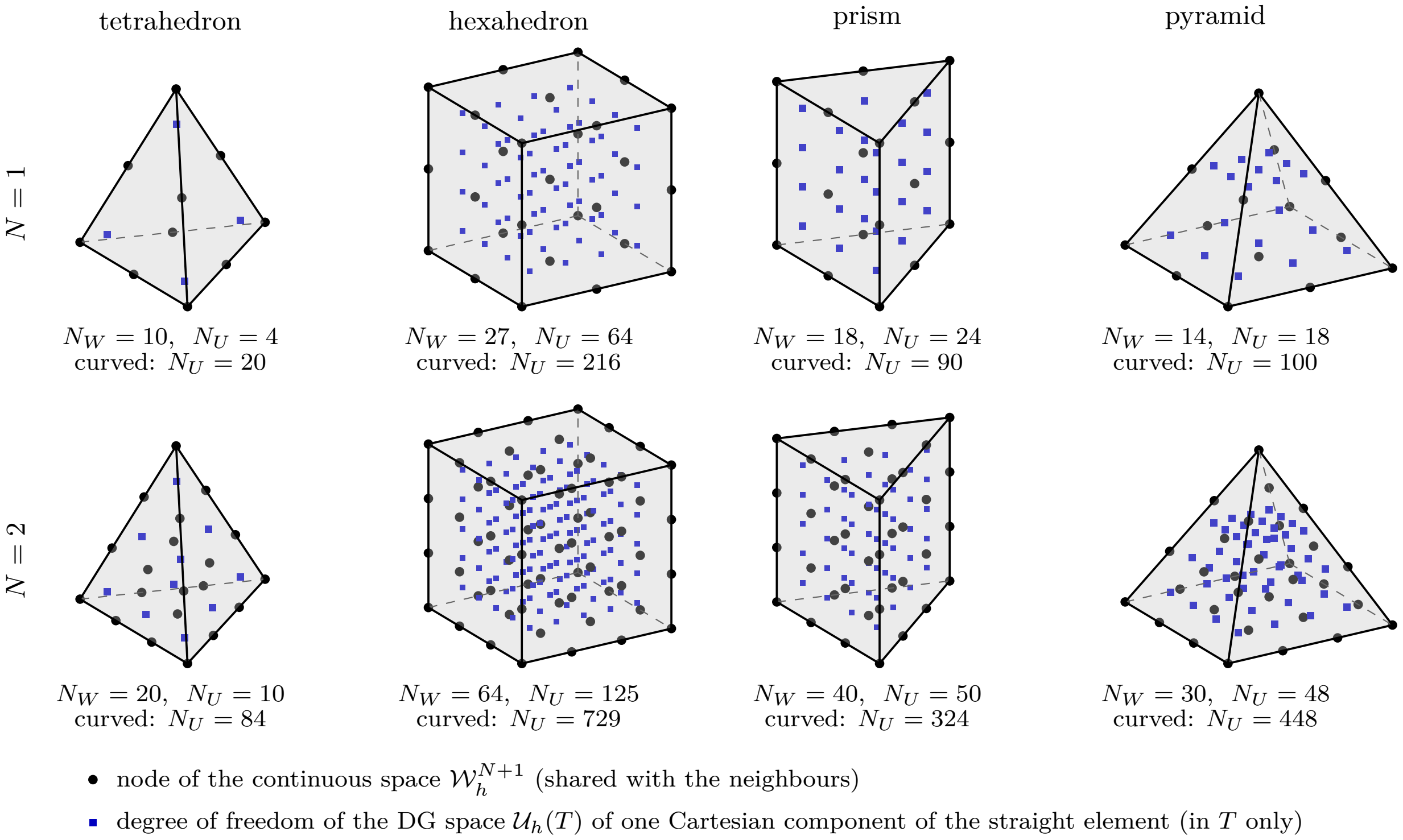}
\caption{Degrees of freedom of the four element types in three space dimensions for $N=1$ (top) and $N=2$ (bottom), straight
elements drawn translucent, hidden edges dashed: nodes of the continuous space $\cW_h^{N+1}$ (black dots), with the space
\eqref{eq:pyramid} on the pyramid, and the $N_U$ functions of the DG space \eqref{eq:U3} of one Cartesian component of the straight
element (blue squares), drawn at the equidistant points of the degrees of Table~\ref{tab:spaces3d}, moved towards the centre of the
element. Below each element the numbers $N_W$ and $N_U$ of the straight element and $N_U$ of the isoparametric element, $M=N+1$.}\label{fig:dofs3d}
\end{figure}

Figure~\ref{fig:dofs3d} shows the four element types for $N=1$ and $N=2$ with the nodes of the continuous space and the functions
of the DG space of one Cartesian component of the straight elements; the numbers of the DG functions of the isoparametric elements
are given below each element. The nodes on the faces, edges and vertices are shared with the neighbouring elements, the DG
functions belong to one element. On the curved elements the DG space is considerably larger than on the straight ones, by the
factors $5$, $3.4$, $3.75$ and $5.6$ for the tetrahedron, the hexahedron, the prism and the pyramid with $N=1$, and $8.4$, $5.8$,
$6.5$ and $9.3$ with $N=2$.

\begin{remark}
The estimate \eqref{eq:L2-error} holds in the same way for the tetrahedron, the prism and the hexahedron, if their mappings
satisfy \eqref{eq:H} on the reference element in the coordinates $\bxi$, with $p_{\cR}-1$ the largest $k$ such that
$\PP_k\subset\cR(\hT)$. For the pyramid, whose space is defined in collapsed coordinates, it is not shown here. In the
experiments of Section~\ref{sec:conv3d} the DG fields converge with orders close to $N+2$.
\end{remark}

\subsection{Quadrature and discrete Schwarz theorem}\label{sec:schwarz3d}

On all elements we use the tensor product of the Gauss-Legendre formula with $n$ points per direction in the coordinates $\bet$,
with the points $\bet_g$ and the weights $\omega_g$. The discrete scalar product \eqref{eq:product}, with $\dJ=\kappa\,d$ of
\eqref{eq:kappa}, the matrices \eqref{eq:DK} for $k\in\{1,2,3\}$ and the operators \eqref{eq:exact}, \eqref{eq:dual} and
\eqref{eq:dualprimary} are defined as before. The quadrature formula has to satisfy (Q1) for the polynomials \eqref{eq:R3} and, in
the place of (Q2), the condition
\begin{enumerate}[label=(Q2$'$)]
\item the formula is exact for the polynomials of degree $2N+M+1$ in each of the coordinates $\eta_\alpha$.
\end{enumerate}
If $m$ denotes the largest degree of the polynomials of \eqref{eq:R3} in one of the coordinates $\eta_\alpha$, which is $N+2M-2$
for the tetrahedron, $N+2M$ for the hexahedron and the prism and $N+2M-1$ for the pyramid, then both conditions hold for
\begin{equation}\label{eq:nmin}
n \ \ge \ n_{\min} = \max\left( m+1, \ N+1+\left\lceil \frac{M}{2} \right\rceil \right).
\end{equation}
Since $\kappa>0$ in the quadrature points, \eqref{eq:spd} holds with the additional factor $\kappa(\bet_g)$ in the sum, and
Proposition~\ref{prop:exact} and its proof remain valid.

\begin{lemma}[The determinant drops out, the Jacobian matrix remains]\label{lem:jacobian3d}
For two functions $\psi$ and $Z$ of $\cW_h^{N+1}$ and every point in the interior of an element $T$
\begin{equation}\label{eq:invariance3d}
\epsilon_{ijk}\,\partial_j\psi\,\partial_k Z\,\dJ = J_{i\alpha}\,\epsilon_{\alpha\beta\gamma}\,\hd_\beta\hat{\psi}\,\hd_\gamma\hat{Z}.
\end{equation}
\end{lemma}

\begin{proof}
For a regular matrix $\mathbf{A}$ and two vectors $\mathbf{p}$ and $\mathbf{q}$ one has
$(\mathbf{A}\mathbf{p})\times(\mathbf{A}\mathbf{q})=\det\mathbf{A}\ \mathbf{A}^{-T}(\mathbf{p}\times\mathbf{q})$. By \eqref{eq:grad}
the gradients of $\psi$ and $Z$ are the products of $\mathbf{A}=\bJ^{-T}$ with the reference gradients, and
$\det\mathbf{A}=1/\dJ$, $\mathbf{A}^{-T}=\bJ$.
\end{proof}

In contrast with \eqref{eq:invariance} only the determinant drops out. The right-hand side of \eqref{eq:invariance3d}, which is
$\dJ$ times the contravariant Piola transform of the vector product of the two reference gradients, is still a polynomial of
$\bet$, but it
depends on the geometry of the element. Since $\partial x_i/\partial\eta_\alpha$ has at most the degree $M-1$ in $\eta_\alpha$ and
$M$ in the other two coordinates, and the products $\hd_\beta\hat{\psi}\,\hd_\gamma\hat{Z}$ with $\beta,\gamma\neq\alpha$ have at most the degree
$2N+2$ in $\eta_\alpha$ and $2N+1$ in the other two, its degree is at most $2N+M+1$ in each coordinate on all four elements,
which is the origin of (Q2$'$).

\begin{theorem}[Discrete Schwarz theorem in three space dimensions]\label{thm:schwarz3d}
Let the mesh of tetrahedra, hexahedra, prisms and pyramids be conforming, let the DG space on each element be \eqref{eq:U3} with
the degree $M$ of the mapping of this element, and let the quadrature formula of each element satisfy (Q1) and (Q2$'$). Then
\eqref{eq:schwarz} holds for every $Z_h\in\cW_h^{N+1}$, for all tensor indices $j,k\in\{1,2,3\}$ and for every basis function
$\psi_r$ of $\cW_h^{N+1}$ which vanishes on the boundary of $\Omega$, and for periodic boundary conditions for all basis functions.
Consequently the two identities \eqref{eq:rotgrad} and \eqref{eq:divrot} of Corollary~\ref{cor:identities} hold with all three
components, and Corollary~\ref{cor:freestream} holds for $j,k\in\{1,2,3\}$.
\end{theorem}

\begin{proof}
Relation \eqref{eq:weak} follows from Proposition~\ref{prop:exact} as before. By Lemma~\ref{lem:jacobian3d} and (Q2$'$) the
contribution of the element $T$ to the antisymmetric part of \eqref{eq:weak} is
\begin{eqnarray}
\epsilon_{ijk}\left< \partial_j\psi_r, \partial_k Z_h \right>_T
 &=& \sum_{g=1}^{n_G} \omega_g \left( J_{i\alpha}\,\epsilon_{\alpha\beta\gamma}\,\hd_\beta\hat{\psi}_r\,\hd_\gamma\hat{Z}_h \right)\!(\bet_g) \nonumber \\
 &=& \int\limits_{\hT} J_{i\alpha}\,\epsilon_{\alpha\beta\gamma}\,\hd_\beta\hat{\psi}_r\,\hd_\gamma\hat{Z}_h\,d\bet
 \ = \ \int\limits_{T} \epsilon_{ijk}\,\partial_j\psi_r\,\partial_k Z_h\,d\bx. \label{eq:exactint3d}
\end{eqnarray}
Inside the element $\epsilon_{ijk}\,\partial_j\partial_k Z_h=0$, so that the last integrand is
$\epsilon_{ijk}\,\partial_j\!\left(\psi_r\,\partial_k Z_h\right)$, and the theorem of Gauss yields
\begin{equation}\label{eq:boundary3d}
\int\limits_{T} \epsilon_{ijk}\,\partial_j\psi_r\,\partial_k Z_h\,d\bx
 = \int\limits_{\partial T} \epsilon_{ijk}\,n_j\,\psi_r\,\partial_k Z_h\,dS,
\end{equation}
where $n_j$ is the outward unit normal vector; on a pyramid the functions of $\cW_h^{N+1}$ are continuous and have bounded
derivatives, so that the theorem applies there as well. The vector $\epsilon_{ijk}\,n_j\,\partial_k Z_h$ contains only derivatives
of $Z_h$ which are tangential to the face. Since the mesh is conforming, the boundary-extrapolated values of $\psi_r$ and of $Z_h$
on a common face of two elements are the same from both sides, hence also the tangential derivatives of $Z_h$, while the two
normal vectors are opposite; the faces need not be planar. The two contributions \eqref{eq:boundary3d} of this face therefore
cancel in the sum over the elements, and the faces on the boundary of $\Omega$ do not contribute, because $\psi_r$ vanishes there.
Corollary~\ref{cor:identities} follows as before, and so does Corollary~\ref{cor:freestream}: the components of the element
mappings belong to the spaces of the same kind of the degree $M\le N+1$, so that the restrictions of the coordinate functions to
the elements belong to the continuous spaces on the elements, and \eqref{eq:exactint3d} with $x_l$ in the place of $Z_h$, for
$l\neq j$ and the index $i$ different from $j$ and $l$, gives \eqref{eq:fslocal}.
\end{proof}

Remark~\ref{rem:pointwise} holds in three space dimensions as well, with faces in the place of edges.

\begin{remark}[Values in the quadrature points in three space dimensions]\label{rem:points3d}
The variant of Remark~\ref{rem:points} requires only (Q2$'$), i.e. the Gauss-Legendre formula with
$n=N+1+\lceil M/2\rceil$ points per direction, which are $N+2$ points on straight and $\lceil 3(N+1)/2\rceil$ points on
isoparametric elements. In contrast with two space dimensions, $N+1$ points are in general not sufficient, because the geometry
of the element enters into the integrand of \eqref{eq:exactint3d}. With these numbers of points the discrete gradient vanishes
only for constants.
\end{remark}

\section{Compatible CG-DG schemes on mixed straight and curved meshes}\label{sec:schemes}

We consider the three hyperbolic systems with involutions of \cite{CompatibleDG1}, now with the density, the sound speed, the light
speed and the cleaning speed written out. As in \cite{CompatibleDG1} each system contains a pair of equations: the first one is
a consequence of the definition of a field as the gradient or the curl of a potential and carries the involution, and its field is
discretized in the DG space. The second one is the Euler-Lagrange equation of a variational principle, and its field is discretized in the continuous finite element space. Each system implies the conservation of its total energy density $\mathcal{E}$ as an extra
conservation law.

\subsection{Linear acoustics}

With the constant density $\rho>0$ and the sound speed $c>0$ the equations of linear acoustics read
\begin{eqnarray}
\rho\,\frac{\partial\mathbf{v}}{\partial t}+\nabla p &=& 0, \label{eq:ac.v}\\
\frac{\partial p}{\partial t}+\rho c^2\,\nabla\cdot\mathbf{v} &=& 0. \label{eq:ac.p}
\end{eqnarray}
As a consequence, we get the energy evolution equation with
$\mathcal{E} = \frac{1}{2}\,\rho\,|\mathbf{v}|^2+{p^2}/({2\rho c^2})$:
\begin{equation}
    \frac{\partial\mathcal{E}}{\partial t}+\nabla\cdot\left(p\,\mathbf{v}\right)= 0,
\label{eq:acoustics}
\end{equation}
which follows from the scalar product of \eqref{eq:ac.v} with $\mathbf{v}$ plus
\eqref{eq:ac.p} times $p/(\rho c^2)$. The velocity satisfies the involution $\nabla\times\mathbf{v}=0$. The discrete velocity $\mathbf{v}_h$ is therefore 
sought in the DG space $\cU_h^N$ and the pressure $p_h$ in the continuous finite element space $\cW_h^{N+1}$.

\subsection{Vacuum Maxwell equations}

With the light speed $c>0$ the vacuum Maxwell equations read
\begin{eqnarray}
\frac{\partial\mathbf{B}}{\partial t}+\nabla\times\mathbf{E} &=& 0, \label{eq:mx.B}\\
\frac{\partial\mathbf{E}}{\partial t}-c^2\,\nabla\times\mathbf{B} &=& 0. \label{eq:mx.E}
\end{eqnarray}
As a consequence, we obtain the evolution equation for the energy density 
$\mathcal{E} = \frac{1}{2}\,|\mathbf{B}|^2+{|\mathbf{E}|^2}/({2c^2})$
\begin{equation}
    \frac{\partial\mathcal{E}}{\partial t}+\nabla\cdot\left(\mathbf{E}\times\mathbf{B}\right) = 0,
\label{eq:maxwell}
\end{equation}
where \eqref{eq:maxwell} follows from $\mathbf{B}\cdot$\eqref{eq:mx.B}$\,+\,\mathbf{E}\cdot$\eqref{eq:mx.E}$/c^2$ and the identity
$\nabla\cdot(\mathbf{E}\times\mathbf{B})=\mathbf{B}\cdot\nabla\times\mathbf{E}-\mathbf{E}\cdot\nabla\times\mathbf{B}$. The system
satisfies the involutions $\nabla\cdot\mathbf{B}=0$ and $\nabla\cdot\mathbf{E}=0$. The magnetic field $\mathbf{B}_h$ is sought in
$\cU_h^N$ and the electric field $\mathbf{E}_h$ in $\cW_h^{N+1}$. Following \cite{CompatibleDG1}, we only require $\nabla \cdot \mathbf{B}$ to be satisfied exactly at the discrete level, unlike \cite{CompatibleDG2}, where also $\nabla \cdot \mathbf{E}$ was satisfied pointwise by the discretization.

\subsection{Maxwell-GLM system}

The Maxwell-GLM system of \cite{MunzGLM} with the light speed $c$ and the cleaning speed $c_h>0$, written as in
\cite{CompatibleDG1} with the cleaning scalars $p$ and $q$, reads
\begin{eqnarray}
\frac{\partial\mathbf{B}}{\partial t}+\nabla\times\mathbf{E}+\nabla p &=& 0, \label{eq:glm.B}\\
\frac{\partial p}{\partial t}+c_h^2\,\nabla\cdot\mathbf{B} &=& 0, \label{eq:glm.p}\\
\frac{\partial\mathbf{E}}{\partial t}-c^2\,\nabla\times\mathbf{B}+\nabla q &=& 0, \label{eq:glm.E}\\
\frac{\partial q}{\partial t}+c_h^2\,\nabla\cdot\mathbf{E} &=& 0. \label{eq:glm.q}
\end{eqnarray}
As a consequence of this system, we obtain the evolution equation for the total energy density of the Maxwell-GLM system 
$\mathcal{E} = \frac{1}{2}\,|\mathbf{B}|^2+p^2/(2c_h^2)+|\mathbf{E}|^2/(2c^2)+q^2/(2c^2c_h^2)$ as
\begin{equation}
\frac{\partial\mathcal{E}}{\partial t}+\nabla\cdot\left(\mathbf{E}\times\mathbf{B}+p\,\mathbf{B}+\frac{q\,\mathbf{E}}{c^2}\right) = 0,
\label{eq:glm}
\end{equation}
which follows from $\mathbf{B}\cdot$\eqref{eq:glm.B}$\,+\,p\,$\eqref{eq:glm.p}$/c_h^2\,+\,\mathbf{E}\cdot$\eqref{eq:glm.E}$/c^2\,+\,q\,$\eqref{eq:glm.q}$/(c^2c_h^2)$
and the identity for $\nabla\cdot(\mathbf{E}\times\mathbf{B})$ used for \eqref{eq:maxwell}.
The divergence of $\mathbf{B}$ and of $\mathbf{E}$ is transported with the speed $c_h$. For Maxwell-type initial data, $p=q=0$,
$\nabla\cdot\mathbf{B}=0$ and $\nabla\cdot\mathbf{E}=0$, the solution is the one of \eqref{eq:mx.B}, \eqref{eq:mx.E}; for
acoustic-type initial data, $\mathbf{E}=0$, $q=0$ and $\nabla\times\mathbf{B}=0$, the fields $\mathbf{E}$ and $q$ remain zero and
$\mathbf{B}$ remains curl-free. As in \cite{CompatibleDG1}, $\mathbf{B}_h$ and $q_h$ are sought in $\cU_h^N$ and $p_h$ and
$\mathbf{E}_h$ in $\cW_h^{N+1}$. As such the discrete magnetic field can be either curl-free or divergence-free, according to the chosen initial condition, without having to change approximation space.

\subsection{Semi-discrete schemes and discrete energy conservation}

We collect the degrees of freedom of the continuous fields in the vector $X$ and the coefficients of the DG fields, in the DG space
\eqref{eq:U} or \eqref{eq:U3} of each element, in the vector $Y$. The compatible schemes of \cite{CompatibleDG1} then have for all
three systems the semi-discrete form
\begin{equation}\label{eq:semidiscrete}
\Sigma_Y\,\frac{dY}{dt} = -\,\mathbf{C}\,X, \qquad \Sigma_X\,\mathbf{M}\,\frac{dX}{dt} = \mathbf{C}^T\mathbf{D}\,Y,
\end{equation}
where $\mathbf{M}$ is the mass matrix of the continuous space, computed exactly, $\mathbf{D}$ the block diagonal matrix of the mass
matrices \eqref{eq:DK} of the elements, and $\mathbf{C}$ the primary discrete gradient, curl or divergence assembled from the
operators $G_{crm}$ of \eqref{eq:exact}, which by Proposition~\ref{prop:exact} are the exact derivatives of the continuous fields
inside every element, straight or curved: $\mathbf{C}X=\nabla p_h$ for acoustics with $\Sigma_Y=\rho$ and $\Sigma_X=1/(\rho c^2)$;
$\mathbf{C}X=\nabla\times\mathbf{E}_h$ for the Maxwell equations with $\Sigma_Y=1$ and $\Sigma_X=1/c^2$; and
$\mathbf{C}X=\left(\nabla\times\mathbf{E}_h+\nabla p_h,\ \nabla\cdot\mathbf{E}_h/c^2\right)$ for the Maxwell-GLM system with
$\Sigma_Y=\textnormal{diag}\left(1,\,1/(c^2c_h^2)\right)$ for $(\mathbf{B},q)$ and $\Sigma_X=\textnormal{diag}\left(1/c_h^2,\,1/c^2\right)$
for $(p,\mathbf{E})$. Since $\mathbf{D}\,G=K$, the product $\mathbf{C}^T\mathbf{D}$ contains only the stiffness tensor: $-\mathbf{C}^T\mathbf{D}$ is the dual
discrete divergence and gradient \eqref{eq:dual} of \cite{CompatibleDG1}, and $\mathbf{C}^T\mathbf{D}$ the dual discrete curl, since the
transposition of the curl exchanges the two vector indices of the Levi-Civita symbol and brings in a second minus sign. The discrete
total energy
\begin{equation}\label{eq:energy}
\mathcal{E}_h = \frac{1}{2}\,Y^T\Sigma_Y\,\mathbf{D}\,Y + \frac{1}{2}\,X^T\Sigma_X\,\mathbf{M}\,X,
\end{equation}
which is the energy density $\mathcal{E}$ of \eqref{eq:acoustics}, \eqref{eq:maxwell} and \eqref{eq:glm} of the discrete fields, integrated with the DG mass matrix $\mathbf{D}$ of the discrete scalar product \eqref{eq:product}, is conserved
exactly, $d\mathcal{E}_h/dt = -Y^T\mathbf{D}\,\mathbf{C}X + X^T\mathbf{C}^T\mathbf{D}\,Y = 0$, on every
conforming mesh, straight, curved or mixed, with periodic boundaries. On all elements whose Jacobian determinant is not constant, curved ones as well as straight
quadrilaterals which are not parallelograms and non-affine elements in three space dimensions, the quadrature formula does not
integrate the rational functions of the DG space exactly, so that $\mathcal{E}_h$ is the discrete counterpart of the integral of
$\mathcal{E}$, and it is this discrete energy which is conserved. The DG fields change only by discrete gradients and curls of
continuous fields. In acoustics $\mathbf{v}_h$ changes by $-\nabla p_h/\rho$, so that its dual discrete curl remains constant by
\eqref{eq:rotgrad}; with the Maxwell equations $\mathbf{B}_h$ changes by $-\nabla\times\mathbf{E}_h$, and its dual discrete
divergence remains constant by \eqref{eq:divrot}. For the Maxwell-GLM system the dual discrete divergence of $\mathbf{B}_h$ remains
zero and $p_h$ remains zero for Maxwell-type data, $\mathbf{B}_h=\nabla\times\bA_h$ and $p=q=0$, and the dual discrete curl of
$\mathbf{B}_h$ remains zero and $\mathbf{E}_h$, $q_h$ remain zero for acoustic-type data, $\mathbf{B}_h=\nabla Z_h$, $\mathbf{E}=0$ and
$q=0$, see also Remark~\ref{rem:pointwise}. These arguments use only \eqref{eq:semidiscrete} and the discrete Schwarz theorem and
hold on mixed meshes of straight and curved elements of all types in two and three space dimensions. By
Corollary~\ref{cor:freestream} the schemes are also free-stream preserving on all these meshes: for constant fields
$\mathbf{C}X=0$ and $\mathbf{C}^T\mathbf{D}\,Y=0$, so that with periodic boundaries constant states are stationary solutions of
\eqref{eq:semidiscrete}, which the time discretizations below keep exactly; on a domain which is not periodic the second relation
holds in the rows of the basis functions which vanish on the boundary of $\Omega$.

\subsection{Time discretization}

In time we use the Crank-Nicolson scheme of \cite{CompatibleDG1} and, in the convergence studies, the continuous Galerkin method in
time of degree $N_t$ on each time step, with the Gauss-Lobatto points as nodes and a test space of degree $N_t-1$ (space-time CG),
see \cite{DumbserPerugiaZampa} for space-time CG and DG methods of arbitrary order for wave systems. The space-time CG method is
the Crank-Nicolson scheme for $N_t=1$ and, like the latter, conserves the quadratic invariant \eqref{eq:energy} of the linear
system \eqref{eq:semidiscrete} exactly, while the space-time DG method, with an upwind jump at the beginning of each time step, is
dissipative. In both cases the DG unknowns are eliminated as in \cite{CompatibleDG1}. For the
Crank-Nicolson scheme this gives the symmetric positive definite system
\begin{equation}\label{eq:schur}
\left(\Sigma_X\mathbf{M}+\frac{\Delta t^2}{4}\,\mathbf{C}^T\mathbf{D}\,\Sigma_Y^{-1}\mathbf{C}\right)X^{n+1} = \Sigma_X\mathbf{M}X^n
+\Delta t\,\mathbf{C}^T\mathbf{D}\,Y^n-\frac{\Delta t^2}{4}\,\mathbf{C}^T\mathbf{D}\,\Sigma_Y^{-1}\mathbf{C}\,X^n
\end{equation}
for the continuous fields, followed by $Y^{n+1} = Y^n-\frac{\Delta t}{2}\,\Sigma_Y^{-1}\mathbf{C}\left(X^n+X^{n+1}\right)$.
A practical consequence of \eqref{eq:schur} is that the dimension of the global linear system is determined entirely by the
degrees of freedom of the \textit{continuous} fields. The necessary enrichment of the DG space on curved elements increases the local storage and
arithmetic, while the DG fields are recovered independently on each element by applying the precomputed primary nabla operators.
The space-time method leads to a system of the same structure for the $N_t$ time levels of $X$, which decouples in the eigenvectors of
the matrix of the time discretization into systems of the form \eqref{eq:schur} with complex coefficients. The matrix
$\mathbf{C}^T\mathbf{D}\,\Sigma_Y^{-1}\mathbf{C}$ is assembled from local matrices. For acoustics it is $\rho^{-1}\sum_k G_k^T\mathbf{D}\,G_k$
in the single component $p$. For the Maxwell-GLM system with $c_h=c$ on periodic meshes the mixed terms
$G_j^T\mathbf{D}\,G_k-G_k^T\mathbf{D}\,G_j$ cancel by the discrete Schwarz theorem, so that the system decouples into one system of
this kind per component. For the vacuum Maxwell equations the local blocks of the curl-curl operator are precomputed on each
element. For the space-time method one complex system is solved for each pair of complex conjugate eigenvalues
$\mu=r\,e^{i\theta}$ of the matrix of the time discretization, whose real parts are positive for the degrees $N_t$ used here. In
the form $\left(\mu\,\Sigma_X\mathbf{M}+\Delta t^2\mu^{-1}\,\mathbf{C}^T\mathbf{D}\,\Sigma_Y^{-1}\mathbf{C}\right)\hat{X}=\hat{R}$ the
real part of the system matrix, $\cos\theta\left(r\,\Sigma_X\mathbf{M}+\Delta t^2r^{-1}\,\mathbf{C}^T\mathbf{D}\,\Sigma_Y^{-1}\mathbf{C}\right)$,
is symmetric positive definite, while that of the matrix divided by $\mu$ is not in general, since the real part of $\mu^{-2}$ can
be negative, for instance for $\mu=4.2076\pm5.3148\,i$ with $N_t=4$. The system is written in real form and reduced to a
symmetric positive definite Schur complement system for the real part of the solution, which involves the inverse of this
real part. All systems are
solved by the conjugate gradient method, the Schur complement system with the real part of the matrix as preconditioner and all
others with diagonal preconditioning, except on the graded meshes of Section~\ref{sec:corner}, where \eqref{eq:schur} is solved
by a sparse direct method.

\subsection{Boundary conditions}\label{sec:bc}

Without boundary terms, the semi-discrete form \eqref{eq:semidiscrete} imposes on the boundary of a domain which is not periodic the
natural condition of the weak form of its second equation, that is $\mathbf{v}\cdot\mathbf{n}=0$ for acoustics, a sound-hard
wall, and $\mathbf{n}\times\mathbf{B}=0$ for the Maxwell equations. For the scattering problem of Section~\ref{sec:scattering} two
further conditions are needed in two space dimensions. In the polarization $\mathbf{E}=(0,0,E_3)^T$, $\mathbf{B}=(B_1,B_2,0)^T$,
which is decoupled from the components $E_1$, $E_2$ and $B_3$ also at the discrete level, the condition $\mathbf{n}\times\mathbf{E}=0$
of a perfectly conducting wall reduces to $E_3=0$; it is imposed as an essential boundary condition, i.e. the degrees of freedom of
$E_{3,h}$ on the wall are set to zero and removed from the system. On the far-field boundary $\Gamma_\infty$ the first-order
absorbing boundary condition of \cite{EngquistMajda} takes the incoming characteristic variable from a given incident wave, denoted
by the index in, and leaves the outgoing one free. In the weak form of the second equation of acoustics and of the Maxwell
equations this gives the normal fluxes
\begin{eqnarray}
\left(\mathbf{v}\cdot\mathbf{n}\right)^{\ast} &=& \mathbf{v}_{\textnormal{in}}\cdot\mathbf{n}+\frac{p-p_{\textnormal{in}}}{\rho c}, \label{eq:abc.ac}\\
\left(\mathbf{n}\times\mathbf{B}\right)_3^{\ast} &=& \left(\mathbf{n}\times\mathbf{B}_{\textnormal{in}}\right)_3-\frac{E_3-E_{3,\textnormal{in}}}{c}, \label{eq:abc.mx}
\end{eqnarray}
which involve the continuous field only. With the boundary mass matrix $(\mathbf{M}_\Gamma)_{rs}=\int_{\Gamma_\infty}\psi_r\,\psi_s\,dS$,
which acts on $p_h$ resp. on the component $E_{3,h}$, the second equation of \eqref{eq:semidiscrete} becomes
\begin{equation}\label{eq:semidiscretebc}
\Sigma_X\,\mathbf{M}\,\frac{dX}{dt}+\Sigma_\Gamma\,\mathbf{M}_\Gamma X = \mathbf{C}^T\mathbf{D}\,Y+b(t),
\end{equation}
with $\Sigma_\Gamma=1/(\rho c)$ and $b_r=\int_{\Gamma_\infty}\psi_r\left(p_{\textnormal{in}}/(\rho c)-\mathbf{v}_{\textnormal{in}}\cdot\mathbf{n}\right)dS$
for acoustics and with $\Sigma_\Gamma=1/c$ and $b_r=\int_{\Gamma_\infty}\psi_r\left(E_{3,\textnormal{in}}/c+(\mathbf{n}\times\mathbf{B}_{\textnormal{in}})_3\right)dS$
for the Maxwell equations, and the energy \eqref{eq:energy} satisfies the balance
\begin{equation}\label{eq:energybalance}
\frac{d\mathcal{E}_h}{dt} = -\Sigma_\Gamma\,X^T\mathbf{M}_\Gamma X+X^T b(t),
\end{equation}
so that in the absence of an incident wave energy can only leave the domain. In the Crank-Nicolson scheme the matrix
$\frac{\Delta t}{2}\Sigma_\Gamma\mathbf{M}_\Gamma$ is added to the matrix of \eqref{eq:schur} and subtracted on its right-hand side,
which in addition contains $\frac{\Delta t}{2}\left(b^n+b^{n+1}\right)$; the system remains symmetric and positive definite, and
the discrete energy satisfies the balance exactly,
\begin{equation}\label{eq:energybalancecn}
\mathcal{E}_h^{n+1}-\mathcal{E}_h^n = \Delta t\left(-\Sigma_\Gamma\,\bar{X}^T\mathbf{M}_\Gamma\bar{X}+\bar{X}^T\,\frac{b^n+b^{n+1}}{2}\right),
\qquad \bar{X}=\frac{1}{2}\left(X^n+X^{n+1}\right).
\end{equation}
The DG fields still change only by $\mathbf{C}X$. Starting from rest, $\mathbf{v}_h=\nabla\Phi_h$ and
$\mathbf{B}_h=\nabla\times(A_h\,\mathbf{e}_3)$ at all times, where $\Phi_h$ and $A_h$ are the sums of $-\Delta t\,\bar{p}_h/\rho$
and of $-\Delta t\,\bar{E}_{3,h}$ over the time steps, with the averages $\bar{p}_h$ and $\bar{E}_{3,h}$ of the two time levels of
each step, and belong to $\cW_h^{N+1}$. By Remark~\ref{rem:pointwise} $\mathbf{v}_h$ is therefore curl-free and $\mathbf{B}_h$
divergence-free in the sense of distributions. For a basis function $\psi_r$ which does not vanish on $\partial\Omega$, however,
the edges on $\partial\Omega$ contribute to the sum of \eqref{eq:boundary} over the elements, and the corresponding entries of
\eqref{eq:dual} contain a boundary integral of the field over $\partial\Omega$, which is not an error. In Section~\ref{sec:scattering} the curl and the
divergence errors are therefore measured as the discrete curl and divergence in $\Omega$, tested with all basis functions,
\begin{eqnarray}
\epsilon_c(\bA_h) &=& \max_{r,i}\ \Big| \int\limits_{\partial\Omega}\psi_r\,\epsilon_{ijk}\,n_j A_k\,dS-\sum_T \epsilon_{ijk}\left<\partial_j\psi_r, A_k\right>_T \Big|, \label{eq:involerrbc}\\
\epsilon_d(\bA_h) &=& \max_{r}\ \Big| \int\limits_{\partial\Omega}\psi_r\,n_j A_j\,dS-\sum_T \left<\partial_j\psi_r, A_j\right>_T \Big|, \label{eq:involerrbcd}
\end{eqnarray}
which coincide with \eqref{eq:involerr} on periodic meshes. For $\bA_h=\nabla\Phi_h$ resp. $\bA_h=\nabla\times(A_h\mathbf{e}_3)$ the
boundary integrand is $\psi_r$ times the derivative of $\Phi_h$ resp. $A_h$ along the boundary, a polynomial in the parameter of the
isoparametric boundary edge, which a Gauss formula with at least $N+1$ points on the edge integrates exactly, and both quantities vanish
by the argument of the proof of Theorem~\ref{thm:schwarz}. On the perfectly conducting wall $A_h$ is constant, and the boundary
integral of \eqref{eq:involerrbcd} vanishes there.

\section{Numerical experiments}\label{sec:experiments}

In all experiments $\rho=c=c_h=1$. The schemes of Section~\ref{sec:schemes} are implemented in Fortran for conforming meshes of triangles and quadrilaterals and of
tetrahedra, hexahedra, prisms and pyramids, which are read as straight meshes in the GAMBIT neutral format. The curved meshes are
generated inside the code: the nodes of the continuous space of degree $N+1$ of every straight element are moved by the smooth map
\begin{equation}\label{eq:curvmap}
\bx \ \mapsto \ \bx + a\,w(x_1)\,\prod_{i=1}^{d}\sin\left(2\pi\,\frac{x_i-x_i^L}{L}\right)(1,\dots,1)^T,
\end{equation}
where $\Omega=\prod_i[x_i^L,x_i^L+L]$ is the computational domain and $a=0.05\,L$, and the element mapping is the interpolant of
degree $M=N+1$ through the moved nodes. Since the map is the same for all elements, the curved mesh is conforming, and every node,
including the nodes in the interior of the elements, is the image of the corresponding node of the straight element, so that the
isoparametric interpolant approximates the map with its full order. With $w=1$ all elements are curved (curved meshes). With
$w(x_1)=\sin^2\left(2\pi(x_1-x_1^L)/L\right)$ for $x_1<x_1^L+L/2$ and $w=0$ otherwise only the elements in the left half of the
domain are curved, and the mesh contains straight and curved elements of all types (mixed meshes). The displacement vanishes on
the boundary of $\Omega$, where the map is the identity, and all meshes except those of Sections~\ref{sec:scattering} and \ref{sec:corner} are periodic. The straight meshes are obtained from $N_x^d$ Cartesian cells whose interior vertices are
displaced randomly by up to 15 per cent of the cell size. In two space dimensions a cell is a quadrilateral or two triangles, and
the hybrid meshes are a chessboard of both. In three space dimensions a cell is a hexahedron, two prisms, six pyramids with a common
apex close to the centre of the cell, or the twelve tetrahedra obtained by splitting these pyramids, and in the hybrid meshes a cell
is a hexahedron or six pyramids, and the two pyramids with a common base in two adjacent pyramid cells are either both kept or
both split into two tetrahedra, at random. The DG
space is the one of Tables~\ref{tab:spaces} and \ref{tab:spaces3d}, chosen element by element, with $n=n_{\min}$ Gauss points
per direction. As in \cite{CompatibleDG1} the curl error and the divergence error of a DG vector field $\bA_h$ are the largest
entries of its dual discrete curl and divergence,
\begin{equation}\label{eq:involerr}
\epsilon_c(\bA_h) = \max_{r,i}\ \Big| \sum_T \epsilon_{ijk}\left<\partial_j\psi_r, A_k\right>_T \Big|, \qquad
\epsilon_d(\bA_h) = \max_{r}\ \Big| \sum_T \left<\partial_j\psi_r, A_j\right>_T \Big|,
\end{equation}
over all basis functions $\psi_r$ of the continuous space.

\subsection{Convergence in two space dimensions}\label{sec:conv2d}

We repeat the convergence study of \cite{CompatibleDG1} for the Maxwell-GLM system \eqref{eq:glm.B}--\eqref{eq:glm.q}: the plane wave
$\mathbf{B}=\mathbf{B}_0\,s$, $p=p_0\,s$, $\mathbf{E}=\mathbf{E}_0\,s$, $q=q_0\,s$ with $s=\sin\left(\pi(x_1-x_2)\right)$,
$\mathbf{B}_0=(0.25b,-0.25b,1)^T$, $\mathbf{E}_0=(1.5b,0.5b,0)^T$, $p_0=0.25$, $q_0=0.5$ and $b=\sqrt{2}/2$ on $\Omega=[-1,1]^2$ with
periodic boundaries, which returns to its initial state at $t=\sqrt{2}$. The time integration is the space-time CG method \cite{DumbserPerugiaZampa} of
degree $N_t=N+1$ with $\Delta t=0.5\,h$, $h=2/N_x$, whose temporal error is negligible here, so that the tables show the spatial
error. Tables~\ref{tab:conv2d_quad} and \ref{tab:conv2d_tri} contain the $L^2$ errors at $t=\sqrt{2}$ on curved meshes of
quadrilaterals and of triangles, Table~\ref{tab:conv2d_mixed} on the mixed hybrid meshes with straight and curved triangles and
quadrilaterals, and Table~\ref{tab:conv2d_straight} on straight triangles, the setting of \cite{CompatibleDG1}. The fields $p$ and
$\mathbf{E}$ of the continuous space of degree $N+1$ converge with the optimal order $N+2$ on all meshes. The DG fields $\mathbf{B}$
and $q$ converge with the order $N+1$ on straight triangles, where their space is $\PP_N$, and on the mixed meshes, whose straight
triangles have this space, and with the order $N+2$ on the curved meshes, where the DG space of Table~\ref{tab:spaces} is larger.
In all runs the total energy is conserved up to a relative error below $1.6\cdot10^{-12}$.

\begin{table}[htbp]
\centering
\caption{Maxwell-GLM plane wave, curved quadrilaterals ($N_x^2$ elements): $L^2$ errors at $t=\sqrt{2}$ and orders of $B_1$, $p$,
$E_1$ and $q$; space-time CG of degree $N+1$, $\Delta t=0.5\,h$.}\label{tab:conv2d_quad}
\footnotesize\setlength{\tabcolsep}{3.5pt}
\begin{tabular}{rrrcrcrcrc}
\toprule
$N_x$ & $N_{\textnormal{el}}$ & $L^2(B_1)$ & $\mathcal{O}(B_1)$ & $L^2(p)$ & $\mathcal{O}(p)$ & $L^2(E_1)$ & $\mathcal{O}(E_1)$ & $L^2(q)$ & $\mathcal{O}(q)$\\
\midrule
\multicolumn{10}{c}{$N=1$}\\
\midrule
4 & 16 & $7.6070\cdot 10^{-3}$ & -- & $1.6580\cdot 10^{-2}$ & -- & $7.0343\cdot 10^{-2}$ & -- & $3.0947\cdot 10^{-2}$ & --\\
8 & 64 & $4.5686\cdot 10^{-4}$ & 4.06 & $1.5409\cdot 10^{-3}$ & 3.43 & $6.5375\cdot 10^{-3}$ & 3.43 & $1.7379\cdot 10^{-3}$ & 4.15\\
16 & 256 & $4.1694\cdot 10^{-5}$ & 3.45 & $2.0507\cdot 10^{-4}$ & 2.91 & $8.7002\cdot 10^{-4}$ & 2.91 & $1.6588\cdot 10^{-4}$ & 3.39\\
32 & 1024 & $4.3676\cdot 10^{-6}$ & 3.25 & $2.5771\cdot 10^{-5}$ & 2.99 & $1.0934\cdot 10^{-4}$ & 2.99 & $1.8613\cdot 10^{-5}$ & 3.16\\
\midrule
\multicolumn{10}{c}{$N=2$}\\
\midrule
4 & 16 & $5.1000\cdot 10^{-4}$ & -- & $1.5988\cdot 10^{-3}$ & -- & $6.7830\cdot 10^{-3}$ & -- & $2.3144\cdot 10^{-3}$ & --\\
8 & 64 & $3.0921\cdot 10^{-5}$ & 4.04 & $9.1602\cdot 10^{-5}$ & 4.13 & $3.8863\cdot 10^{-4}$ & 4.13 & $1.3970\cdot 10^{-4}$ & 4.05\\
16 & 256 & $2.0053\cdot 10^{-6}$ & 3.95 & $5.4917\cdot 10^{-6}$ & 4.06 & $2.3299\cdot 10^{-5}$ & 4.06 & $9.0642\cdot 10^{-6}$ & 3.95\\
32 & 1024 & $1.1922\cdot 10^{-7}$ & 4.07 & $3.6759\cdot 10^{-7}$ & 3.90 & $1.5596\cdot 10^{-6}$ & 3.90 & $5.2925\cdot 10^{-7}$ & 4.10\\
\midrule
\multicolumn{10}{c}{$N=3$}\\
\midrule
4 & 16 & $3.1685\cdot 10^{-5}$ & -- & $8.9122\cdot 10^{-5}$ & -- & $3.7811\cdot 10^{-4}$ & -- & $1.3997\cdot 10^{-4}$ & --\\
8 & 64 & $9.9206\cdot 10^{-7}$ & 5.00 & $3.2335\cdot 10^{-6}$ & 4.78 & $1.3719\cdot 10^{-5}$ & 4.78 & $4.4335\cdot 10^{-6}$ & 4.98\\
16 & 256 & $3.1541\cdot 10^{-8}$ & 4.98 & $1.1895\cdot 10^{-7}$ & 4.76 & $5.0467\cdot 10^{-7}$ & 4.76 & $1.3901\cdot 10^{-7}$ & 5.00\\
32 & 1024 & $9.9636\cdot 10^{-10}$ & 4.98 & $3.7315\cdot 10^{-9}$ & 4.99 & $1.5831\cdot 10^{-8}$ & 4.99 & $4.3913\cdot 10^{-9}$ & 4.98\\
\bottomrule
\end{tabular}

\end{table}

\begin{table}[htbp]
\centering
\caption{Maxwell-GLM plane wave, curved triangles ($2N_x^2$ elements); quantities as in Table~\ref{tab:conv2d_quad}.}\label{tab:conv2d_tri}
\footnotesize\setlength{\tabcolsep}{3.5pt}
\begin{tabular}{rrrcrcrcrc}
\toprule
$N_x$ & $N_{\textnormal{el}}$ & $L^2(B_1)$ & $\mathcal{O}(B_1)$ & $L^2(p)$ & $\mathcal{O}(p)$ & $L^2(E_1)$ & $\mathcal{O}(E_1)$ & $L^2(q)$ & $\mathcal{O}(q)$\\
\midrule
\multicolumn{10}{c}{$N=1$}\\
\midrule
4 & 32 & $6.3768\cdot 10^{-3}$ & -- & $1.1045\cdot 10^{-2}$ & -- & $4.6860\cdot 10^{-2}$ & -- & $1.8862\cdot 10^{-2}$ & --\\
8 & 128 & $5.5400\cdot 10^{-4}$ & 3.52 & $1.2909\cdot 10^{-3}$ & 3.10 & $5.4768\cdot 10^{-3}$ & 3.10 & $1.6522\cdot 10^{-3}$ & 3.51\\
16 & 512 & $6.2028\cdot 10^{-5}$ & 3.16 & $1.5291\cdot 10^{-4}$ & 3.08 & $6.4876\cdot 10^{-4}$ & 3.08 & $1.8552\cdot 10^{-4}$ & 3.15\\
32 & 2048 & $7.6905\cdot 10^{-6}$ & 3.01 & $1.9489\cdot 10^{-5}$ & 2.97 & $8.2683\cdot 10^{-5}$ & 2.97 & $2.3325\cdot 10^{-5}$ & 2.99\\
\midrule
\multicolumn{10}{c}{$N=2$}\\
\midrule
4 & 32 & $3.1567\cdot 10^{-4}$ & -- & $9.7288\cdot 10^{-4}$ & -- & $4.1276\cdot 10^{-3}$ & -- & $1.1874\cdot 10^{-3}$ & --\\
8 & 128 & $2.2429\cdot 10^{-5}$ & 3.82 & $6.0386\cdot 10^{-5}$ & 4.01 & $2.5620\cdot 10^{-4}$ & 4.01 & $7.5637\cdot 10^{-5}$ & 3.97\\
16 & 512 & $1.3134\cdot 10^{-6}$ & 4.09 & $4.2291\cdot 10^{-6}$ & 3.84 & $1.7943\cdot 10^{-5}$ & 3.84 & $4.7452\cdot 10^{-6}$ & 3.99\\
32 & 2048 & $8.3214\cdot 10^{-8}$ & 3.98 & $2.4261\cdot 10^{-7}$ & 4.12 & $1.0293\cdot 10^{-6}$ & 4.12 & $3.1096\cdot 10^{-7}$ & 3.93\\
\midrule
\multicolumn{10}{c}{$N=3$}\\
\midrule
4 & 32 & $2.3496\cdot 10^{-5}$ & -- & $6.5650\cdot 10^{-5}$ & -- & $2.7853\cdot 10^{-4}$ & -- & $8.1828\cdot 10^{-5}$ & --\\
8 & 128 & $6.9594\cdot 10^{-7}$ & 5.08 & $2.4002\cdot 10^{-6}$ & 4.77 & $1.0183\cdot 10^{-5}$ & 4.77 & $2.3343\cdot 10^{-6}$ & 5.13\\
16 & 512 & $2.2289\cdot 10^{-8}$ & 4.96 & $8.5024\cdot 10^{-8}$ & 4.82 & $3.6073\cdot 10^{-7}$ & 4.82 & $7.6680\cdot 10^{-8}$ & 4.93\\
32 & 2048 & $7.5154\cdot 10^{-10}$ & 4.89 & $2.8278\cdot 10^{-9}$ & 4.91 & $1.1997\cdot 10^{-8}$ & 4.91 & $2.6185\cdot 10^{-9}$ & 4.87\\
\bottomrule
\end{tabular}

\end{table}

\begin{table}[htbp]
\centering
\caption{Maxwell-GLM plane wave, mixed hybrid meshes of straight and curved triangles and quadrilaterals ($N_x^2$ cells, half of
them two triangles, half of them one quadrilateral; curved elements in the left half of $\Omega$); quantities as in
Table~\ref{tab:conv2d_quad}.}\label{tab:conv2d_mixed}
\footnotesize\setlength{\tabcolsep}{3.5pt}
\begin{tabular}{rrrcrcrcrc}
\toprule
$N_x$ & $N_{\textnormal{el}}$ & $L^2(B_1)$ & $\mathcal{O}(B_1)$ & $L^2(p)$ & $\mathcal{O}(p)$ & $L^2(E_1)$ & $\mathcal{O}(E_1)$ & $L^2(q)$ & $\mathcal{O}(q)$\\
\midrule
\multicolumn{10}{c}{$N=1$}\\
\midrule
4 & 24 & $8.8249\cdot 10^{-3}$ & -- & $1.0081\cdot 10^{-2}$ & -- & $4.2772\cdot 10^{-2}$ & -- & $2.7158\cdot 10^{-2}$ & --\\
8 & 96 & $2.2193\cdot 10^{-3}$ & 1.99 & $1.2560\cdot 10^{-3}$ & 3.00 & $5.3289\cdot 10^{-3}$ & 3.00 & $6.3303\cdot 10^{-3}$ & 2.10\\
16 & 384 & $5.7356\cdot 10^{-4}$ & 1.95 & $1.5779\cdot 10^{-4}$ & 2.99 & $6.6943\cdot 10^{-4}$ & 2.99 & $1.6242\cdot 10^{-3}$ & 1.96\\
32 & 1536 & $1.5096\cdot 10^{-4}$ & 1.93 & $1.9809\cdot 10^{-5}$ & 2.99 & $8.4042\cdot 10^{-5}$ & 2.99 & $4.2710\cdot 10^{-4}$ & 1.93\\
\midrule
\multicolumn{10}{c}{$N=2$}\\
\midrule
4 & 24 & $1.3969\cdot 10^{-3}$ & -- & $1.5036\cdot 10^{-3}$ & -- & $6.3790\cdot 10^{-3}$ & -- & $4.1012\cdot 10^{-3}$ & --\\
8 & 96 & $1.5127\cdot 10^{-4}$ & 3.21 & $7.6383\cdot 10^{-5}$ & 4.30 & $3.2406\cdot 10^{-4}$ & 4.30 & $4.3361\cdot 10^{-4}$ & 3.24\\
16 & 384 & $2.1087\cdot 10^{-5}$ & 2.84 & $4.4902\cdot 10^{-6}$ & 4.09 & $1.9050\cdot 10^{-5}$ & 4.09 & $5.9815\cdot 10^{-5}$ & 2.86\\
32 & 1536 & $2.7625\cdot 10^{-6}$ & 2.93 & $2.8448\cdot 10^{-7}$ & 3.98 & $1.2069\cdot 10^{-6}$ & 3.98 & $7.8187\cdot 10^{-6}$ & 2.94\\
\midrule
\multicolumn{10}{c}{$N=3$}\\
\midrule
4 & 24 & $1.1797\cdot 10^{-4}$ & -- & $6.7865\cdot 10^{-5}$ & -- & $2.8793\cdot 10^{-4}$ & -- & $3.3792\cdot 10^{-4}$ & --\\
8 & 96 & $7.9188\cdot 10^{-6}$ & 3.90 & $2.8153\cdot 10^{-6}$ & 4.59 & $1.1944\cdot 10^{-5}$ & 4.59 & $2.2538\cdot 10^{-5}$ & 3.91\\
16 & 384 & $5.3406\cdot 10^{-7}$ & 3.89 & $9.8396\cdot 10^{-8}$ & 4.84 & $4.1746\cdot 10^{-7}$ & 4.84 & $1.5130\cdot 10^{-6}$ & 3.90\\
32 & 1536 & $3.6923\cdot 10^{-8}$ & 3.85 & $3.1413\cdot 10^{-9}$ & 4.97 & $1.3327\cdot 10^{-8}$ & 4.97 & $1.0447\cdot 10^{-7}$ & 3.86\\
\bottomrule
\end{tabular}

\end{table}

\begin{table}[htbp]
\centering
\caption{Maxwell-GLM plane wave, straight triangles ($2N_x^2$ elements); quantities as in Table~\ref{tab:conv2d_quad}.}\label{tab:conv2d_straight}
\footnotesize\setlength{\tabcolsep}{3.5pt}
\begin{tabular}{rrrcrcrcrc}
\toprule
$N_x$ & $N_{\textnormal{el}}$ & $L^2(B_1)$ & $\mathcal{O}(B_1)$ & $L^2(p)$ & $\mathcal{O}(p)$ & $L^2(E_1)$ & $\mathcal{O}(E_1)$ & $L^2(q)$ & $\mathcal{O}(q)$\\
\midrule
\multicolumn{10}{c}{$N=1$}\\
\midrule
4 & 32 & $1.9276\cdot 10^{-2}$ & -- & $1.0859\cdot 10^{-2}$ & -- & $4.6073\cdot 10^{-2}$ & -- & $5.4690\cdot 10^{-2}$ & --\\
8 & 128 & $4.9878\cdot 10^{-3}$ & 1.95 & $1.2731\cdot 10^{-3}$ & 3.09 & $5.4011\cdot 10^{-3}$ & 3.09 & $1.4114\cdot 10^{-2}$ & 1.95\\
16 & 512 & $1.2306\cdot 10^{-3}$ & 2.02 & $1.5093\cdot 10^{-4}$ & 3.08 & $6.4032\cdot 10^{-4}$ & 3.08 & $3.4810\cdot 10^{-3}$ & 2.02\\
32 & 2048 & $3.1163\cdot 10^{-4}$ & 1.98 & $1.9098\cdot 10^{-5}$ & 2.98 & $8.1026\cdot 10^{-5}$ & 2.98 & $8.8147\cdot 10^{-4}$ & 1.98\\
\midrule
\multicolumn{10}{c}{$N=2$}\\
\midrule
4 & 32 & $2.5398\cdot 10^{-3}$ & -- & $9.6080\cdot 10^{-4}$ & -- & $4.0763\cdot 10^{-3}$ & -- & $7.2115\cdot 10^{-3}$ & --\\
8 & 128 & $3.2854\cdot 10^{-4}$ & 2.95 & $6.1168\cdot 10^{-5}$ & 3.97 & $2.5951\cdot 10^{-4}$ & 3.97 & $9.3002\cdot 10^{-4}$ & 2.95\\
16 & 512 & $4.3926\cdot 10^{-5}$ & 2.90 & $4.5186\cdot 10^{-6}$ & 3.76 & $1.9171\cdot 10^{-5}$ & 3.76 & $1.2426\cdot 10^{-4}$ & 2.90\\
32 & 2048 & $5.6415\cdot 10^{-6}$ & 2.96 & $2.2421\cdot 10^{-7}$ & 4.33 & $9.5125\cdot 10^{-7}$ & 4.33 & $1.5958\cdot 10^{-5}$ & 2.96\\
\midrule
\multicolumn{10}{c}{$N=3$}\\
\midrule
4 & 32 & $2.7291\cdot 10^{-4}$ & -- & $6.7260\cdot 10^{-5}$ & -- & $2.8536\cdot 10^{-4}$ & -- & $7.7318\cdot 10^{-4}$ & --\\
8 & 128 & $1.9736\cdot 10^{-5}$ & 3.79 & $2.3835\cdot 10^{-6}$ & 4.82 & $1.0112\cdot 10^{-5}$ & 4.82 & $5.5833\cdot 10^{-5}$ & 3.79\\
16 & 512 & $1.2230\cdot 10^{-6}$ & 4.01 & $8.4349\cdot 10^{-8}$ & 4.82 & $3.5786\cdot 10^{-7}$ & 4.82 & $3.4594\cdot 10^{-6}$ & 4.01\\
32 & 2048 & $7.8457\cdot 10^{-8}$ & 3.96 & $2.8055\cdot 10^{-9}$ & 4.91 & $1.1903\cdot 10^{-8}$ & 4.91 & $2.2191\cdot 10^{-7}$ & 3.96\\
\bottomrule
\end{tabular}

\end{table}

\subsection{Convergence in three space dimensions}\label{sec:conv3d}

In three space dimensions we use the plane wave in the direction $(1,1,1)$, $s=\sin\left(\pi(x_1+x_2+x_3)\right)$, with
$\mathbf{B}_0=(0.25,-0.5,0.75)^T$, $\mathbf{E}_0=(1,0.5,-0.5)^T$, $p_0=0.25$ and $q_0=0.5$ on $\Omega=[-1,1]^3$. All eight fields of
\eqref{eq:glm.B}--\eqref{eq:glm.q} satisfy the wave equation with unit speed in the direction of propagation, and since the wave length is
$2/\sqrt{3}$, the solution returns to its initial state at $t=2/\sqrt{3}$. The meshes are curved meshes of $n^3$ cells,
$h=2/n$, and the time integration is again the space-time CG method of degree $N+1$ with $\Delta t=0.5\,h$.
Tables~\ref{tab:conv3d_n1} and \ref{tab:conv3d_n2} contain the errors for $N=1$ and $N=2$. For $N=1$ the orders between $n=8$ and $n=16$ are close to
$N+2=3$ on all five meshes: between $2.9$ and $3.3$ for $p$ and $E_1$, and between $3.2$ and $3.8$ for $B_1$ and $q$. For $N=2$
the orders between $n=6$ and $n=8$ are between $4.1$ and $4.9$ on the hexahedra, the prisms and the hybrid mesh, and between $3.3$
and $3.9$ on the tetrahedra; for the pyramids the finest mesh is $n=6$, with orders between $3.8$ and $4.5$ from $n=4$ to $n=6$. The
relative error of the total energy remains below $2.1\cdot10^{-12}$ in all these runs.

\begin{table}[htbp]
\centering
\caption{Maxwell-GLM plane wave in three space dimensions, curved meshes, $N=1$: number $N_{\textnormal{el}}$ of elements, $L^2$
errors at $t=2/\sqrt{3}$ and orders of $B_1$, $p$, $E_1$ and $q$; space-time CG of degree $2$, $\Delta t=0.5\,h$.}\label{tab:conv3d_n1}
\footnotesize\setlength{\tabcolsep}{3.5pt}
\begin{tabular}{rrrcrcrcrc}
\toprule
$n$ & $N_{\textnormal{el}}$ & $L^2(B_1)$ & $\mathcal{O}(B_1)$ & $L^2(p)$ & $\mathcal{O}(p)$ & $L^2(E_1)$ & $\mathcal{O}(E_1)$ & $L^2(q)$ & $\mathcal{O}(q)$\\
\midrule
\multicolumn{10}{c}{curved hexahedra}\\
\midrule
2 & 8 & $5.6566\cdot 10^{-1}$ & -- & $3.4201\cdot 10^{-1}$ & -- & $9.3138\cdot 10^{-1}$ & -- & $7.8713\cdot 10^{-1}$ & --\\
4 & 64 & $9.7457\cdot 10^{-2}$ & 2.54 & $6.2196\cdot 10^{-2}$ & 2.46 & $1.4887\cdot 10^{-1}$ & 2.65 & $1.1493\cdot 10^{-1}$ & 2.78\\
8 & 512 & $8.7313\cdot 10^{-3}$ & 3.48 & $7.1296\cdot 10^{-3}$ & 3.12 & $2.3886\cdot 10^{-2}$ & 2.64 & $1.2389\cdot 10^{-2}$ & 3.21\\
16 & 4096 & $6.4947\cdot 10^{-4}$ & 3.75 & $8.0061\cdot 10^{-4}$ & 3.15 & $3.0359\cdot 10^{-3}$ & 2.98 & $9.3994\cdot 10^{-4}$ & 3.72\\
\midrule
\multicolumn{10}{c}{curved prisms}\\
\midrule
2 & 16 & $5.7244\cdot 10^{-1}$ & -- & $3.3251\cdot 10^{-1}$ & -- & $9.9898\cdot 10^{-1}$ & -- & $8.0620\cdot 10^{-1}$ & --\\
4 & 128 & $8.0630\cdot 10^{-2}$ & 2.83 & $5.4498\cdot 10^{-2}$ & 2.61 & $1.2588\cdot 10^{-1}$ & 2.99 & $9.9730\cdot 10^{-2}$ & 3.02\\
8 & 1024 & $7.8513\cdot 10^{-3}$ & 3.36 & $6.7129\cdot 10^{-3}$ & 3.02 & $2.2347\cdot 10^{-2}$ & 2.49 & $1.1504\cdot 10^{-2}$ & 3.12\\
16 & 8192 & $6.0275\cdot 10^{-4}$ & 3.70 & $7.1602\cdot 10^{-4}$ & 3.23 & $2.6795\cdot 10^{-3}$ & 3.06 & $9.0541\cdot 10^{-4}$ & 3.67\\
\midrule
\multicolumn{10}{c}{curved tetrahedra}\\
\midrule
2 & 96 & $6.6605\cdot 10^{-1}$ & -- & $5.0733\cdot 10^{-1}$ & -- & $1.6890\cdot 10^{0}$ & -- & $1.0174\cdot 10^{0}$ & --\\
4 & 768 & $1.2844\cdot 10^{-1}$ & 2.37 & $1.0090\cdot 10^{-1}$ & 2.33 & $2.1067\cdot 10^{-1}$ & 3.00 & $1.7913\cdot 10^{-1}$ & 2.51\\
8 & 6144 & $1.4377\cdot 10^{-2}$ & 3.16 & $1.2756\cdot 10^{-2}$ & 2.98 & $3.3283\cdot 10^{-2}$ & 2.66 & $1.9765\cdot 10^{-2}$ & 3.18\\
16 & 49152 & $1.4824\cdot 10^{-3}$ & 3.28 & $1.2811\cdot 10^{-3}$ & 3.32 & $4.2736\cdot 10^{-3}$ & 2.96 & $2.1163\cdot 10^{-3}$ & 3.22\\
\midrule
\multicolumn{10}{c}{curved pyramids}\\
\midrule
2 & 48 & $5.2082\cdot 10^{-1}$ & -- & $2.2915\cdot 10^{-1}$ & -- & $6.9980\cdot 10^{-1}$ & -- & $7.3088\cdot 10^{-1}$ & --\\
4 & 384 & $6.5231\cdot 10^{-2}$ & 3.00 & $5.5707\cdot 10^{-2}$ & 2.04 & $1.2197\cdot 10^{-1}$ & 2.52 & $8.5133\cdot 10^{-2}$ & 3.10\\
8 & 3072 & $7.5591\cdot 10^{-3}$ & 3.11 & $6.2041\cdot 10^{-3}$ & 3.17 & $1.9852\cdot 10^{-2}$ & 2.62 & $1.0460\cdot 10^{-2}$ & 3.02\\
16 & 24576 & $6.2406\cdot 10^{-4}$ & 3.60 & $6.6592\cdot 10^{-4}$ & 3.22 & $2.4410\cdot 10^{-3}$ & 3.02 & $8.9756\cdot 10^{-4}$ & 3.54\\
\midrule
\multicolumn{10}{c}{curved hybrid mesh of hexahedra, pyramids and tetrahedra}\\
\midrule
2 & 41 & $6.0722\cdot 10^{-1}$ & -- & $3.0807\cdot 10^{-1}$ & -- & $9.2223\cdot 10^{-1}$ & -- & $8.5164\cdot 10^{-1}$ & --\\
4 & 285 & $8.4460\cdot 10^{-2}$ & 2.85 & $6.4189\cdot 10^{-2}$ & 2.26 & $1.6320\cdot 10^{-1}$ & 2.50 & $1.1034\cdot 10^{-1}$ & 2.95\\
8 & 2254 & $8.7358\cdot 10^{-3}$ & 3.27 & $7.2528\cdot 10^{-3}$ & 3.15 & $2.3063\cdot 10^{-2}$ & 2.82 & $1.2226\cdot 10^{-2}$ & 3.17\\
16 & 17528 & $7.4280\cdot 10^{-4}$ & 3.56 & $8.0762\cdot 10^{-4}$ & 3.17 & $3.0051\cdot 10^{-3}$ & 2.94 & $1.0779\cdot 10^{-3}$ & 3.50\\
\bottomrule
\end{tabular}

\end{table}

\begin{table}[htbp]
\centering
\caption{As Table~\ref{tab:conv3d_n1}, for $N=2$ (space-time CG of degree $3$).}\label{tab:conv3d_n2}
\footnotesize\setlength{\tabcolsep}{3.5pt}
\begin{tabular}{rrrcrcrcrc}
\toprule
$n$ & $N_{\textnormal{el}}$ & $L^2(B_1)$ & $\mathcal{O}(B_1)$ & $L^2(p)$ & $\mathcal{O}(p)$ & $L^2(E_1)$ & $\mathcal{O}(E_1)$ & $L^2(q)$ & $\mathcal{O}(q)$\\
\midrule
\multicolumn{10}{c}{curved hexahedra}\\
\midrule
2 & 8 & $1.8732\cdot 10^{-1}$ & -- & $8.5623\cdot 10^{-2}$ & -- & $2.2338\cdot 10^{-1}$ & -- & $2.1430\cdot 10^{-1}$ & --\\
4 & 64 & $1.4627\cdot 10^{-2}$ & 3.68 & $1.0731\cdot 10^{-2}$ & 3.00 & $3.9407\cdot 10^{-2}$ & 2.50 & $2.0920\cdot 10^{-2}$ & 3.36\\
6 & 216 & $2.3296\cdot 10^{-3}$ & 4.53 & $2.4986\cdot 10^{-3}$ & 3.59 & $9.8219\cdot 10^{-3}$ & 3.43 & $3.3594\cdot 10^{-3}$ & 4.51\\
8 & 512 & $5.8419\cdot 10^{-4}$ & 4.81 & $7.6151\cdot 10^{-4}$ & 4.13 & $3.0139\cdot 10^{-3}$ & 4.11 & $8.7517\cdot 10^{-4}$ & 4.68\\
\midrule
\multicolumn{10}{c}{curved prisms}\\
\midrule
2 & 16 & $1.8342\cdot 10^{-1}$ & -- & $1.0304\cdot 10^{-1}$ & -- & $2.4261\cdot 10^{-1}$ & -- & $2.1749\cdot 10^{-1}$ & --\\
4 & 128 & $1.3969\cdot 10^{-2}$ & 3.71 & $1.0139\cdot 10^{-2}$ & 3.35 & $3.7663\cdot 10^{-2}$ & 2.69 & $2.0307\cdot 10^{-2}$ & 3.42\\
6 & 432 & $2.1814\cdot 10^{-3}$ & 4.58 & $2.2172\cdot 10^{-3}$ & 3.75 & $8.6048\cdot 10^{-3}$ & 3.64 & $3.0928\cdot 10^{-3}$ & 4.64\\
8 & 1024 & $5.2967\cdot 10^{-4}$ & 4.92 & $6.6778\cdot 10^{-4}$ & 4.17 & $2.6340\cdot 10^{-3}$ & 4.12 & $8.3090\cdot 10^{-4}$ & 4.57\\
\midrule
\multicolumn{10}{c}{curved tetrahedra}\\
\midrule
2 & 96 & $1.3497\cdot 10^{-1}$ & -- & $2.0171\cdot 10^{-1}$ & -- & $3.6886\cdot 10^{-1}$ & -- & $1.8560\cdot 10^{-1}$ & --\\
4 & 768 & $1.5188\cdot 10^{-2}$ & 3.15 & $1.4512\cdot 10^{-2}$ & 3.80 & $4.1478\cdot 10^{-2}$ & 3.15 & $2.0491\cdot 10^{-2}$ & 3.18\\
6 & 2592 & $3.3304\cdot 10^{-3}$ & 3.74 & $3.6970\cdot 10^{-3}$ & 3.37 & $1.2634\cdot 10^{-2}$ & 2.93 & $4.7319\cdot 10^{-3}$ & 3.61\\
8 & 6144 & $1.2338\cdot 10^{-3}$ & 3.45 & $1.2021\cdot 10^{-3}$ & 3.91 & $4.7035\cdot 10^{-3}$ & 3.43 & $1.8486\cdot 10^{-3}$ & 3.27\\
\midrule
\multicolumn{10}{c}{curved pyramids}\\
\midrule
2 & 48 & $1.0032\cdot 10^{-1}$ & -- & $1.1151\cdot 10^{-1}$ & -- & $2.5149\cdot 10^{-1}$ & -- & $1.3943\cdot 10^{-1}$ & --\\
4 & 384 & $1.0820\cdot 10^{-2}$ & 3.21 & $8.8613\cdot 10^{-3}$ & 3.65 & $3.2655\cdot 10^{-2}$ & 2.95 & $1.5166\cdot 10^{-2}$ & 3.20\\
6 & 1296 & $1.7605\cdot 10^{-3}$ & 4.48 & $1.8382\cdot 10^{-3}$ & 3.88 & $7.0882\cdot 10^{-3}$ & 3.77 & $2.5128\cdot 10^{-3}$ & 4.43\\
\midrule
\multicolumn{10}{c}{curved hybrid mesh of hexahedra, pyramids and tetrahedra}\\
\midrule
2 & 41 & $1.3190\cdot 10^{-1}$ & -- & $1.2192\cdot 10^{-1}$ & -- & $2.5911\cdot 10^{-1}$ & -- & $1.7001\cdot 10^{-1}$ & --\\
4 & 285 & $1.3110\cdot 10^{-2}$ & 3.33 & $1.0806\cdot 10^{-2}$ & 3.50 & $3.7939\cdot 10^{-2}$ & 2.77 & $1.7842\cdot 10^{-2}$ & 3.25\\
6 & 827 & $2.2789\cdot 10^{-3}$ & 4.32 & $2.3134\cdot 10^{-3}$ & 3.80 & $8.9590\cdot 10^{-3}$ & 3.56 & $3.4130\cdot 10^{-3}$ & 4.08\\
8 & 2254 & $6.2990\cdot 10^{-4}$ & 4.47 & $6.9817\cdot 10^{-4}$ & 4.16 & $2.7446\cdot 10^{-3}$ & 4.11 & $9.6182\cdot 10^{-4}$ & 4.40\\
\bottomrule
\end{tabular}

\end{table}

\FloatBarrier

\subsection{Energy conservation and involutions}\label{sec:energy}

\begin{figure}[htbp]
\centering
\begin{tabular}{cc}
\includegraphics[width=0.47\textwidth]{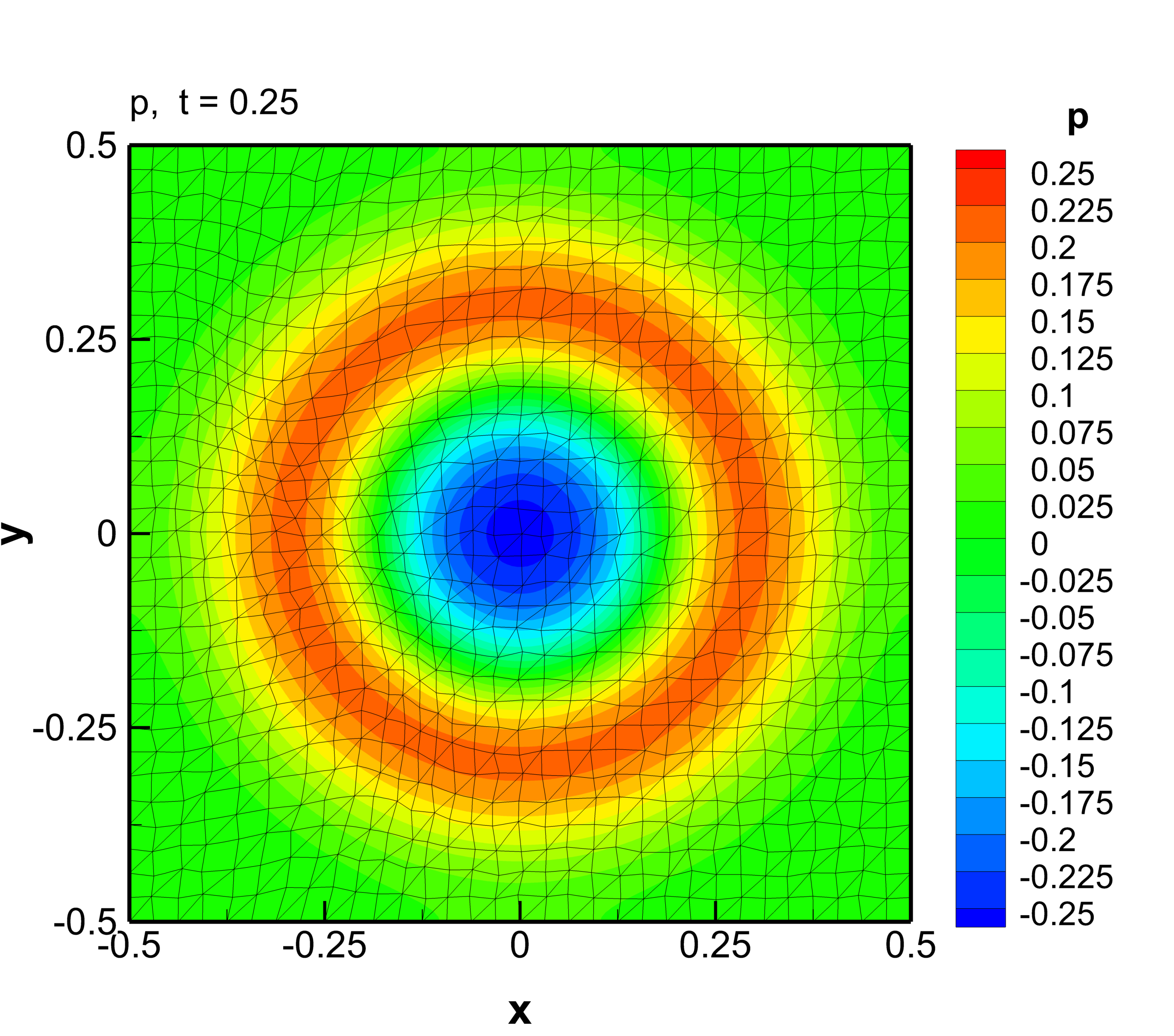} &
\includegraphics[width=0.47\textwidth]{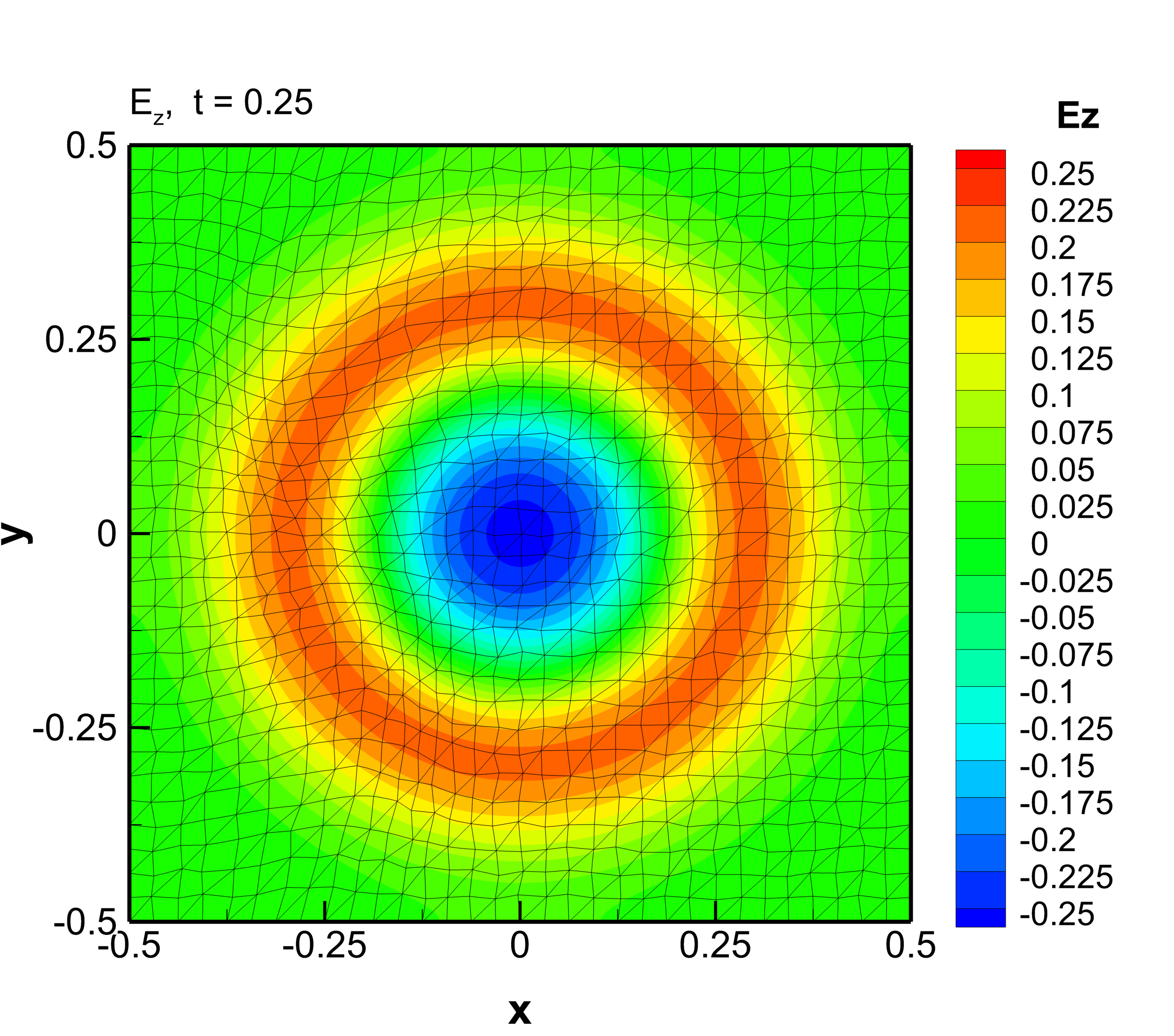}
\end{tabular}
\caption{Mixed hybrid mesh with $N_x=32$, $N=3$: pressure $p$ of the acoustic run (left) and $E_3$ of the Maxwell run (right) at
$t=0.25$, with the edges of the elements, which are curved in the left half of the domain.}\label{fig:fields2d}
\end{figure}

\begin{figure}[htbp]
\centering
\begin{tabular}{cc}
\includegraphics[width=0.47\textwidth]{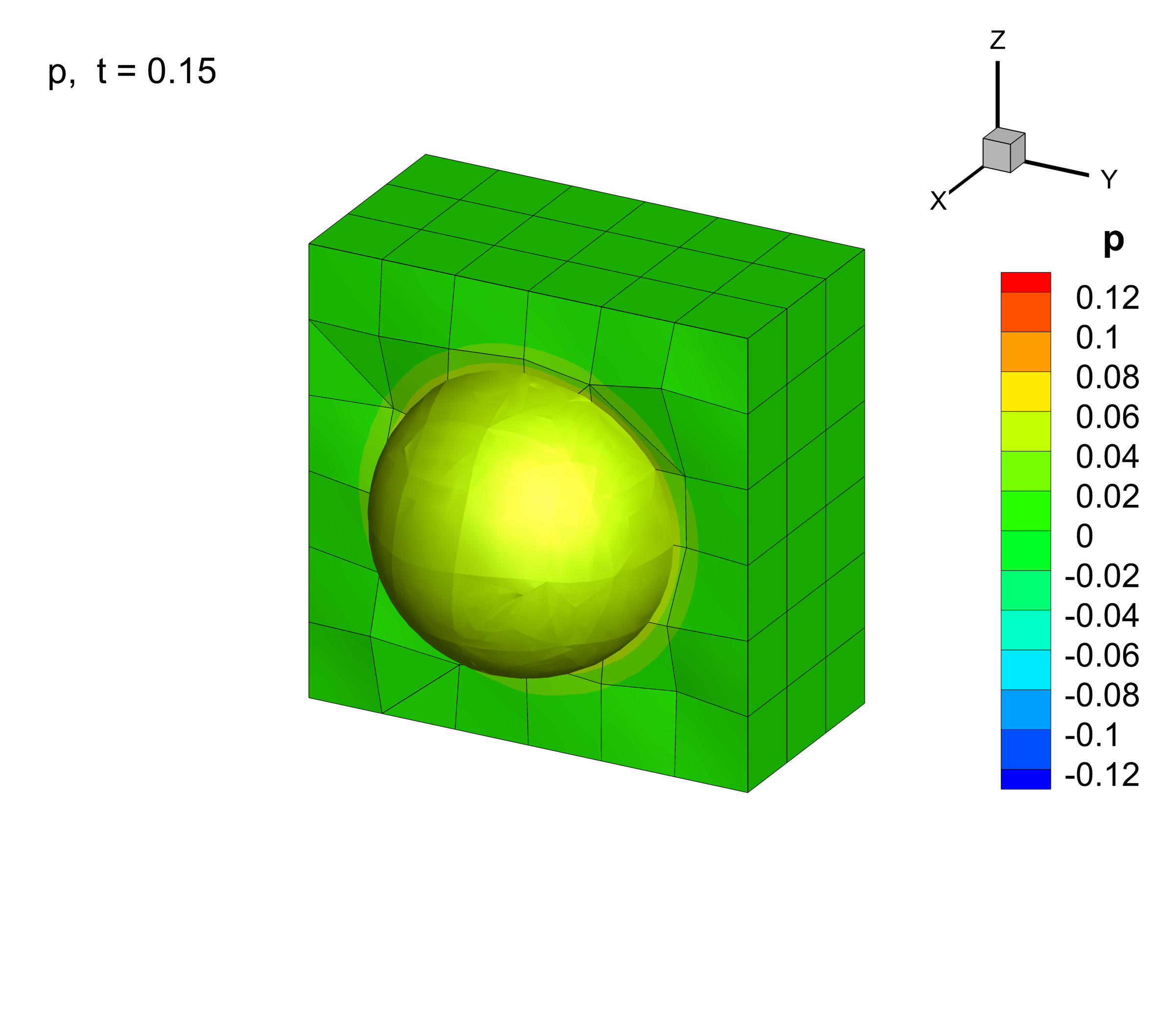} &
\includegraphics[width=0.47\textwidth]{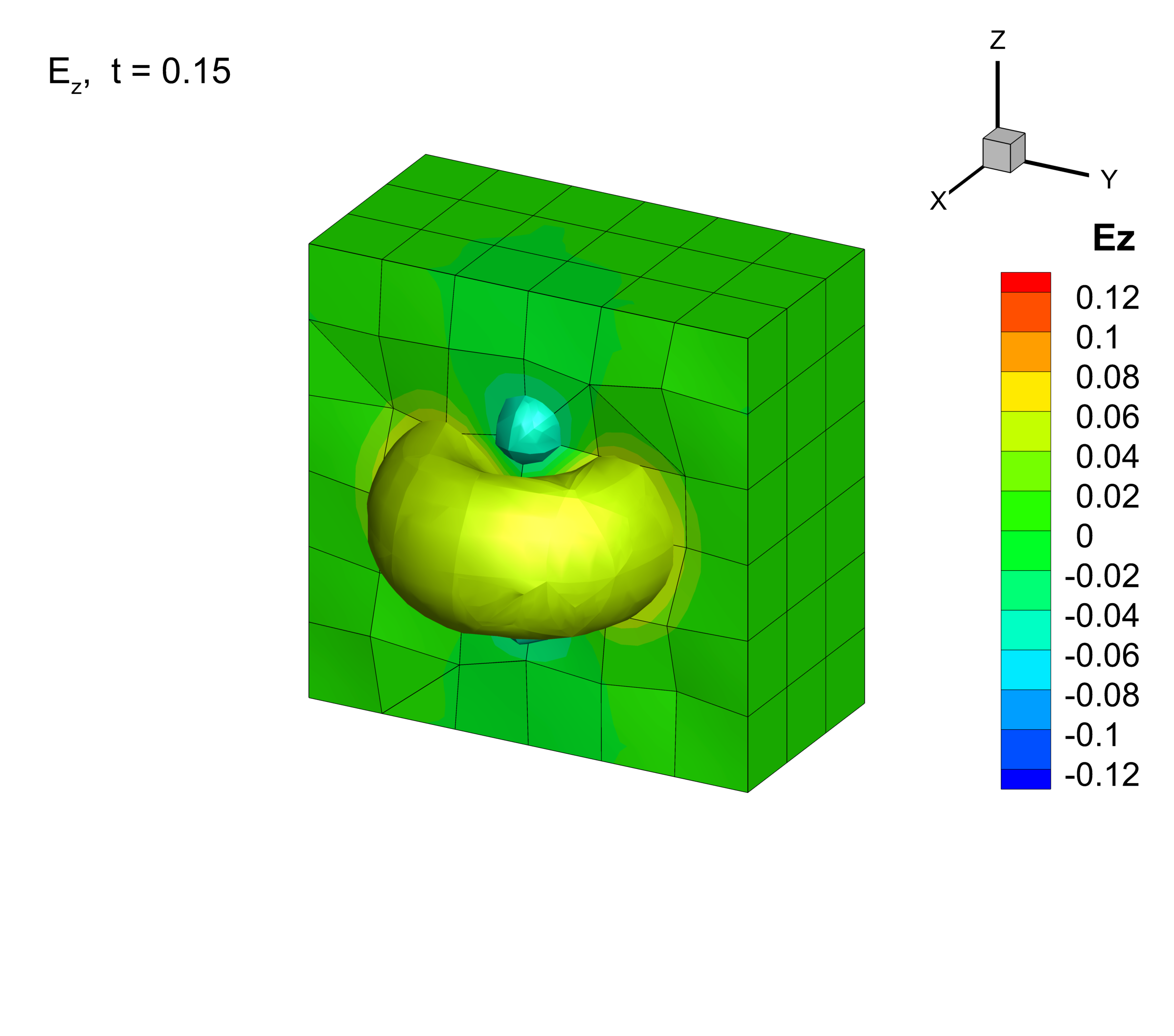}
\end{tabular}
\caption{Mixed hybrid mesh with $n=6$, $N=2$: pressure $p$ of the acoustic run (left, iso-surface $p=0.05$) and $E_3$ of the
Maxwell run (right, iso-surfaces $E_3=0.06$ and $E_3=-0.04$) at $t=0.15$. The elements with the centre in $x_1>0$ are removed; the
field and the curved edges of the elements are shown on the surface of the remaining half of the domain (hexahedra on the outer
faces, pyramids and tetrahedra in the cut).}\label{fig:fields3d}
\end{figure}

\begin{figure}[htbp]
\centering
\begin{tabular}{cc}
\includegraphics[width=0.47\textwidth]{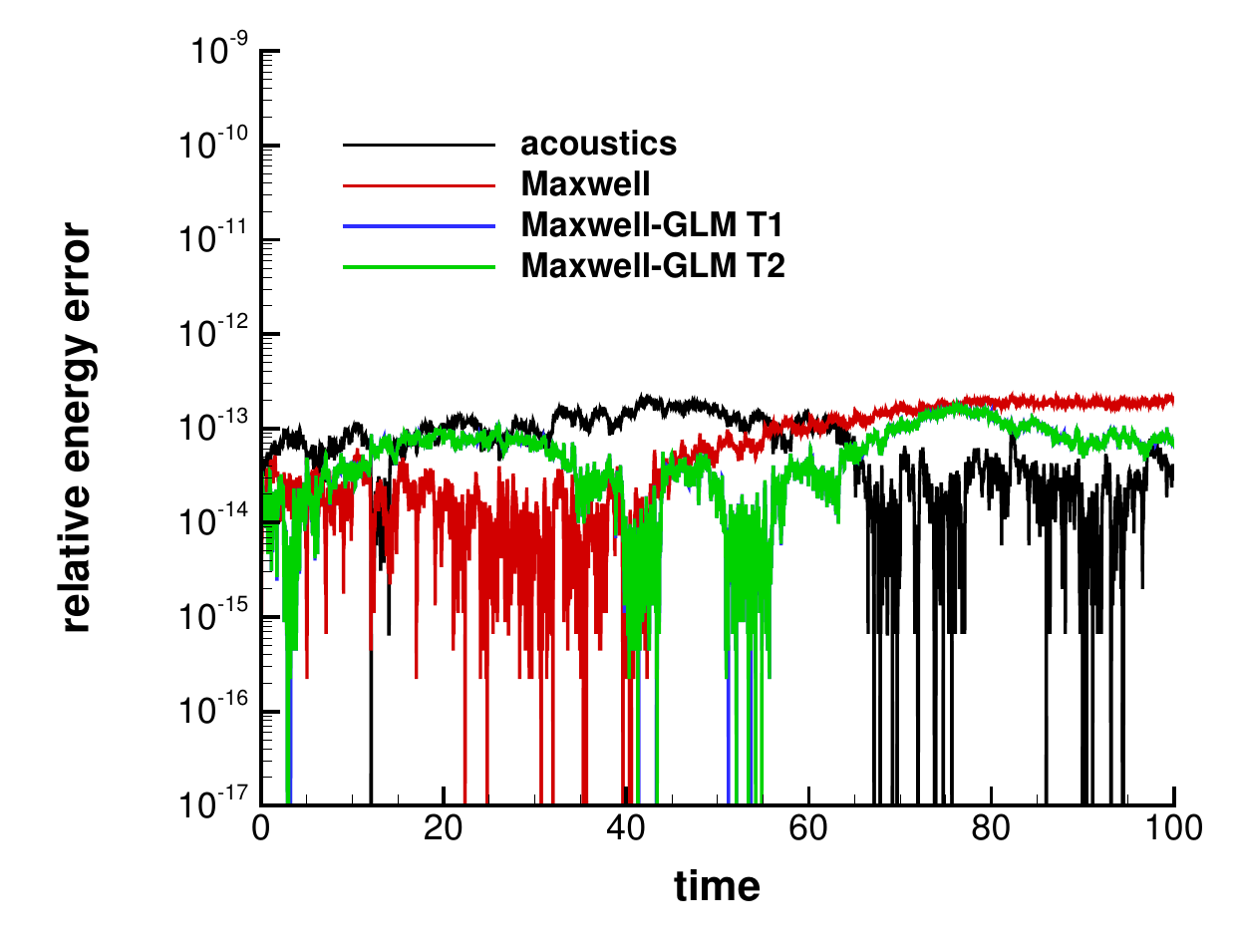} &
\includegraphics[width=0.47\textwidth]{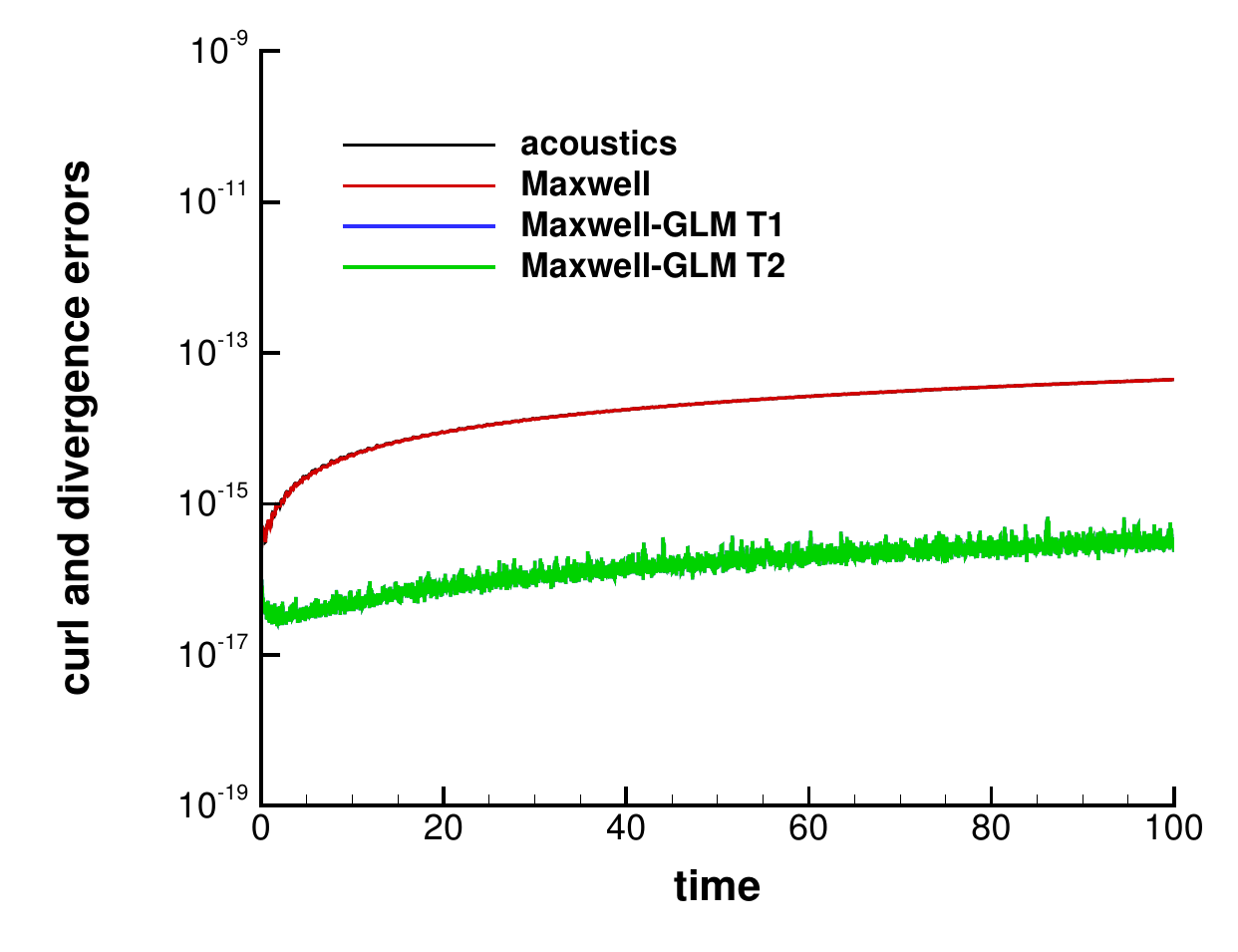}
\end{tabular}
\caption{Two space dimensions, mixed hybrid mesh, $N=3$, Crank-Nicolson: relative error of the total energy (left) and curl and
divergence errors \eqref{eq:involerr} (right) until $t=100$ for acoustics, the Maxwell equations and the Maxwell-GLM system with
the data T1 and T2.}\label{fig:energy2d}
\end{figure}

\begin{figure}[htbp]
\centering
\begin{tabular}{cc}
\includegraphics[width=0.47\textwidth]{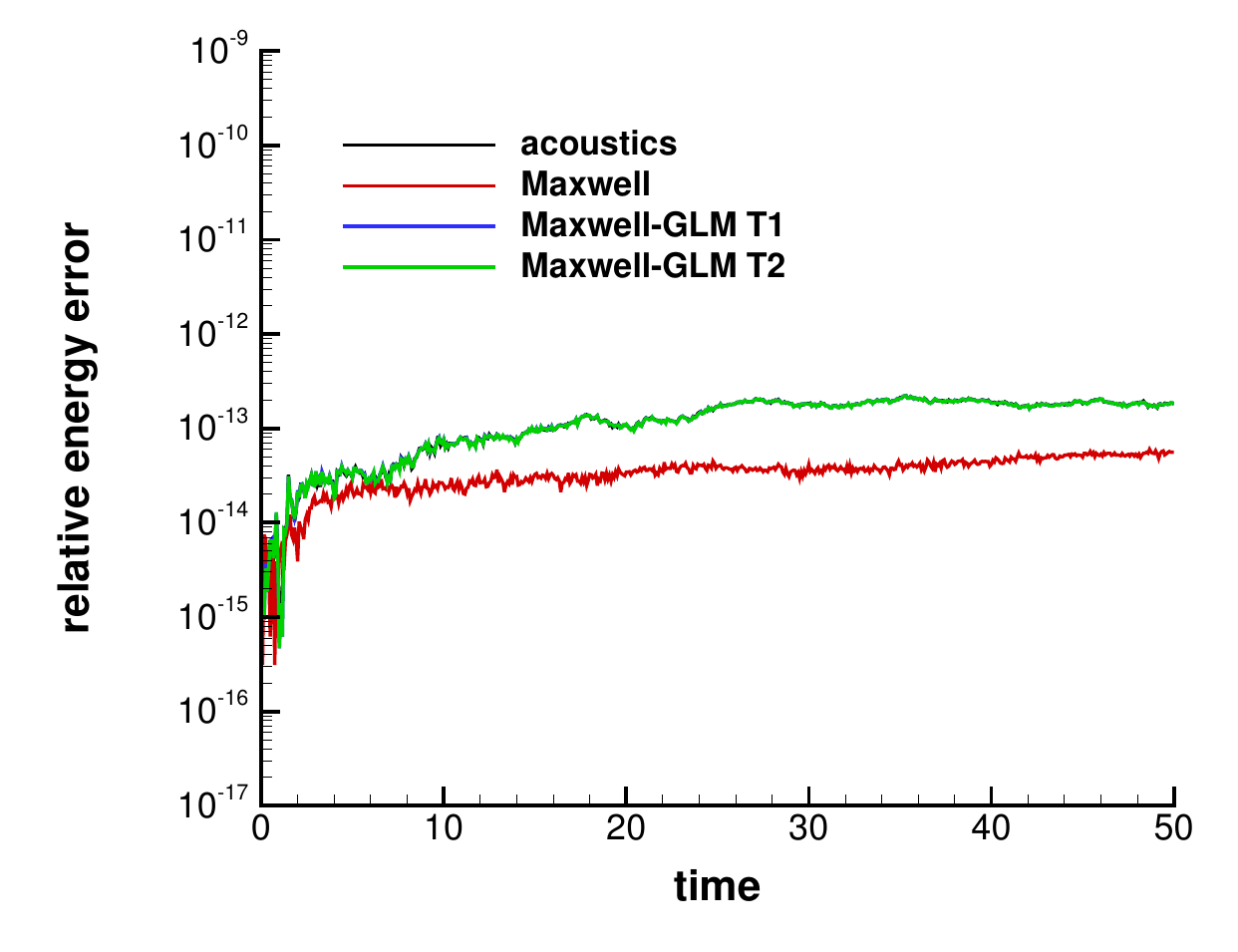} &
\includegraphics[width=0.47\textwidth]{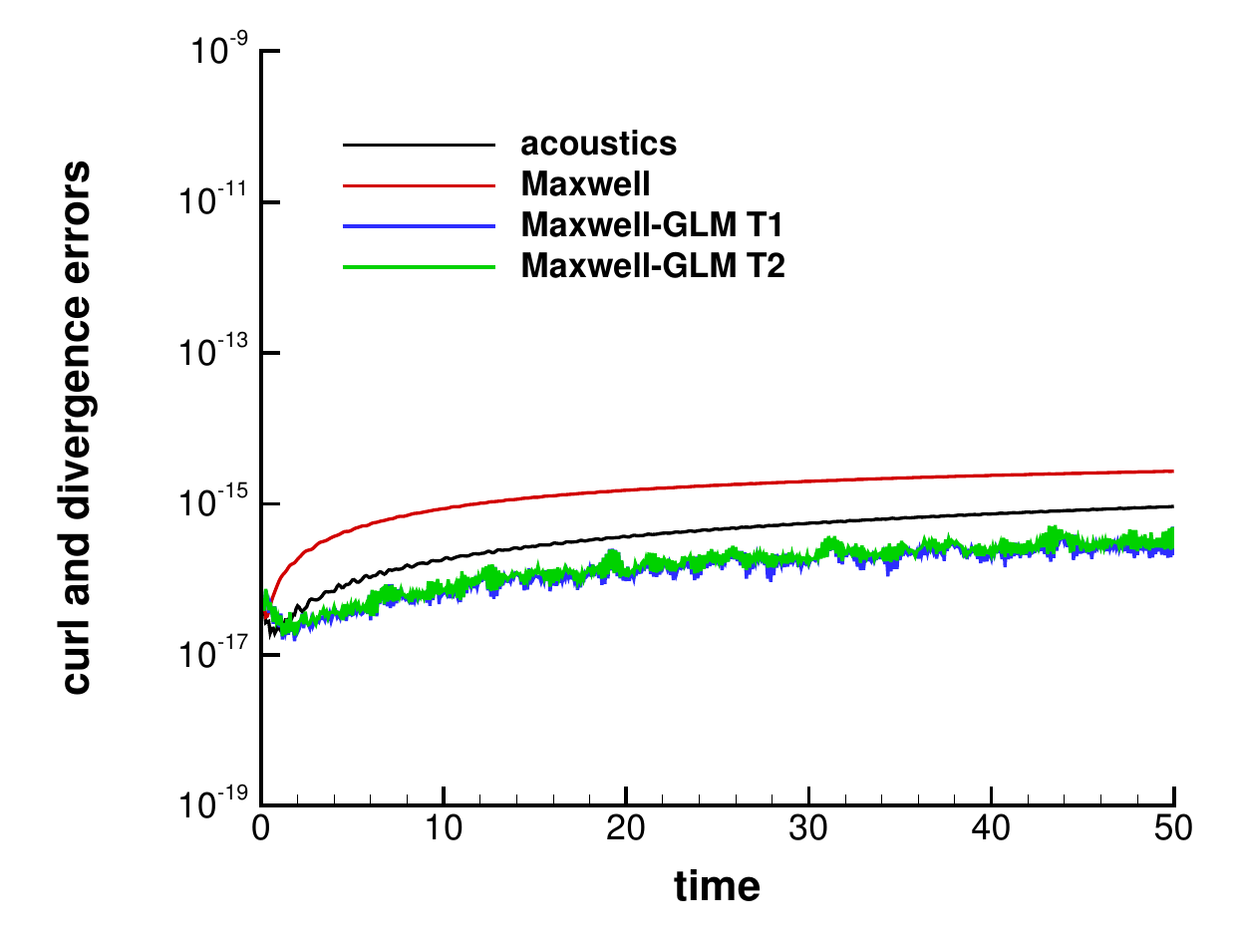}
\end{tabular}
\caption{Three space dimensions, mixed hybrid mesh, $N=2$, Crank-Nicolson: relative error of the total energy (left) and curl and
divergence errors \eqref{eq:involerr} (right) until $t=50$.}\label{fig:energy3d}
\end{figure}

The long-time tests of \cite{CompatibleDG1} are repeated on mixed meshes with the Crank-Nicolson scheme. In two space dimensions
the domain $\Omega=[-0.5,0.5]^2$ is covered by the mixed hybrid mesh with $N_x=32$, which consists of 492 straight and 532 curved
triangles and of 244 straight and 268 curved quadrilaterals, $N=3$, $\Delta t=1/64$, and the runs end at $t=100$. In three space
dimensions $\Omega=[-0.5,0.5]^3$ is covered by the mixed hybrid mesh with $n=6$, which consists of 73 straight and 139 curved
tetrahedra, 45 straight and 70 curved hexahedra and 208 straight and 292 curved pyramids, $N=2$, $\Delta t=1/12$, and the runs end
at $t=50$. The initial data are Gaussians $g(\bx)=\exp\left(-\frac{1}{2}|\bx|^2/\sigma^2\right)$: for acoustics $p=g$ and
$\mathbf{v}=0$ with $\sigma=0.1$; for the Maxwell equations $\mathbf{E}=(0,0,g)^T$ with $\sigma=0.1$ and $\mathbf{B}=(0,0,g)^T$ in two
and $\mathbf{B}=0$ in three space dimensions; for the Maxwell-GLM system the data T1 of \cite{CompatibleDG1},
$\mathbf{E}=(0,0,g)^T$ in two and $\mathbf{E}=(0,g,0)^T$ in three space dimensions and $\mathbf{B}=0$, $p=q=0$, and the acoustic-type data T2, $p=g$ and $\mathbf{B}=\mathbf{E}=0$, $q=0$, with $\sigma=0.05$ in two and $\sigma=0.1$ in three space dimensions. In two space dimensions the data T1 are of Maxwell type.
In three space dimensions $\nabla\cdot\mathbf{E}=\partial_2 g\neq0$, which the cleaning equation \eqref{eq:glm.q} does not treat as
a charge density, so that the cleaning field $q$ is excited as well; $p$ and $\nabla\cdot\mathbf{B}$ are not affected. Figures~\ref{fig:fields2d} and \ref{fig:fields3d} show the pressure
of the acoustic run and $E_3$ of the Maxwell run shortly after the start, together with the mesh: in two space dimensions the
edges of the elements, which are curved in the left half of the domain, and in three space dimensions, as in
\cite{CompatibleDG1}, one iso-surface together with the field and the curved edges of the elements on the surface of the half
$x_1<0$ of the domain.
Figures~\ref{fig:energy2d} and \ref{fig:energy3d} show the relative error of the total energy \eqref{eq:energy} and the errors
\eqref{eq:involerr} of the involutions: the curl error of $\mathbf{v}$ for acoustics, the divergence error of $\mathbf{B}$ for the
Maxwell equations and for the data T1, and the curl error of $\mathbf{B}$ for the data T2. The relative error of the total energy remains
below $2.3\cdot10^{-13}$ in all runs, over 6400 time steps in two and 600 time steps in three space dimensions. The involution
errors, which vanish at $t=0$, remain at the level of the rounding errors: in two space dimensions the curl error of $\mathbf{v}$
for acoustics and the divergence error of $\mathbf{B}$ for the Maxwell equations grow slowly to $4.4\cdot10^{-14}$ at $t=100$,
and the errors for the data T1 and T2 remain below $6.8\cdot10^{-16}$; in three space dimensions all involution errors remain
below $2.8\cdot10^{-15}$. In two space dimensions the acoustic and the Maxwell runs give the same involution error, and the runs
with the data T1 and T2 give the same energy and involution errors, since for $c_h=c$ the Maxwell-GLM system decouples into one
scalar system per component; in three space dimensions the acoustic run and the run with the data T1 give the same energy error.

\FloatBarrier

\subsection{Scattering of a plane wave at a circular cylinder}\label{sec:scattering}

\begin{figure}[htbp]
\centering
\begin{tabular}{cc}
\includegraphics[width=0.47\textwidth,trim=50 44 23 192,clip]{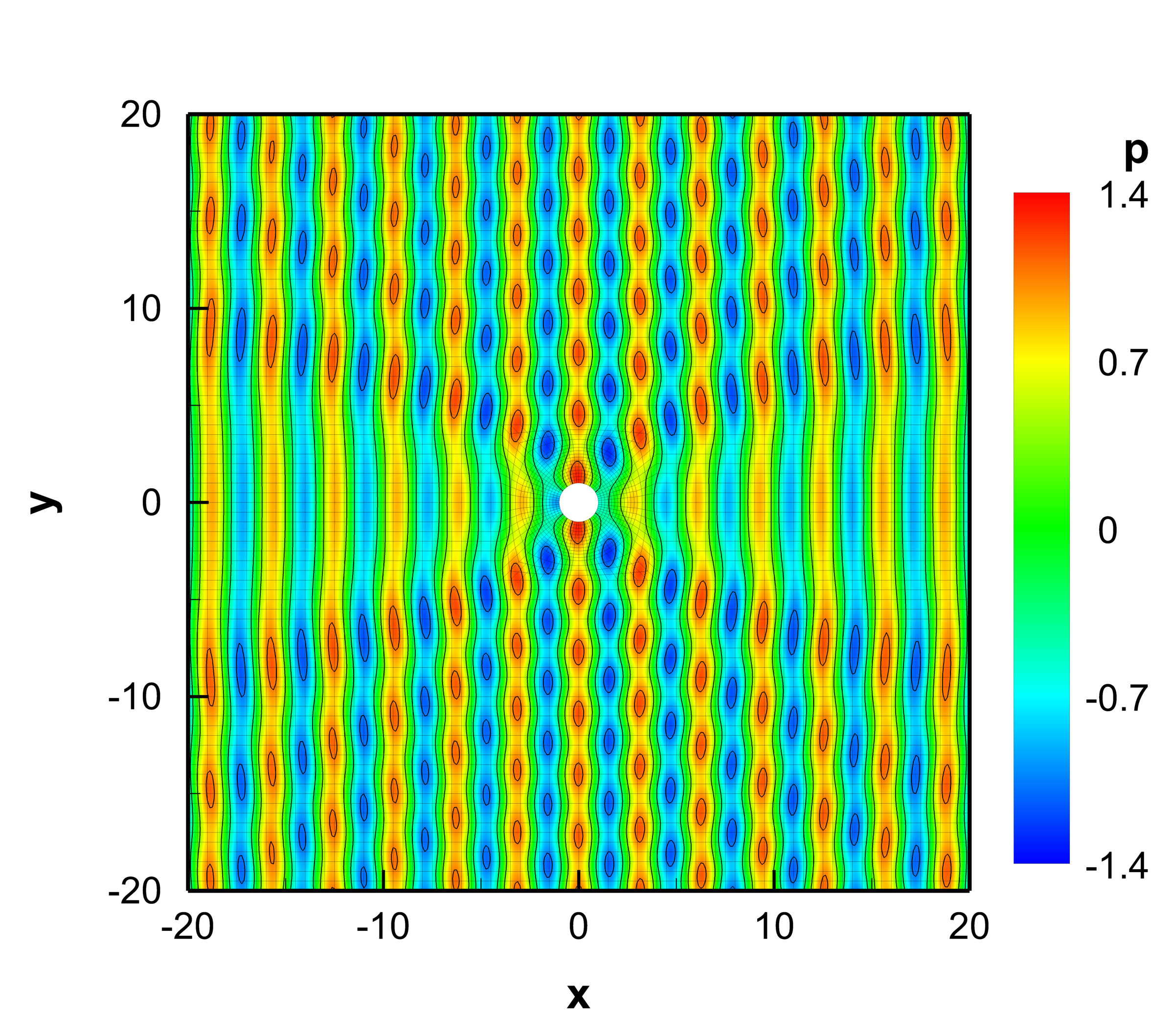} &
\includegraphics[width=0.47\textwidth,trim=50 44 23 192,clip]{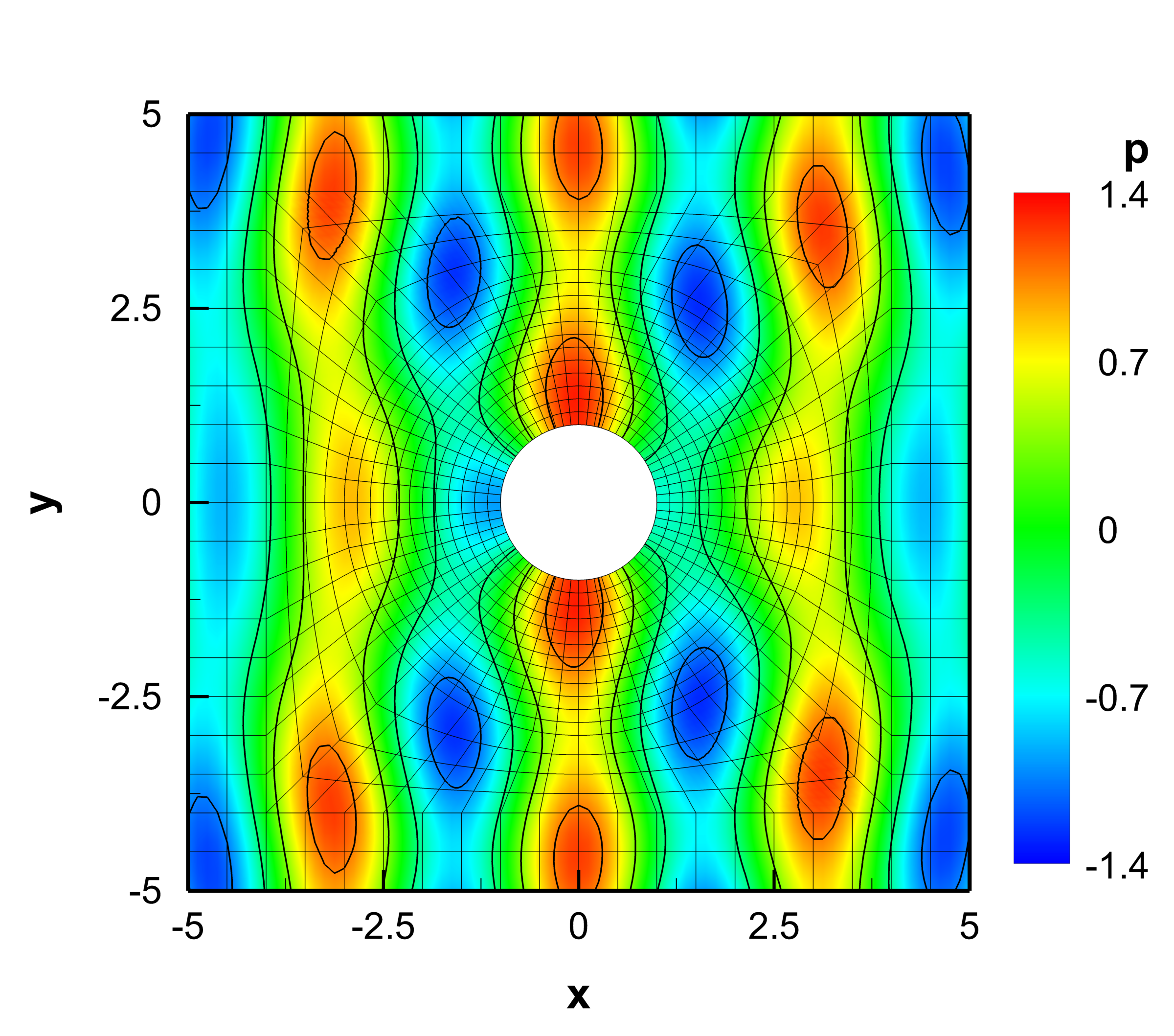} \\
\includegraphics[width=0.47\textwidth,trim=50 44 23 192,clip]{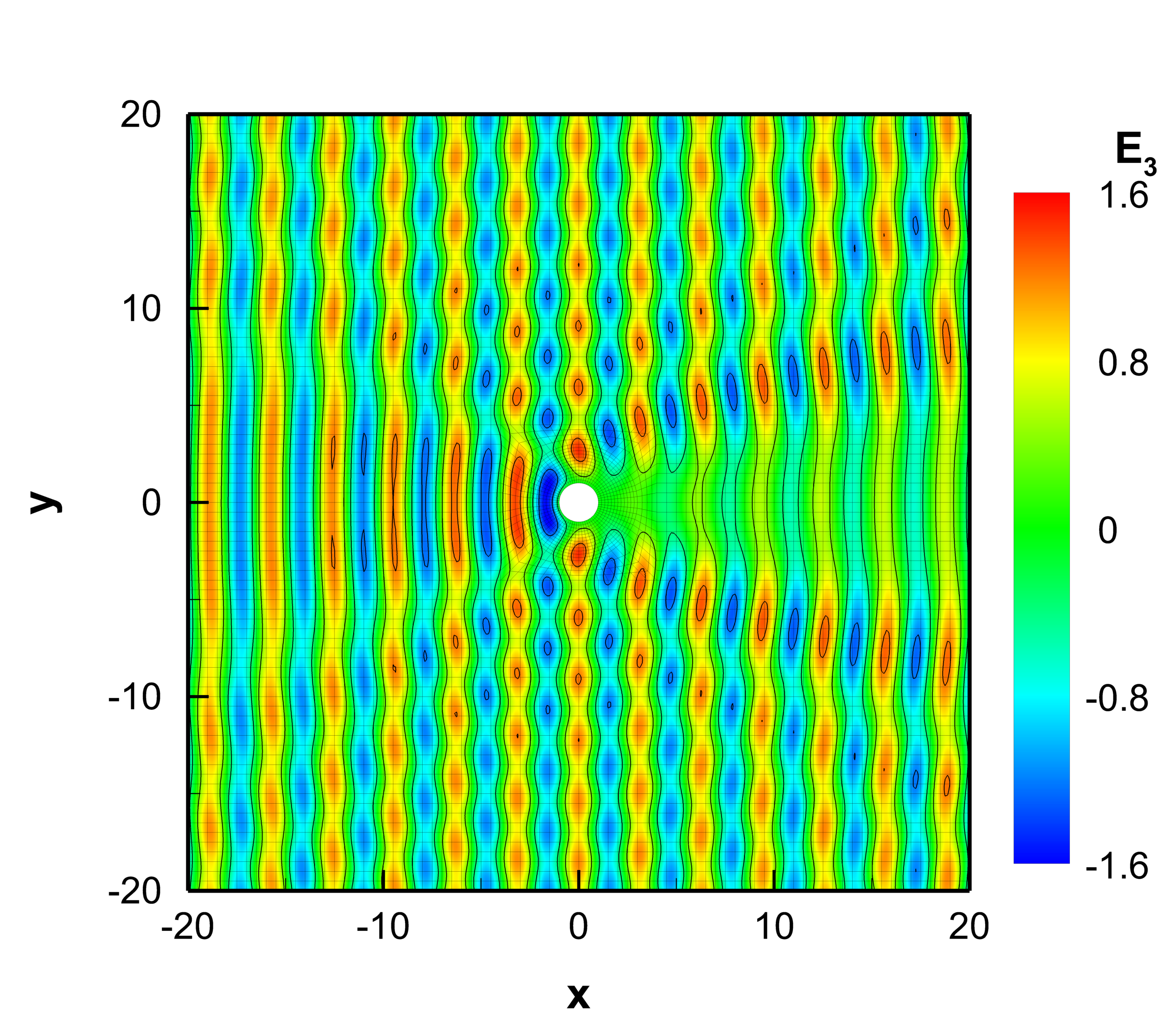} &
\includegraphics[width=0.47\textwidth,trim=50 44 23 192,clip]{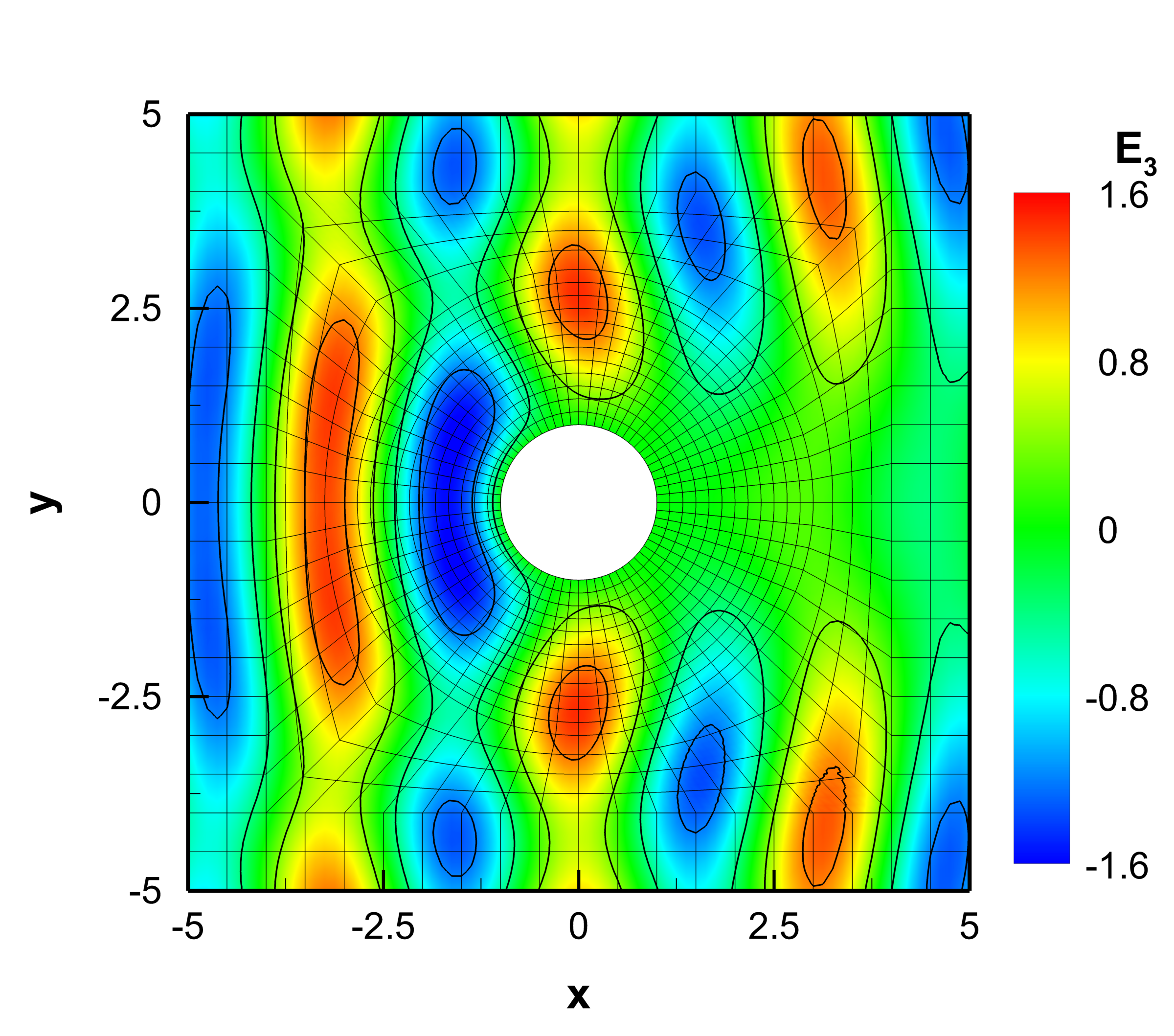}
\end{tabular}
\caption{Scattering of a plane wave at a circular cylinder, $N=2$: pressure $p$ of the acoustic run (top) and $E_3$ of the Maxwell
run (bottom) at $t=32\,T_p$ in $\Omega$ (left) and near the cylinder (right), with the edges of the elements; the 1024 elements of the
O-grid around the cylinder are curved.}\label{fig:cylfields}
\end{figure}

This test combines a curved wall with the boundary conditions of Section~\ref{sec:bc}: a plane wave is scattered at an
infinitely long circular cylinder, a classical problem whose time-harmonic solution is known as a series of Bessel and Hankel functions
\cite{MorseFeshbach}.
In acoustics it served in \cite{DumbserThesis} to validate the coupling of ADER-DG schemes on unstructured triangles with ADER
finite volume schemes on Cartesian grids, and its three-dimensional electromagnetic counterpart, a plane wave at a perfectly
conducting sphere, was computed with ADER-DG schemes and local time stepping in \cite{TaubeMaxwell}. Here the cylinder of radius
$R=1$ is centred at the origin of $\Omega=[-20,20]^2$, and the mesh consists of quadrilaterals only, see
Figure~\ref{fig:cylfields}: a structured O-grid with 64 cells in the angular direction covers the annulus $R\le r\le r_1$, $r_1=3$,
with 12 rings, and the region between the circle $r=r_1$ and the boundary of the square $[-a,a]^2$, $a=4$, with four further
layers, and the rest of $\Omega$ is covered by Cartesian cells of edge length $0.5$, sixteen along each side of the square. The 1024
elements of the O-grid are curved by the map
\begin{equation}\label{eq:ogrid}
\bx(\theta,\zeta) = \left\{ \begin{array}{ll}
\left(R+\zeta\,(r_1-R)\right)\mathbf{e}_r(\theta), & 0\le\zeta\le 1, \\[1mm]
(2-\zeta)\,r_1\,\mathbf{e}_r(\theta)+(\zeta-1)\,\mathbf{s}(\theta), & 1\le\zeta\le 2,
\end{array}\right.
\end{equation}
of the logical coordinates $\theta$ and $\zeta$, where $\mathbf{e}_r(\theta)=(\cos\theta,\sin\theta)^T$ and $\mathbf{s}(\theta)$ is
the point of the boundary of the square which depends linearly on $\theta$ on each of its sides, with the corners at
$\theta=\pm\pi/4$ and $\theta=\pm3\pi/4$. As for \eqref{eq:curvmap}, every node of the continuous space of an element of the
O-grid, including the interior ones, is the image under \eqref{eq:ogrid} of the bilinear interpolant of the logical coordinates of
the vertices, so that the nodes on the wall lie on the circle $r=R$; the 6144 Cartesian elements are straight.

The total field is computed, starting from rest. The incident wave of wave number $k=2$, with the wave length $\lambda=\pi$ and the
period $T_p=2\pi/(ck)=\pi$, enters through $\Gamma_\infty=\partial\Omega$ by the absorbing boundary conditions \eqref{eq:abc.ac} and
\eqref{eq:abc.mx} with the data
\begin{equation}\label{eq:incident}
p_{\textnormal{in}}=E_{3,\textnormal{in}}=\mathcal{S}\!\left(ct-x_1+x_L\right)\cos\left(k\,(x_1-ct)\right), \qquad
\mathbf{v}_{\textnormal{in}}=\frac{p_{\textnormal{in}}}{\rho c}\,\mathbf{e}_1, \qquad \mathbf{B}_{\textnormal{in}}=-\frac{E_{3,\textnormal{in}}}{c}\,\mathbf{e}_2,
\end{equation}
where $x_L=-20$ and $\mathcal{S}(s)=\varsigma^4\left(35-84\varsigma+70\varsigma^2-20\varsigma^3\right)$, $\varsigma=\min\left(1,\max(0,s/(2\lambda))\right)$, is a
smooth step which opens the wave over two wave lengths. Since \eqref{eq:incident} depends only on $x_1-ct$, it is an exact solution of
both systems, and the data on the four sides of $\Gamma_\infty$ are consistent with each other. On the cylinder the acoustic wall is
sound-hard, $\mathbf{v}\cdot\mathbf{n}=0$, and the electromagnetic wall perfectly conducting, $E_3=0$. After the front of the wave
has passed, the solution near the cylinder becomes time-harmonic, $u=\textnormal{Re}\left(\hat{u}\,e^{-i\omega t}\right)$ with
$\omega=ck$ and $u=p$ resp. $u=E_3$, and its complex amplitude is the incident wave, expanded in cylinder harmonics, plus an outgoing
scattered wave \cite{MorseFeshbach,DumbserThesis},
\begin{eqnarray}
\hat{u}(r,\theta) &=& \sum_{m=-\infty}^{\infty} i^m\left(J_m(kr)-a_m\,H_m^{(1)}(kr)\right)e^{im\theta}, \label{eq:exactcyl}\\
a_m &=& \frac{J_m'(kR)}{H_m^{(1)\prime}(kR)} \quad \textnormal{(acoustics)}, \qquad a_m \;=\; \frac{J_m(kR)}{H_m^{(1)}(kR)} \quad \textnormal{(Maxwell)}, \label{eq:exactcylam}
\end{eqnarray}
where $J_m$ are the Bessel functions and $H_m^{(1)}$ the Hankel functions of the first kind; the coefficients $a_m$ follow from
$\partial_r p=0$ resp. $E_3=0$ at $r=R$. The series is evaluated with the terms $|m|\le 50$, which are below $10^{-29}$ at $r=5$.

\begin{figure}[htbp]
\centering
\begin{tabular}{cc}
\includegraphics[width=0.42\textwidth,trim=17 10 13 22,clip]{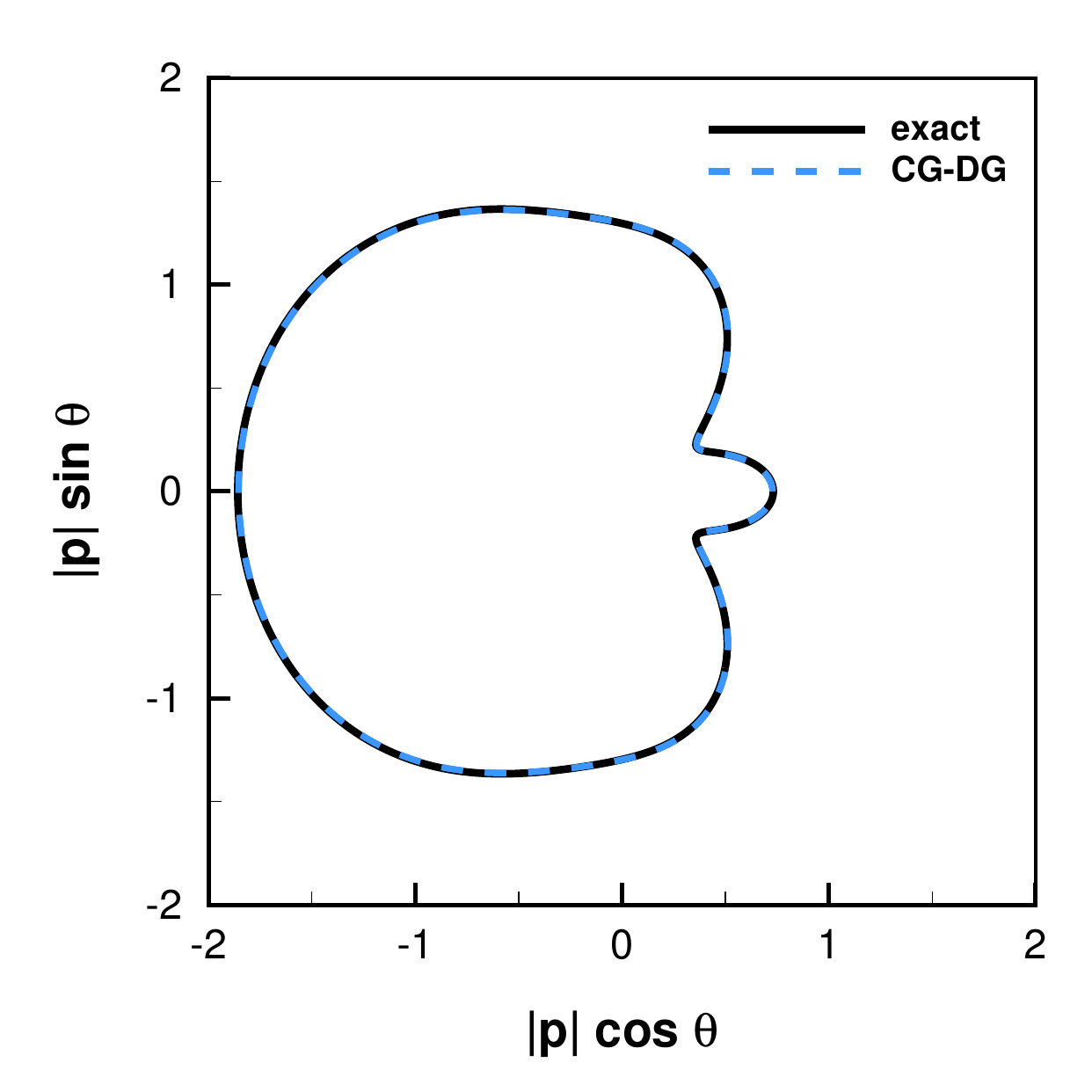} &
\includegraphics[width=0.42\textwidth,trim=17 10 13 22,clip]{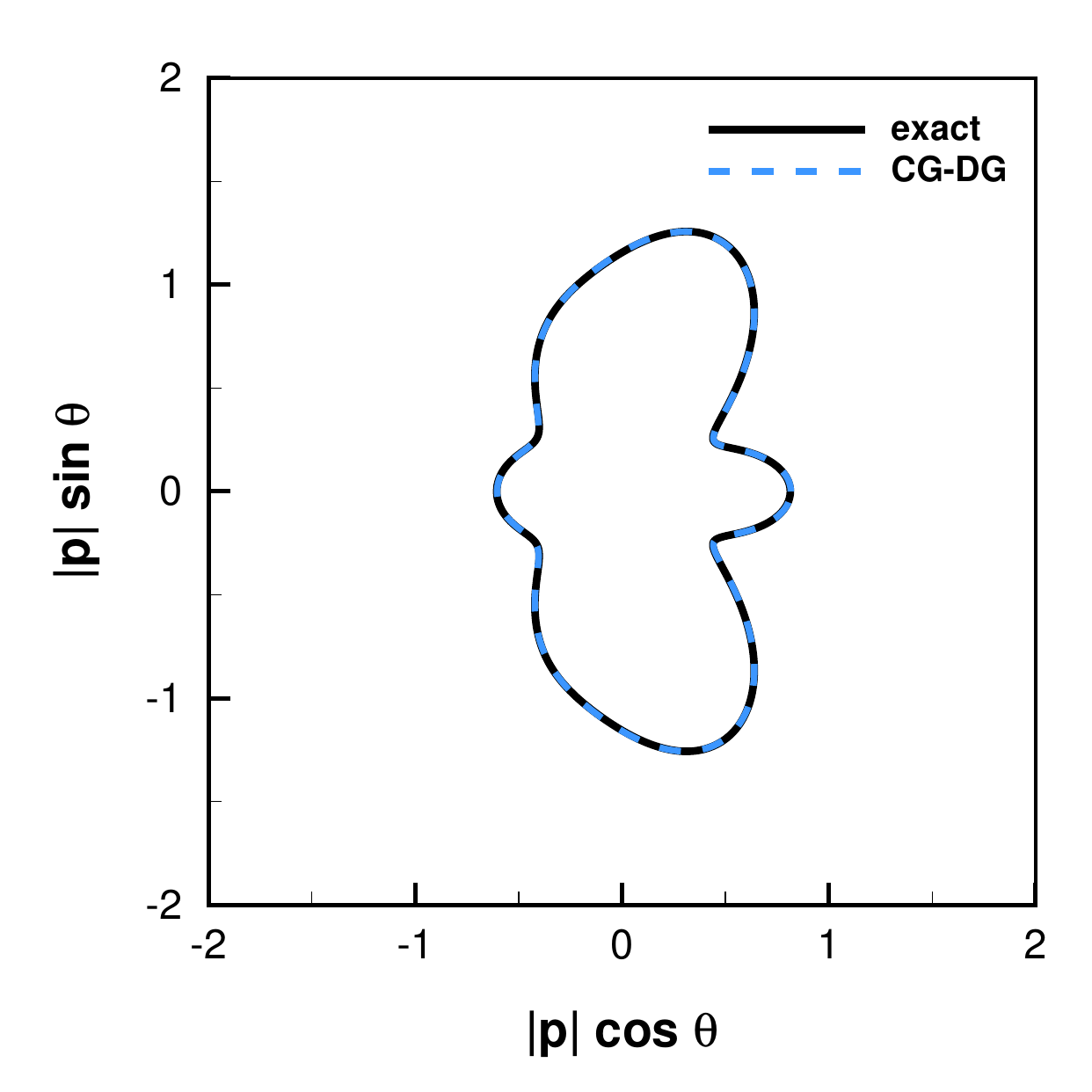} \\
\includegraphics[width=0.42\textwidth,trim=17 10 13 22,clip]{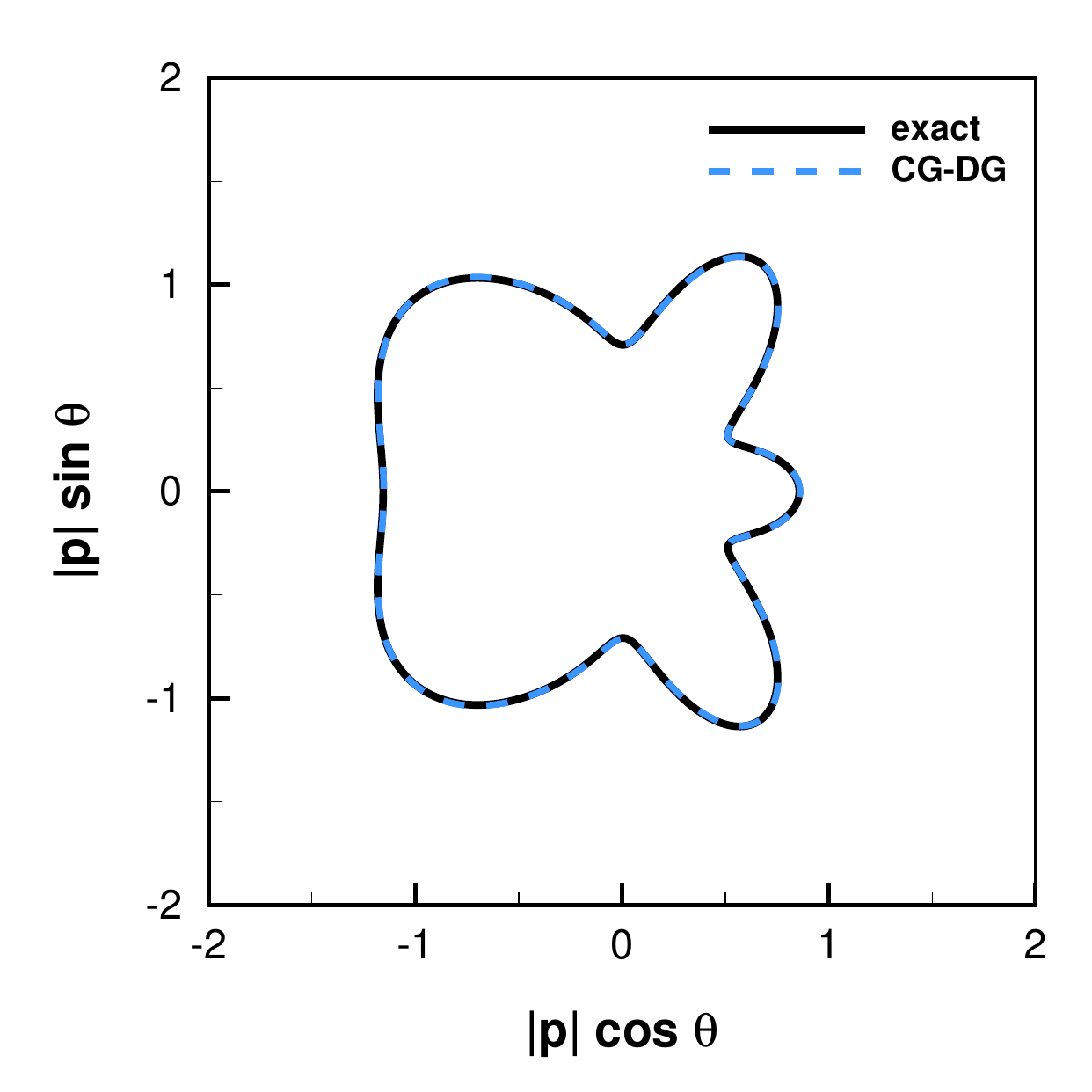} &
\includegraphics[width=0.42\textwidth,trim=17 10 13 22,clip]{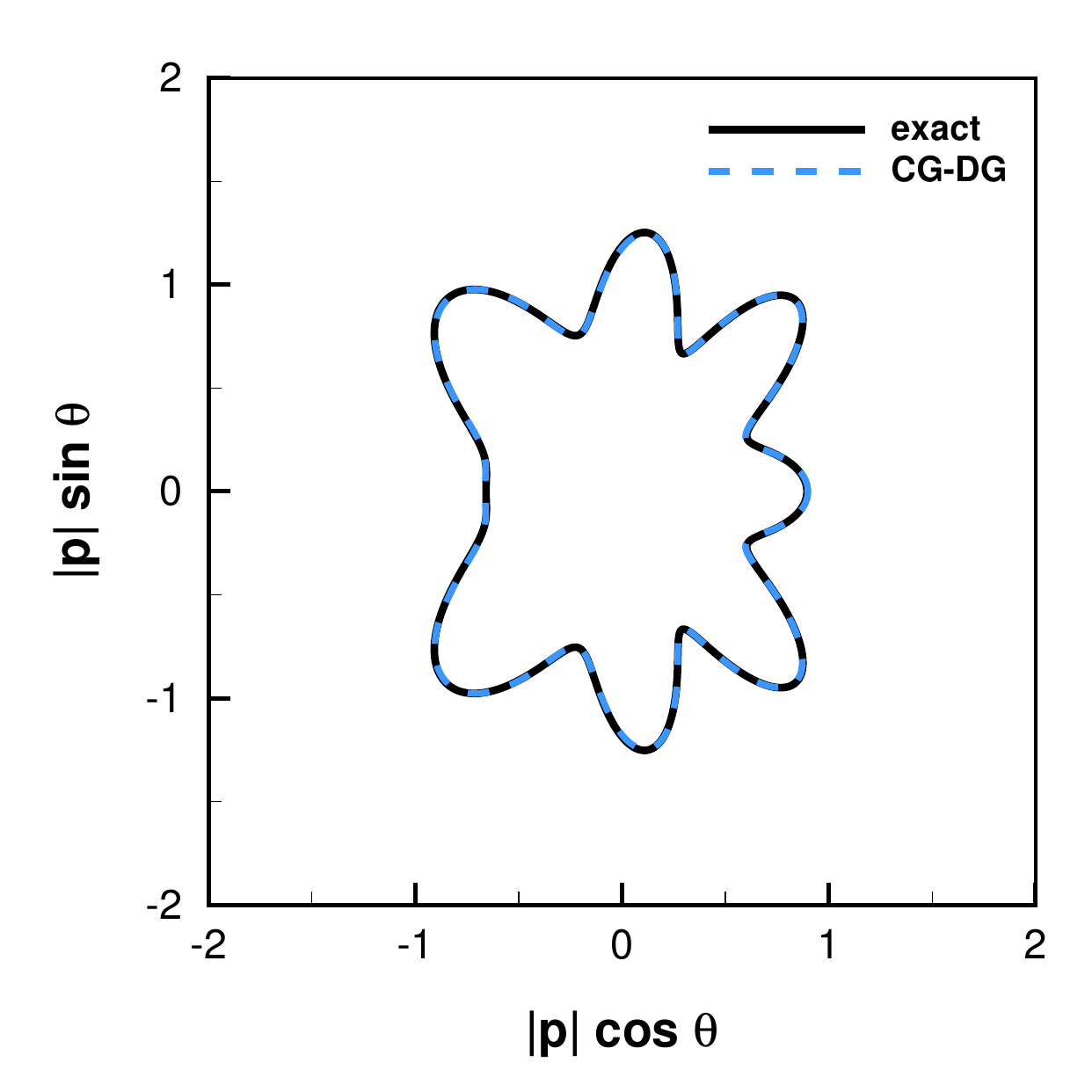}
\end{tabular}
\caption{Scattering at a circular cylinder, acoustics: $|\hat{p}|\,(\cos\theta,\sin\theta)$ on the circles $r=1$ (the wall, top
left), $r=2$ (top right), $r=3$ (bottom left) and $r=5$ (bottom right); exact solution \eqref{eq:exactcyl} (black) and CG-DG scheme
with $N=2$ (blue, dashed).}\label{fig:cylpolarac}
\end{figure}

\begin{figure}[htbp]
\centering
\begin{tabular}{cc}
\includegraphics[width=0.42\textwidth,trim=17 10 13 22,clip]{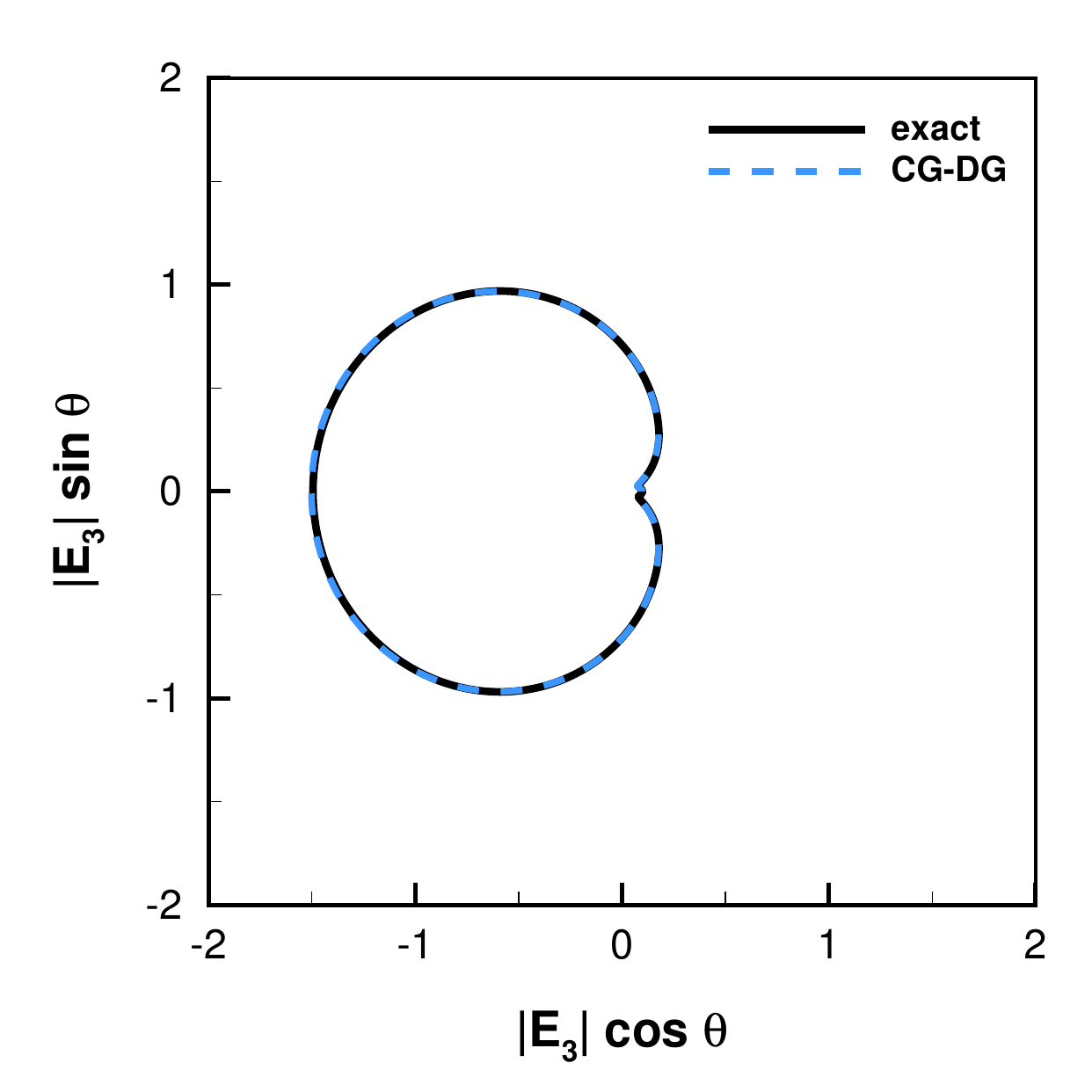} &
\includegraphics[width=0.42\textwidth,trim=17 10 13 22,clip]{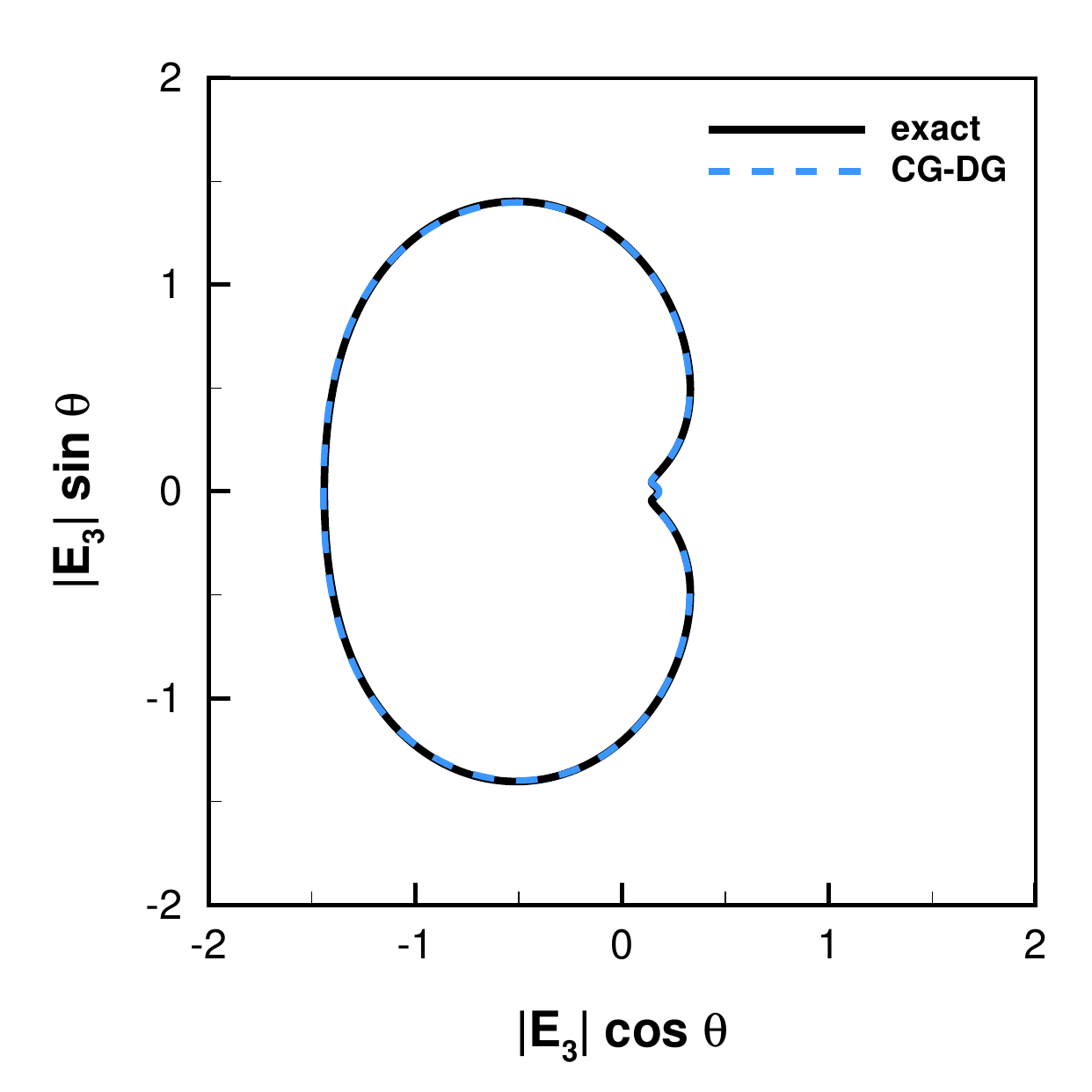} \\
\includegraphics[width=0.42\textwidth,trim=17 10 13 22,clip]{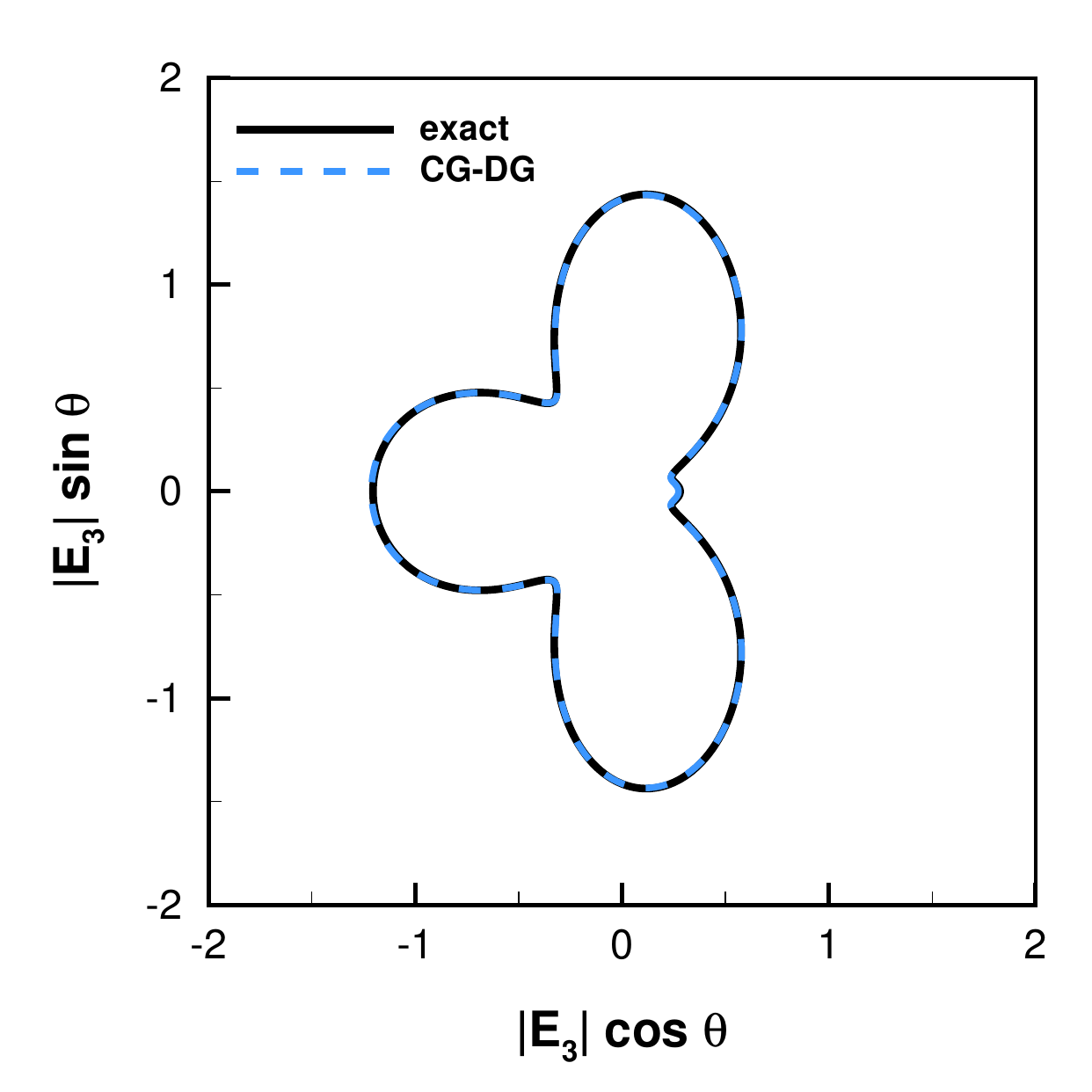} &
\includegraphics[width=0.42\textwidth,trim=17 10 13 22,clip]{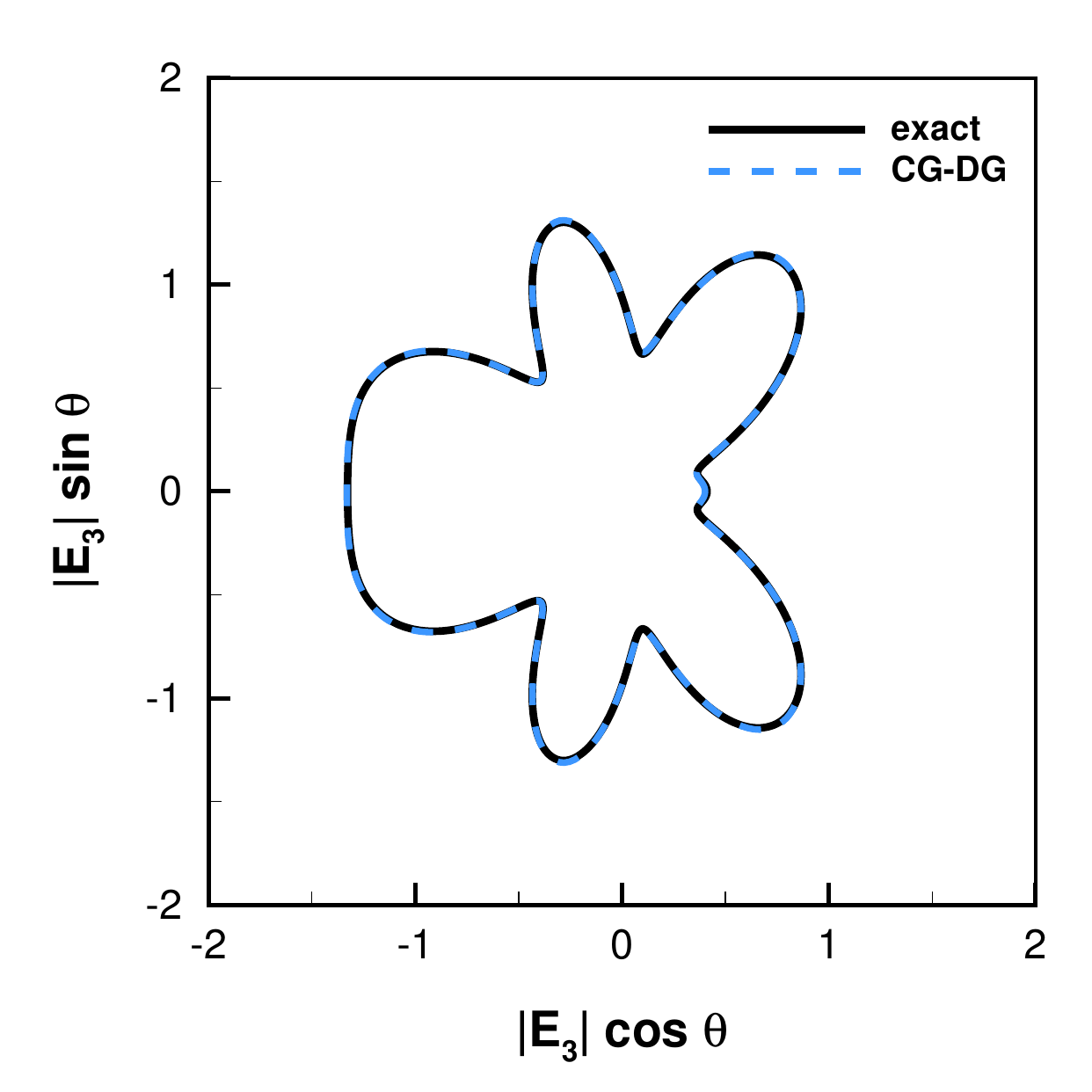}
\end{tabular}
\caption{Scattering at a circular cylinder, Maxwell equations: $|\hat{E}_3|\,(\cos\theta,\sin\theta)$ on the circles $r=1.5$ (top
left), $r=2$ (top right), $r=3$ (bottom left) and $r=5$ (bottom right); exact solution \eqref{eq:exactcyl} (black) and CG-DG scheme
with $N=2$ (blue, dashed).}\label{fig:cylpolarmx}
\end{figure}

We use $N=2$ and the Crank-Nicolson scheme with $\Delta t=T_p/64$ until $t=32\,T_p$, i.e. 2048 time steps. The complex amplitude of the
numerical solution is computed from the last period,
\begin{equation}\label{eq:amplitude}
\hat{u}_h(\bx) = \frac{2}{n_p}\sum_{n=n_e-n_p+1}^{n_e} u_h(\bx,t^n)\,e^{i\omega t^n}, \qquad n_p=\frac{T_p}{\Delta t}=64,
\end{equation}
where $t^{n_e}=32\,T_p$; for a time-harmonic signal this sum gives $\hat{u}$ exactly. The amplitude is evaluated in 360 points on each
of the circles $r=1$, $2$, $3$, $5$ for acoustics and $r=1.5$, $2$, $3$, $5$ for the Maxwell equations, since $E_3$ vanishes on the
wall, and its modulus differs from the one obtained from the period before by less than $10^{-6}$ of its maximum, so that the
time-harmonic state is reached. Figure~\ref{fig:cylfields} shows $p$ and $E_3$ at $t=32\,T_p$ together with the mesh, and
Figures~\ref{fig:cylpolarac} and \ref{fig:cylpolarmx} compare the modulus of $\hat{u}_h$ with the one of \eqref{eq:exactcyl} in
polar plots, which show the interference of the incident and the scattered wave as in \cite{DumbserThesis}. Table~\ref{tab:cyl}
contains the errors. The deviation $\delta$ of $\hat{u}_h$ from $\hat{u}$, between $3.2$ and $4.0$ per cent, is almost entirely a
global phase lag $\varphi$, which is between $0.030$ and $0.033$ on all circles and for both systems. It is the dispersion error
of the Crank-Nicolson scheme: in the time-harmonic state the scheme sees the frequency $\omega$ as
$\frac{2}{\Delta t}\tan\left(\frac{\omega\Delta t}{2}\right)=\omega\left(1+(\omega\Delta t)^2/12+O(\Delta t^4)\right)$, so that the
incident wave travels with a wave number which is too large by the factor $1+(\omega\Delta t)^2/12$, and over the distance $20$ from
$\Gamma_\infty$ to the cylinder the phase $20\,k\,(\omega\Delta t)^2/12=0.032$ accumulates for $\omega\Delta t=2\pi/64$. After the
removal of $\varphi$ the errors $\delta_\varphi$ are between $0.37$ and $0.96$ per cent, and the moduli $|\hat{u}_h|$ shown in
the polar plots differ from the exact ones by at most $0.78$ per cent of their maximum.

\begin{figure}[htbp]
\centering
\begin{tabular}{cc}
\includegraphics[width=0.47\textwidth,trim=10 10 10 10,clip]{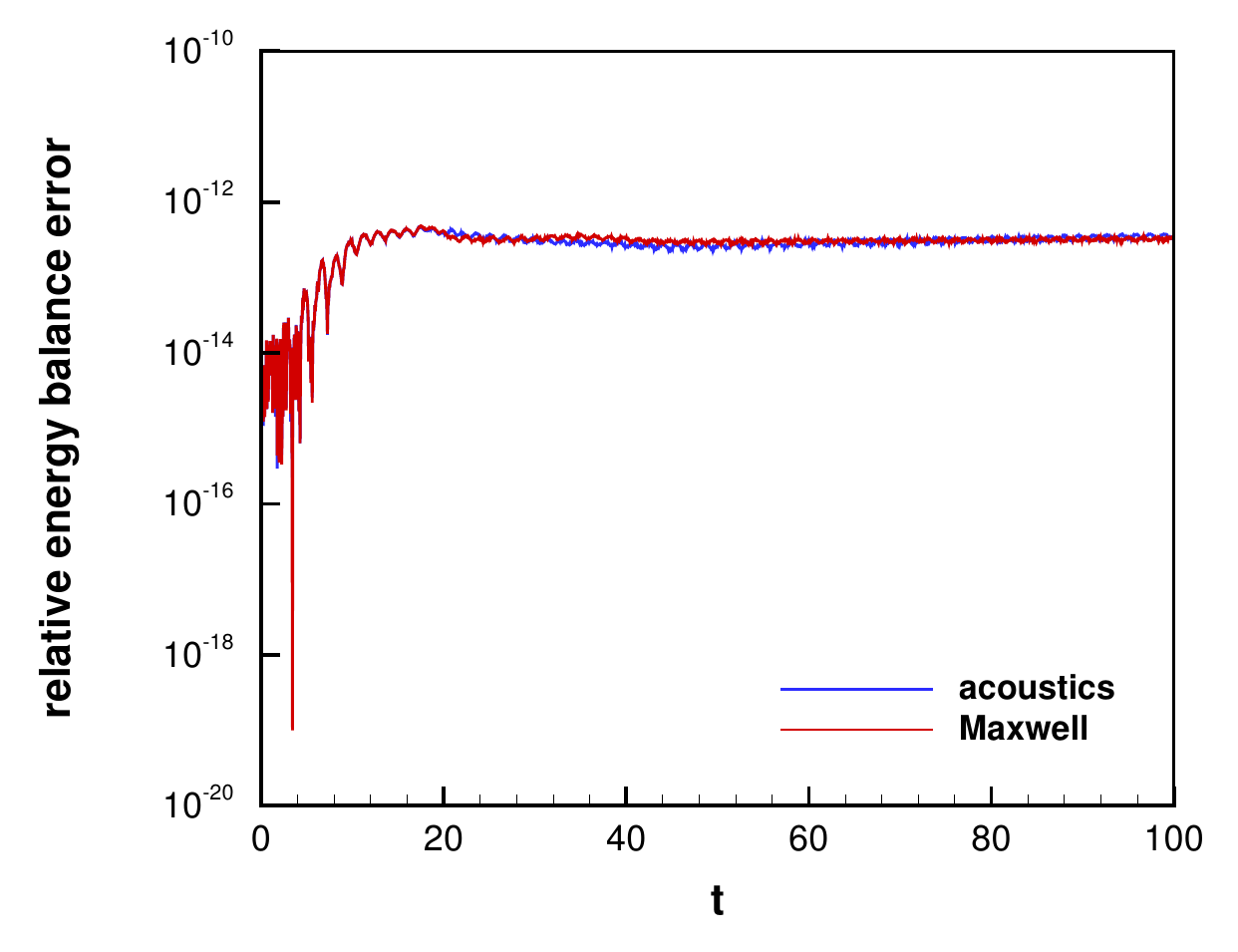} &
\includegraphics[width=0.47\textwidth,trim=10 10 10 10,clip]{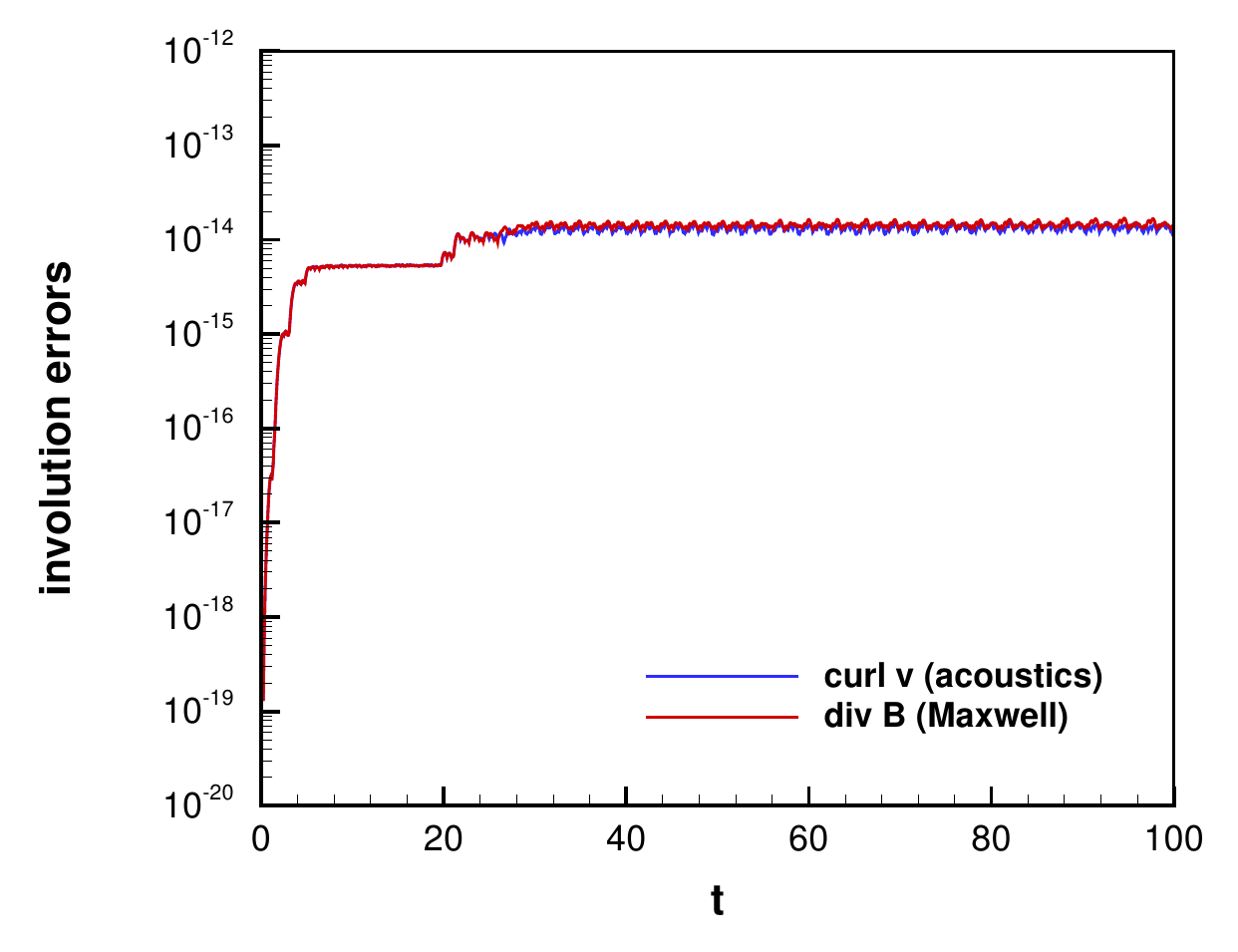}
\end{tabular}
\caption{Scattering at a circular cylinder, Crank-Nicolson: error of the energy balance \eqref{eq:energybalancecn}, accumulated
and divided by the largest energy reached until $t$ (left), and the involution errors \eqref{eq:involerrbc}, \eqref{eq:involerrbcd}
over all basis functions, including those on the boundary: curl error of $\mathbf{v}_h$ (acoustics) and divergence error of
$\mathbf{B}_h$ (Maxwell) (right).}\label{fig:cylenergy}
\end{figure}

Figure~\ref{fig:cylenergy} shows the energy balance \eqref{eq:energybalancecn} and the involution errors
\eqref{eq:involerrbc}, \eqref{eq:involerrbcd}. The difference $|\mathcal{E}_h^n-\mathcal{E}_h^0-F^n|$, where $F^n$ is the sum of the
right-hand sides of \eqref{eq:energybalancecn}, divided by the largest energy reached until $t^n$, remains below $4.7\cdot10^{-13}$ for
acoustics and $4.8\cdot10^{-13}$ for the Maxwell equations over the 2048 time steps. The curl error of $\mathbf{v}_h$ and the divergence
error of $\mathbf{B}_h$, taken over all basis functions of the continuous space including those on the wall and on
$\Gamma_\infty$, remain below $1.6\cdot10^{-14}$ and $1.7\cdot10^{-14}$. Without the boundary terms, the entries \eqref{eq:involerr} of the basis functions on
$\partial\Omega$ are not small, since they contain the boundary integrals of the fields.

\begin{table}[htbp]
\centering
\caption{Scattering at a circular cylinder, $N=2$, Crank-Nicolson with $\Delta t=T_p/64$: largest modulus of the exact amplitude on
the circle of radius $r$, relative error $\delta=\max|\hat{u}_h-\hat{u}|/\max|\hat{u}|$ of the complex amplitude, global phase lag
$\varphi$ (argument of $\sum\hat{u}_h\bar{\hat{u}}$ over the circle), relative error $\delta_\varphi=\max|\hat{u}_h e^{-i\varphi}-\hat{u}|/\max|\hat{u}|$
after its removal and relative error $\delta_{|\cdot|}=\max\big||\hat{u}_h|-|\hat{u}|\big|/\max|\hat{u}|$ of the modulus.}\label{tab:cyl}
\begin{tabular}{llccccc}
\toprule
 & $r$ & $\max|\hat u|$ & $\delta$ & $\varphi$ & $\delta_{\varphi}$ & $\delta_{|\cdot|}$ \\
\midrule
acoustics, $u=p$ & 1 & 1.859 & $3.23\cdot 10^{-2}$ & 0.0327 & $3.66\cdot 10^{-3}$ & $3.59\cdot 10^{-3}$ \\
 & 2 & 1.309 & $3.22\cdot 10^{-2}$ & 0.0310 & $5.36\cdot 10^{-3}$ & $2.99\cdot 10^{-3}$ \\
 & 3 & 1.375 & $3.56\cdot 10^{-2}$ & 0.0316 & $5.87\cdot 10^{-3}$ & $4.77\cdot 10^{-3}$ \\
 & 5 & 1.258 & $4.03\cdot 10^{-2}$ & 0.0322 & $8.69\cdot 10^{-3}$ & $7.70\cdot 10^{-3}$ \\
\midrule
Maxwell, $u=E_3$ & 1.5 & 1.495 & $3.35\cdot 10^{-2}$ & 0.0301 & $7.15\cdot 10^{-3}$ & $5.60\cdot 10^{-3}$ \\
 & 2 & 1.584 & $3.17\cdot 10^{-2}$ & 0.0310 & $7.17\cdot 10^{-3}$ & $4.94\cdot 10^{-3}$ \\
 & 3 & 1.443 & $3.52\cdot 10^{-2}$ & 0.0317 & $8.28\cdot 10^{-3}$ & $7.32\cdot 10^{-3}$ \\
 & 5 & 1.351 & $3.63\cdot 10^{-2}$ & 0.0316 & $9.62\cdot 10^{-3}$ & $7.78\cdot 10^{-3}$ \\
\bottomrule
\end{tabular}

\end{table}

\FloatBarrier

\subsection{Re-entrant corner}\label{sec:corner}

Near a corner of a perfectly conducting wall with the interior angle $\alpha>\pi$ the electromagnetic field can be singular
\cite{Grisvard2011,AssousCiarletSonnendrucker1998}. In two space dimensions the component $E_3$ can contain a term proportional to $r^{\pi/\alpha}$,
where $r$ is the distance from the corner, and the in-plane magnetic field $(B_1,B_2)$, which changes in time by the curl of $E_3$, a
term proportional to $r^{\pi/\alpha-1}$. Such a term is unbounded, and on quasi-uniform meshes of size $h$ the $L^2$ approximation
error of a field which contains it cannot decrease faster than $h^{\pi/\alpha}$. We consider the domain
\begin{equation}\label{eq:cornerdomain}
\Omega=\left\{(r\cos\theta,\,r\sin\theta)^T:\ 0<r<1,\ 0<\theta<3\pi/2\right\},
\end{equation}
the unit disk without its fourth quadrant, whose corner at the origin has the angle $\alpha=3\pi/2$, so that $\pi/\alpha=2/3$. The
whole boundary is a wall, and both polarizations are computed in the same run: for $(E_3;B_1,B_2)$ the condition $E_3=0$ of a
perfectly conducting wall is imposed as an essential boundary condition, as in Section~\ref{sec:bc}, and for $(B_3;E_1,E_2)$ the
natural condition $\mathbf{n}\times\mathbf{B}=0$ of the weak form holds, i.e. $B_3=0$, the condition of a perfect magnetic
conductor. With $\nu=2/3$ and the first positive zero $k=j_{\nu,1}=3.3756$ of the Bessel function $J_\nu$, the function
$f(r,\theta)=J_\nu(kr)\sin(\nu\theta)$ satisfies $-\Delta f=k^2f$ in $\Omega$ and $f=0$ on $\partial\Omega$, and
\begin{eqnarray}
E_3 &=& f\cos(kt), \qquad (B_1,B_2)=\left(-\partial_2 f,\ \partial_1 f\right)\frac{\sin(kt)}{k}, \label{eq:cornertm}\\
B_3 &=& f\cos(kt), \qquad (E_1,E_2)=\left(\partial_2 f,\ -\partial_1 f\right)\frac{\sin(kt)}{k}, \label{eq:cornerte}
\end{eqnarray}
are standing waves of the Maxwell equations \eqref{eq:mx.B}, \eqref{eq:mx.E} with $c=1$ and the period $T_p=2\pi/k=1.8613$ which
satisfy these boundary conditions. Near the corner $f$ behaves like $r^{2/3}\sin(2\theta/3)$. Hence $E_3$ and $B_3$ are bounded,
while $(B_1,B_2)$ of the first polarization, which is sought in the DG space $\cU_h^N$, and $(E_1,E_2)$ of the second one, which is
sought in the continuous space $\cW_h^{N+1}$, behave like $r^{-1/3}$: each of the two spaces has to approximate a singular field.
The initial data at $t=0$ are the $L^2$ projections of \eqref{eq:cornertm}, \eqref{eq:cornerte} onto the discrete spaces, for $E_3$
onto the subspace of the functions of $\cW_h^{N+1}$ which vanish on the wall.

\begin{figure}[htbp]
\centering
\setlength{\tabcolsep}{3pt}
\begin{tabular}{ccc}
\includegraphics[width=0.31\textwidth,trim=156 55 69 303,clip]{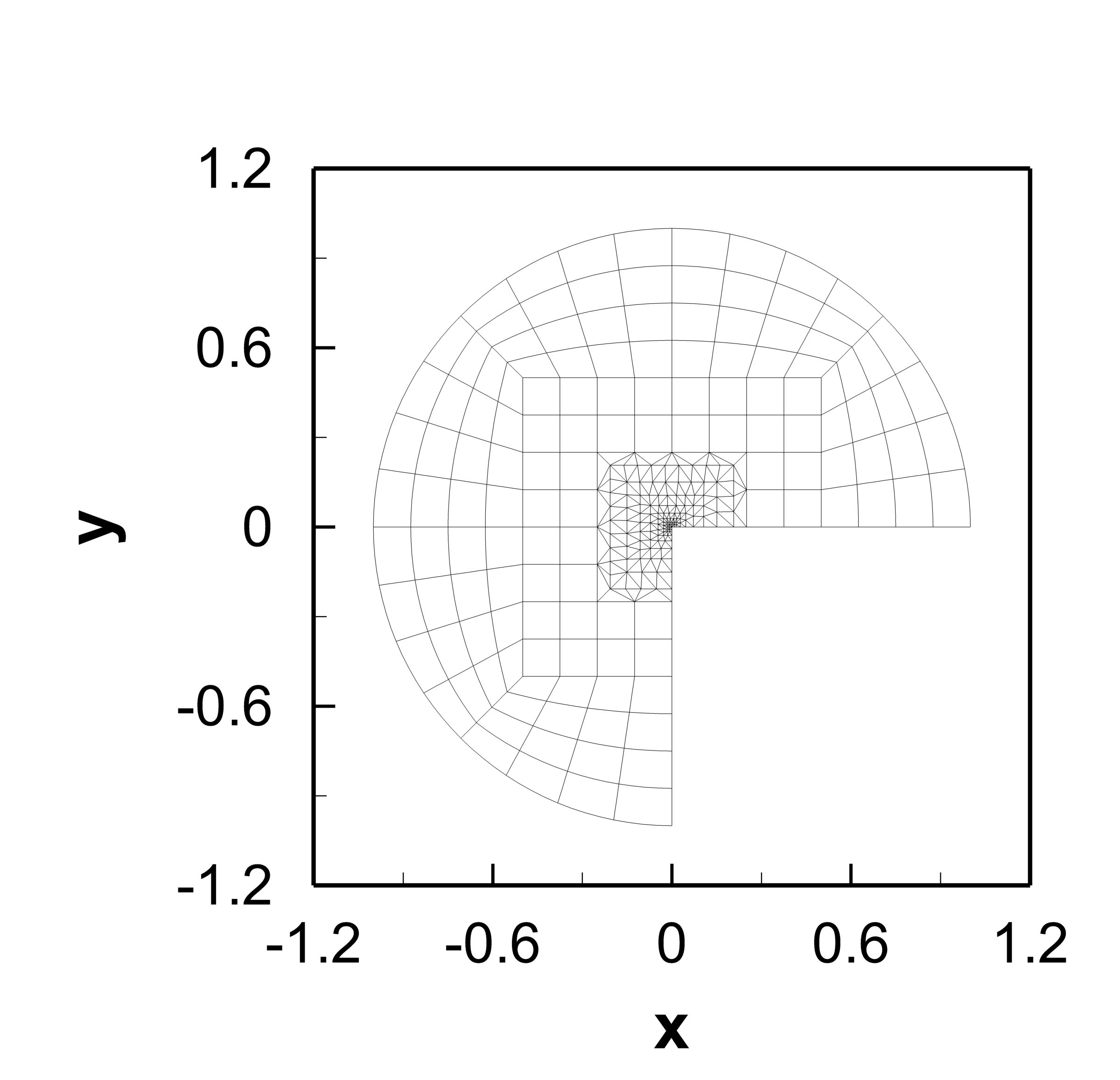} &
\includegraphics[width=0.31\textwidth,trim=156 55 69 303,clip]{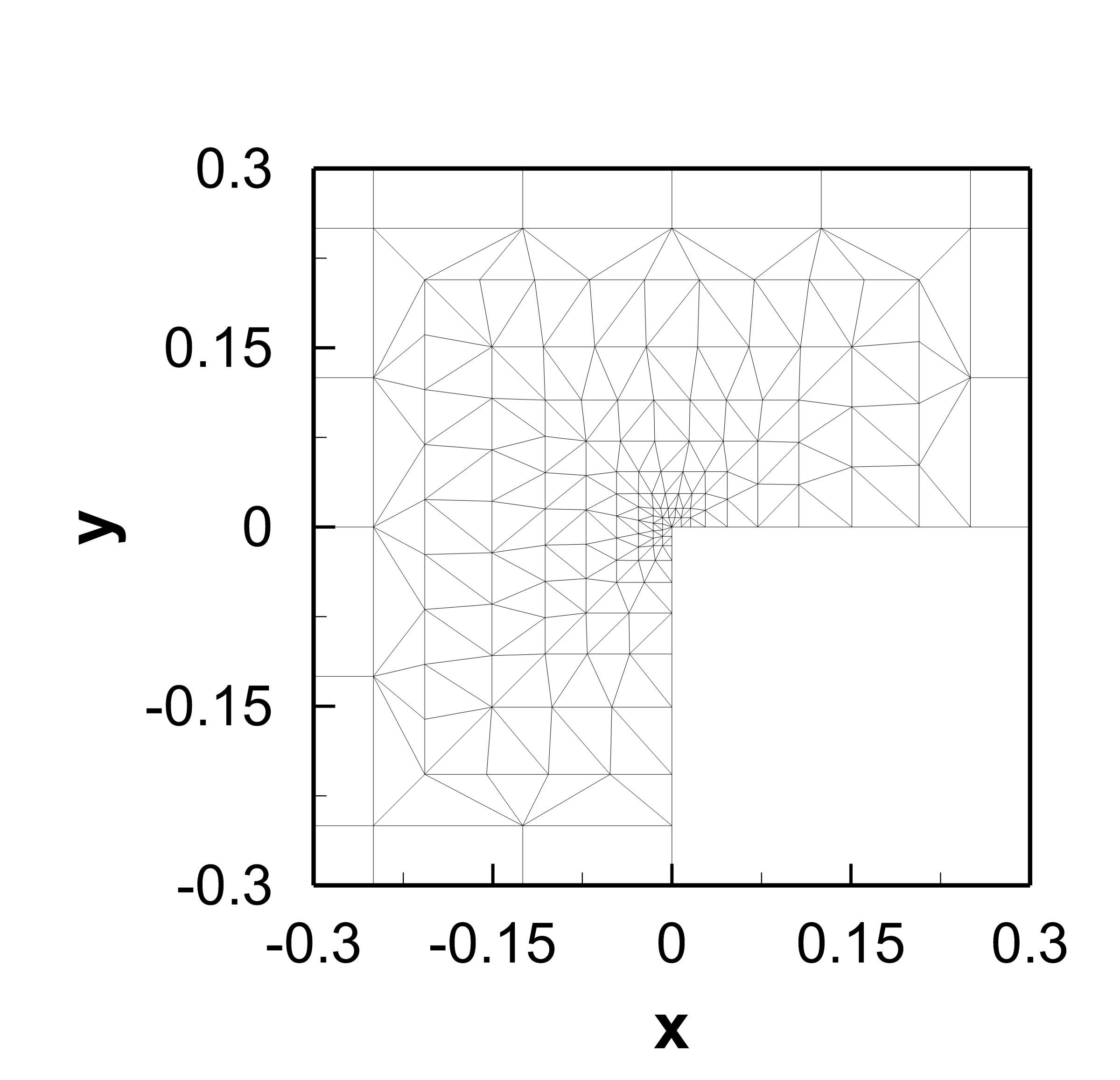} &
\includegraphics[width=0.31\textwidth,trim=156 55 69 303,clip]{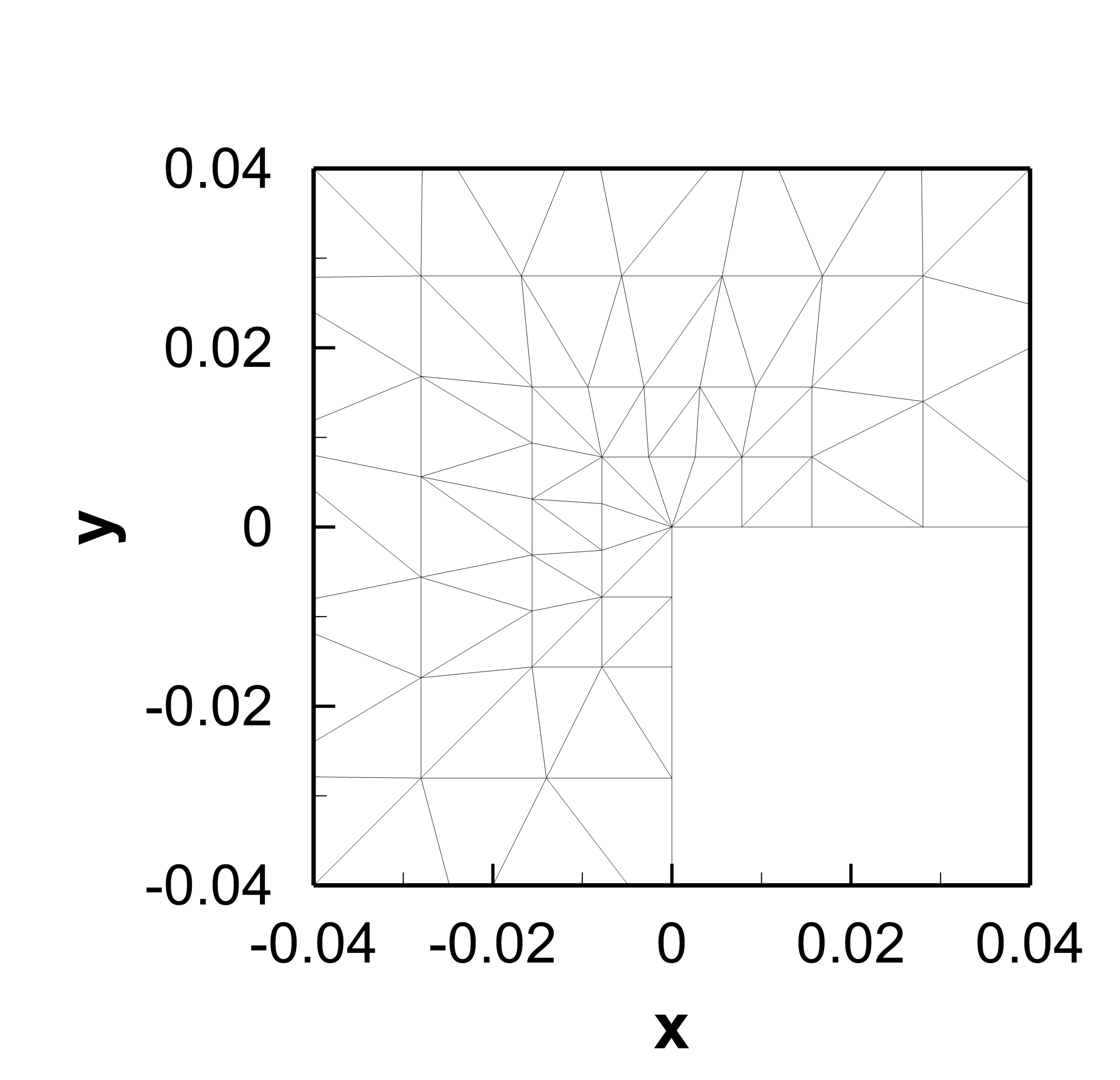}
\end{tabular}
\caption{Re-entrant corner: hybrid graded mesh with $n=4$ (272 triangles, 36 straight and 96 curved quadrilaterals) in
$\Omega$ (left) and near the corner in $[-0.3,0.3]^2$ (middle) and $[-0.04,0.04]^2$ (right).}\label{fig:cornermesh}
\end{figure}

On quasi-uniform meshes the singular fields converge with the order $2/3$ only. We therefore grade the mesh towards the corner
\cite{BabuskaKelloggPitkaranta1979}, with elements of the size $h\,r^{1-1/\beta}$ and $\beta=3$: the elements at the corner have a
size of the order $h^3$, over which the $L^2$ norm of a field proportional to $r^{-1/3}$ is of the order $h^{3\cdot2/3}=h^2$, the order of the
Crank-Nicolson scheme. The hybrid mesh, shown in Figure~\ref{fig:cornermesh} for $n=4$, depends on $n$ through $h=A/n$, $A=1/2$,
and has three zones. Around the corner, in the square $|\bx|_\infty\le A/2$, the triangles are arranged in rows between the paths
$|\bx|_\infty=\rho_i$, i.e. the three quarters of the squares of half side $\rho_i$ which lie in $\Omega$, with
\begin{equation}\label{eq:grading}
\rho_1=A\,n^{-\beta}, \qquad \rho_{i+1}=\rho_i+\min\left(h\left(\rho_i/A\right)^{1-1/\beta},\ \rho_i\right),
\end{equation}
until the path $|\bx|_\infty=A/2$; the nodes are distributed uniformly on each side of a path, with a spacing close to the distance
between neighbouring paths, and a fan of triangles fills the innermost square. Between $|\bx|_\infty=A/2$ and $|\bx|_\infty=A$ the
mesh consists of straight squares of edge length $h$, and the ring between the square $|\bx|_\infty=A$ and the circle $r=1$ of
$6n\times n$ quadrilaterals, which are curved by the second line of \eqref{eq:ogrid} with $r_1=1$ and $a=A$ as in
Section~\ref{sec:scattering}, so that the nodes on the arc lie on the unit circle. For $n=32$ the mesh has 12268 triangles and
8448 quadrilaterals, of which 6144 are curved, and $\rho_1=1.5\cdot10^{-5}$.

We use $N=2$ and the Crank-Nicolson scheme with $\Delta t=T_p/(32n)\approx0.12\,h$ until $t=T_p$, and as a control with
$\Delta t=T_p/(64n)$. The time step is thus related to $h$ and not to the size of the smallest elements, which the unconditionally
stable Crank-Nicolson scheme allows, but the condition number of the matrix of \eqref{eq:schur} grows with the ratio of $\Delta t$ to
the size of the smallest element, and with it the number of iterations of the conjugate gradient method. Since the matrix does not
change in time, it is factorized once by the sparse Cholesky method of PARDISO \cite{SchenkGaertner2004} in the Intel oneAPI Math
Kernel Library, and every time step needs only a forward and a backward substitution.

\begin{figure}[htbp]
\centering
\begin{tabular}{cc}
\includegraphics[width=0.47\textwidth,trim=10 41 100 180,clip]{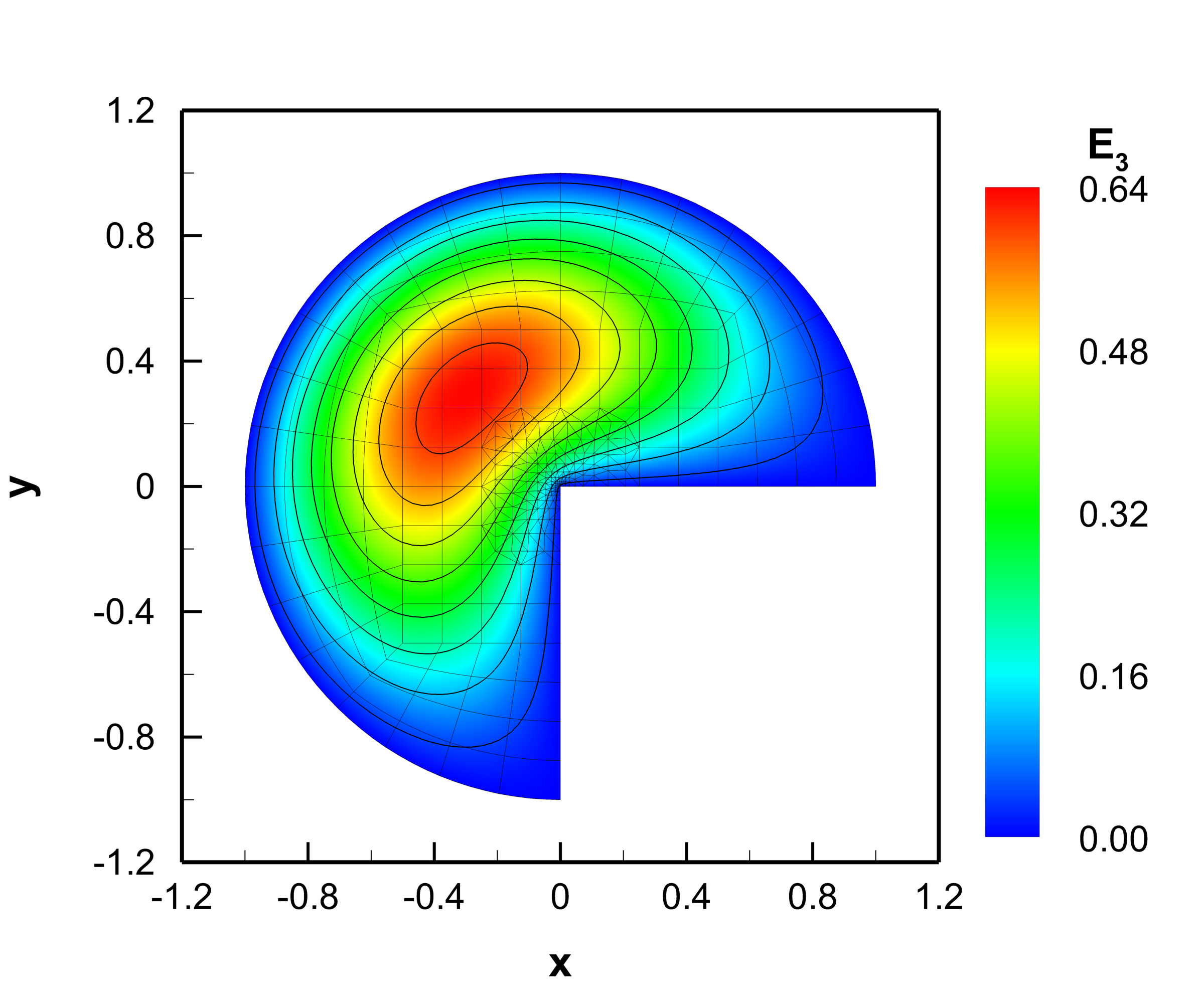} &
\includegraphics[width=0.47\textwidth,trim=10 41 100 180,clip]{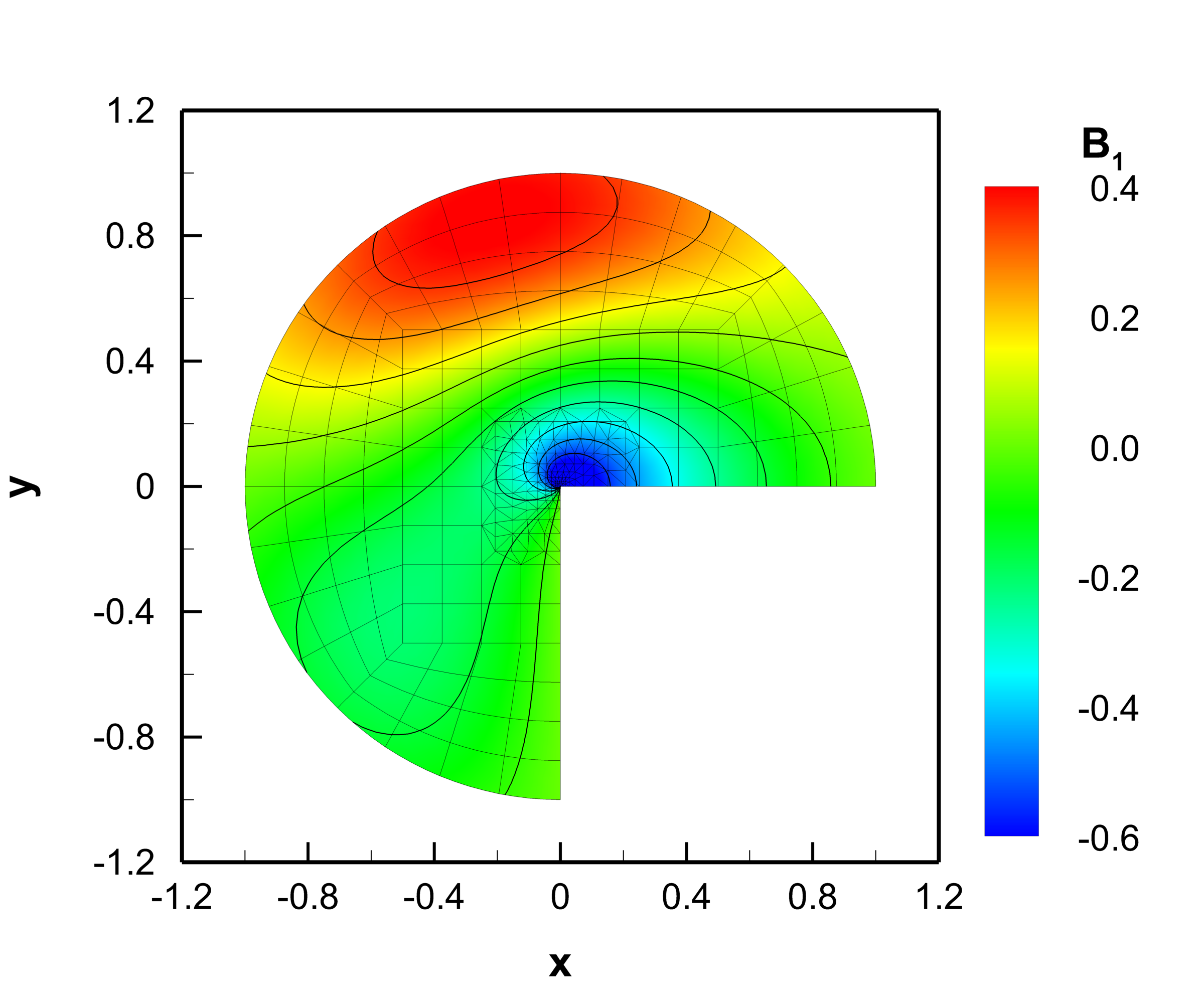}
\end{tabular}
\caption{Re-entrant corner, $n=4$, $N=2$: $E_3$ at $t=T_p$ (left) and $B_1$ at $t=T_p/4$ (right), with the edges of the elements; the
colour scale of $B_1$ is cut at $-0.6$.}\label{fig:cornerfields}
\end{figure}

Table~\ref{tab:corner} contains the largest $L^2$ errors over all time levels until $t=T_p$, since each field of \eqref{eq:cornertm},
\eqref{eq:cornerte} vanishes at some of them, for $E_3$ and $\mathbf{B}=(B_1,B_2)$ of the first and for $B_3$ and
$\mathbf{E}=(E_1,E_2)$ of the second polarization. The singular fields $\mathbf{B}$ and $\mathbf{E}$ converge with the order two, with
observed orders between 2.00 and 2.01, and their errors remain practically unchanged when $\Delta t$ is halved, so that they are
spatial errors; the error of $\mathbf{E}$
in the continuous space is about 1.5 times the error of $\mathbf{B}$ in the DG space. When $\Delta t$ is halved, the errors of
$E_3$ decrease by factors between 3.2 and 5.0 and those of $B_3$ by factors from 1.5 for $n=2$ to 3.9 for $n=32$: these
errors are dominated by the error of the Crank-Nicolson scheme, for $B_3$ on the finer meshes. In all runs the relative error of
the total energy, for which the walls give no flux, remains below $1.6\cdot10^{-13}$, and the divergence error \eqref{eq:involerrbcd} of
$\mathbf{B}_h$, over all basis functions of the continuous space including those on the wall, below $1.6\cdot10^{-15}$.
Figure~\ref{fig:cornerfields} shows $E_3$ at $t=T_p$, when $\mathbf{B}=0$, and $B_1$ at $t=T_p/4$, when $E_3=0$, on the mesh with
$n=4$ together with the edges of the elements; the colour scale of $B_1$ is cut at $-0.6$ near the corner, towards which $B_1$
grows like $r^{-1/3}$.

\begin{table}[htbp]
\centering
\caption{Re-entrant corner, hybrid graded meshes, $N=2$, Crank-Nicolson with $\Delta t=T_p/(32n)$ and $\Delta t=T_p/(64n)$: number
$N_{\textnormal{el}}$ of elements, largest $L^2$ errors over all time levels until $t=T_p$ and orders of $E_3$ and
$\mathbf{B}=(B_1,B_2)$ (polarization with $E_3=0$ on the wall) and of $B_3$ and $\mathbf{E}=(E_1,E_2)$ (polarization with $B_3=0$
on the wall).}\label{tab:corner}
\footnotesize\setlength{\tabcolsep}{3.5pt}
\begin{tabular}{rrrcrcrcrc}
\toprule
$n$ & $N_{\textnormal{el}}$ & $L^2(E_3)$ & $\mathcal{O}(E_3)$ & $L^2(\mathbf{B})$ & $\mathcal{O}(\mathbf{B})$ & $L^2(B_3)$ & $\mathcal{O}(B_3)$ & $L^2(\mathbf{E})$ & $\mathcal{O}(\mathbf{E})$\\
\midrule
\multicolumn{10}{c}{$\Delta t=T_p/(32n)$}\\
\midrule
2 & 71 & $1.3713\cdot 10^{-3}$ & -- & $8.5728\cdot 10^{-3}$ & -- & $3.0858\cdot 10^{-3}$ & -- & $1.2668\cdot 10^{-2}$ & --\\
4 & 404 & $4.2536\cdot 10^{-4}$ & 1.69 & $2.1344\cdot 10^{-3}$ & 2.01 & $5.4352\cdot 10^{-4}$ & 2.51 & $3.1680\cdot 10^{-3}$ & 2.00\\
8 & 1452 & $1.1168\cdot 10^{-4}$ & 1.93 & $5.3339\cdot 10^{-4}$ & 2.00 & $1.1917\cdot 10^{-4}$ & 2.19 & $7.9135\cdot 10^{-4}$ & 2.00\\
16 & 5528 & $2.8257\cdot 10^{-5}$ & 1.98 & $1.3334\cdot 10^{-4}$ & 2.00 & $2.8721\cdot 10^{-5}$ & 2.05 & $1.9781\cdot 10^{-4}$ & 2.00\\
32 & 20716 & $7.0855\cdot 10^{-6}$ & 2.00 & $3.3334\cdot 10^{-5}$ & 2.00 & $7.1144\cdot 10^{-6}$ & 2.01 & $4.9452\cdot 10^{-5}$ & 2.00\\
\midrule
\multicolumn{10}{c}{$\Delta t=T_p/(64n)$}\\
\midrule
2 & 71 & $4.2255\cdot 10^{-4}$ & -- & $8.5727\cdot 10^{-3}$ & -- & $2.0023\cdot 10^{-3}$ & -- & $1.2645\cdot 10^{-2}$ & --\\
4 & 404 & $8.5974\cdot 10^{-5}$ & 2.30 & $2.1344\cdot 10^{-3}$ & 2.01 & $2.5363\cdot 10^{-4}$ & 2.98 & $3.1664\cdot 10^{-3}$ & 2.00\\
8 & 1452 & $2.6593\cdot 10^{-5}$ & 1.69 & $5.3339\cdot 10^{-4}$ & 2.00 & $3.9296\cdot 10^{-5}$ & 2.69 & $7.9134\cdot 10^{-4}$ & 2.00\\
16 & 5528 & $6.9807\cdot 10^{-6}$ & 1.93 & $1.3334\cdot 10^{-4}$ & 2.00 & $7.8044\cdot 10^{-6}$ & 2.33 & $1.9781\cdot 10^{-4}$ & 2.00\\
32 & 20716 & $1.7661\cdot 10^{-6}$ & 1.98 & $3.3334\cdot 10^{-5}$ & 2.00 & $1.8181\cdot 10^{-6}$ & 2.10 & $4.9452\cdot 10^{-5}$ & 2.00\\
\bottomrule
\end{tabular}

\end{table}

\FloatBarrier

\section{Conclusions}\label{sec:conclusions}

In this paper the compatible pair of CG-DG approximation spaces of \cite{CompatibleDG1} has been extended to general
quadrilaterals and to curved isoparametric triangles and quadrilaterals, by dividing the polynomials of Table~\ref{tab:spaces}
by the determinant of the Jacobian matrix
of the element mapping and by computing the mass matrix and the stiffness tensor with one and the same quadrature formula which
satisfies (Q1) and (Q2). The primary discrete nabla operator is then the exact gradient, the discrete Schwarz theorem and the two
discrete vector calculus identities hold exactly, the fields are written in the physical Cartesian components, and the DG space
is chosen element by element, so that straight and curved elements of all types can be combined in one mesh. In three space
dimensions the same holds for straight and curved tetrahedra, hexahedra, prisms and pyramids with the polynomials of
Table~\ref{tab:spaces3d}, with the determinant $d$ of the element mapping and with a quadrature formula which satisfies (Q1) and
(Q2$'$). The compatible schemes of \cite{CompatibleDG1} for linear acoustics, the vacuum Maxwell equations and the Maxwell-GLM
system carry over to such meshes without further changes: they conserve the discrete total energy exactly, they are free-stream
preserving without the need to impose discrete metric identities, by the argument of the discrete Schwarz theorem applied
element by element to the coordinate functions, they
preserve the curl-free and
the divergence-free involutions up to machine precision also over long times, and for smooth solutions and with a time discretization of sufficient
accuracy the fields of the continuous space converge with the order $N+2$ in two and three space dimensions.

Wall and far-field boundary conditions naturally fit into this structure, because they act only on the equation of the continuous field:
the sound-hard wall is the natural condition of the weak form, the perfectly conducting wall an essential condition, and the
first-order absorbing condition adds a boundary mass matrix and the data of the incident wave. The DG fields continue to change
only by exact gradients and curls of continuous fields, so that the involutions hold in all rows of the continuous space, including
those on the boundary, as soon as the boundary integral of the field over $\partial\Omega$ is taken into account, and the Crank-Nicolson scheme satisfies
the energy balance with the boundary flux exactly. For the scattering of a plane wave at a circular cylinder, computed on a mesh of
curved and straight quadrilaterals, the scheme reproduces the exact time-harmonic solutions of acoustics and of the Maxwell
equations; the remaining deviation is mainly the phase error of the Crank-Nicolson scheme, which accumulates along the path of the
incident wave. At a re-entrant corner of the wall, where the magnetic field of one polarization and the electric
field of the other one are unbounded, a graded hybrid mesh of triangles and quadrilaterals restores the second-order
convergence of both singular fields, in the DG and in the continuous space; their errors remain practically unchanged when the
time step is
halved, so that this order is that of the spatial discretization.

Future work concerns the following directions. Curved boundaries of general shape, given for instance by a CAD description,
require a placement of the nodes of the boundary elements, in particular of the interior ones, with which the isoparametric mapping
approximates the boundary with the full order; the scattering of a plane wave at a perfectly conducting sphere, which is described
by the series of Mie, is the natural test in three space dimensions. On curved hexahedra the DG space of Table~\ref{tab:spaces3d}
has $27(N+1)^3$ functions, and for large problems the variant of Remark~\ref{rem:points3d}, with the values in the quadrature
points, fewer unknowns and a diagonal mass matrix, is the more economical choice; mappings of degrees other than $M=1$ and $M=N+1$,
which are covered by Propositions~\ref{prop:gradient} and \ref{prop:gradient3d}, have not been tested yet. For wave propagation over
long distances the space-time CG methods of \cite{DumbserPerugiaZampa} reduce the phase error of the Crank-Nicolson scheme, and
absorbing layers which damp only the continuous field keep the involutions exact. Finally, the construction rests on the fact that
the antisymmetric products of derivatives which enter the discrete Schwarz theorem do not depend on the metric of the element
mapping, see Lemma~\ref{lem:jacobian} and Remark~\ref{rem:piola}: they are the components of the exterior product of two
differentials, while the metric enters only through the gradient and through the volume element. This holds in the same way on
curved surfaces and, more generally, on Riemannian manifolds, on which finite element exterior calculus \cite{HolstStern2012}
and discrete de Rham complexes \cite{DroniouHanotOliynyk2025} have already been formulated. We therefore expect that the framework can be generalized to
manifolds, with DG spaces adapted to the metric of each element, which would provide compatible schemes for wave propagation and
for the Maxwell equations on the sphere and on other curved manifolds. We also plan to employ the new compatible derivative operators developed in this paper to extend the thermodynamically compatible Lagrangian schemes of \cite{BoscheriDumbserMaire2024,BoscheriDumbserLoubereMaire2026} to arbitrary high order of accuracy in space. 

\section*{Acknowledgments}

M.D. was funded by the Fondazione Caritro via the project SOPHOS and by the European Research Council (ERC) under the European
Union's Horizon Europe research and innovation programme via the project SOPHOS, grant agreement no. ERC-ADG-2025-101265878-SOPHOS.
Views and opinions expressed are however those of the authors only and do not necessarily reflect those of the European Union or
the European Research Council Executive Agency. Neither the European Union nor the granting authority can be held responsible for
them.

M.D. is a member of the INdAM GNCS group.

M.R. is a member of the CARDAMOM team of the Inria centre at the University of Bordeaux.

\section*{Declaration of generative AI and AI-assisted technologies}

The authors used the AI assistants Claude Opus 5.5 (Anthropic) and Codex Astra 6.2 (OpenAI) in order to draft parts of the text, to search the literature and to improve language, notation and consistency of the text and of the proofs.
The Fortran code that produced the computational results was written by the authors from scratch and was extended with the help of the AI system Claude Code Opus 5.5 (Anthropic). 
After using these AI tools, the authors reviewed and edited the text and the code as needed and take full responsibility for the content of the published article.

\appendix

\section{Consistency estimate in $\cU_h(T)$}\label{sec:cons}

The hypotheses \eqref{eq:H} imply $\dJ\ge c\,h_T^2$, since $1/\dJ=\det\bJ^{-1}\le C\,\|\bJ^{-1}\|^2_{L^\infty(\hT)}$, and
$\|\hd^j\dJ\|_{L^\infty(\hT)}\le C\,h_T^{j+2}$, $j\ge0$, by the Leibniz rule, since $\dJ$ is a sum of products of two first
derivatives of the mapping.

\emph{Step 1} (projection on $\hT$). Let $\hat{f}=\hat{u}\,\dJ$ and let $\widehat{\Pi}_{\cR}\hat{f}\in\cR(\hT)$ be its $L^2(\hT)$
projection onto $\cR(\hT)$, $\int_{\hT}\hat{q}_c\,\widehat{\Pi}_{\cR}\hat{f}\,d\bxi=\int_{\hT}\hat{q}_c\,\hat{f}\,d\bxi$ for
$c=1,\dots,N_U$. We define the operator $P_T$ by
\begin{equation}\label{eq:PT}
\widehat{P_Tu} = \frac{\widehat{\Pi}_{\cR}\left(\hat{u}\,\dJ\right)}{\dJ}.
\end{equation}
By \eqref{eq:U}, $P_Tu\in\cU_h(T)$, and $P_Tu=u$ for $u\in\cU_h(T)$, since then $\hat{u}\,\dJ\in\cR(\hT)$. $P_T$ is therefore a
projection onto $\cU_h(T)$, but not the $L^2$ projection $\Pi_T$ of Section~\ref{sec:app} unless $\dJ$ is constant.

\emph{Step 2} (estimate on $\hT$). The space $\cR(\hT)$ contains $\PP_{p_{\cR}-1}(\hT)$, with $p_{\cR}=N+M$ on triangles and
$p_{\cR}=N+M+1$ on quadrilaterals, and the Bramble--Hilbert lemma \cite{CiarletRaviart1972,ciarlet78} gives
\begin{eqnarray*}
\|\hat{f}-\widehat{\Pi}_{\cR}\hat{f}\|_{L^2(\hT)} \le \widehat{C}\,|\hat{f}|_{H^s(\hT)}, \qquad 1\le s\le p_{\cR}.
\end{eqnarray*}

\emph{Step 3} (mapping back to $T$). By \eqref{eq:PT}, $(u-P_Tu)\circ\bx_T=(\hat{f}-\widehat{\Pi}_{\cR}\hat{f})/\dJ$, and with
$d\bx=\dJ\,d\bxi$
\begin{eqnarray*}
\|u-P_Tu\|^2_{L^2(T)} = \int\limits_{\hT} \frac{\left(\hat{f}-\widehat{\Pi}_{\cR}\hat{f}\right)^2}{\dJ}\,d\bxi
\ \le\ \frac{\|\hat{f}-\widehat{\Pi}_{\cR}\hat{f}\|^2_{L^2(\hT)}}{\min_{\hT}\dJ}
\ \le\ \frac{\widehat{C}^2\,|\hat{f}|^2_{H^s(\hT)}}{c\,h_T^2}.
\end{eqnarray*}

\emph{Step 4} (scaling). By \eqref{eq:H} and \cite[Lemma 1]{CR72a}, with $\min_{\hT}\dJ\ge c\,h_T^2$,
$|\hat{u}|_{H^m(\hT)}\le C\,h_T^{m-1}\|u\|_{H^m(T)}$ for
$0\le m\le s$, and the Leibniz rule with the bounds on the derivatives of $\dJ$ gives
\begin{eqnarray*}
|\hat{f}|_{H^s(\hT)} &\le& C\sum_{j=0}^{s} |\hat{u}|_{H^{s-j}(\hT)}\,\|\hd^j\dJ\|_{L^\infty(\hT)}
\ \le\ C\sum_{j=0}^{s} h_T^{s-j-1}\,h_T^{j+2}\,\|u\|_{H^s(T)} \ = \ C\,h_T^{s+1}\|u\|_{H^s(T)}.
\end{eqnarray*}
Inserting this into the bound of Step 3 leads to
\begin{equation}\label{eq:L2-error1}
\|u-P_Tu\|_{L^2(T)} \le C\,h_T^{s}\,\|u\|_{H^s(T)}, \qquad 1\le s\le p_{\cR}.
\end{equation}
Since the $L^2$ projection is the best approximation in $\cU_h(T)$, $\|u-\Pi_Tu\|_{L^2(T)}\le\|u-P_Tu\|_{L^2(T)}$, and
\eqref{eq:L2-error1} with $s=p_{\cR}$ gives \eqref{eq:L2-error}.

\section{Verification of the discrete Schwarz theorem and of free-stream preservation in two space dimensions}\label{sec:numerics}

\begin{figure}[htbp]
\centering
\includegraphics[width=\textwidth]{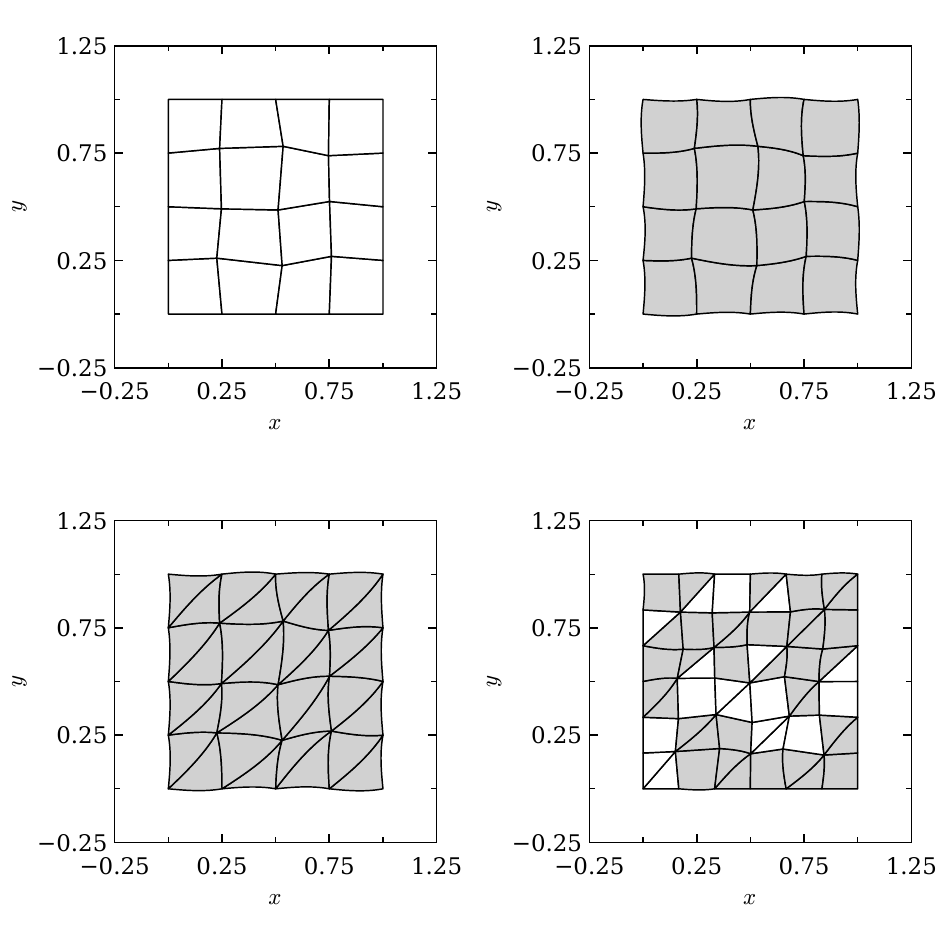}
\caption{The four meshes for $N=2$, i.e. with a geometry of degree three on the curved elements, which are shaded: mesh A of
straight general quadrilaterals (top left), mesh B of curved quadrilaterals (top right), mesh C of curved triangles (bottom left)
and the hybrid mesh D of straight and curved triangles and quadrilaterals (bottom right).}\label{fig:meshes}
\end{figure}

This appendix verifies Propositions~\ref{prop:exact} and \ref{prop:straightquad}, Theorem~\ref{thm:schwarz} and
Corollary~\ref{cor:freestream} at the level of the rounding errors, independently of any time dependent computation. The four meshes of Figure~\ref{fig:meshes} are used. They are obtained from $4\times 4$ cells (meshes A, B and C) and from
$6\times 6$ cells (mesh D) on the unit square, whose interior vertices are displaced randomly by up to 15 per cent of the cell
size. Mesh A consists of straight general quadrilaterals. In mesh B all edges of these quadrilaterals are curved. In mesh C each
cell is split into two triangles and all edges are curved. Mesh D is a chessboard of quadrilaterals and of pairs of triangles in
which 27 of the 102 edges, chosen randomly, are curved; it contains all four element types of Table~\ref{tab:spaces} as
neighbours of each other. A curved edge is obtained by displacing the points of the straight edge in the normal direction by up to
about 4 per cent of its length, with a profile which is not symmetric with respect to the midpoint of the edge, and by blending this
displacement into the interior of the adjacent elements. Since edges on the boundary are curved as well, the meshes B, C and D
do not cover the unit square exactly. The nodes of the continuous space are placed on this geometry and the
element mapping is the interpolation polynomial of degree $M=N+1$ through the nodes, so that the curved elements are
isoparametric. Table~\ref{tab:meshes} lists the numbers of elements and the smallest value of the ratio
\begin{equation}\label{eq:theta}
\vartheta_T = \frac{\min\limits_g\,\dJ(\bxi_g)}{\max\limits_g\,\dJ(\bxi_g)}
\end{equation}
of all elements and all degrees $N$, which measures the variation of the determinant inside an element.

\begin{table}[htbp]
\centering
\caption{Numbers of straight and curved elements of the four meshes, number $N_W^{\textnormal{glob}}$ of degrees of freedom of
the continuous space for $N=2$ and smallest ratio \eqref{eq:theta}.}\label{tab:meshes}
\begin{tabular}{ccccccc}
\toprule
 & \multicolumn{2}{c}{triangles} & \multicolumn{2}{c}{quadrilaterals} & & \\
\cmidrule(r){2-3}\cmidrule(lr){4-5}
mesh & straight & curved & straight & curved & $N_W^{\textnormal{glob}}$ ($N=2$) & $\min\limits_T \vartheta_T$\\
\midrule
A & 0 & 0 & 16 & 0 & 169 & 0.67\\
B & 0 & 0 & 0 & 16 & 169 & 0.59\\
C & 0 & 32 & 0 & 0 & 169 & 0.59\\
D & 12 & 24 & 6 & 12 & 361 & 0.61\\
\bottomrule
\end{tabular}

\end{table}

On quadrilaterals we use the tensor product of the Gauss-Legendre formula with $n$ points per direction, and on triangles the
same formula in collapsed coordinates, which is exact for $\PP_{2n-2}(\hT)$. With $n=m+1$, where $m$ is the degree of the
polynomials of $\cR(\hT)$, both conditions (Q1) and (Q2) are satisfied, and on quadrilaterals this is the smallest number of
points for which (Q1) can hold. Three quantities are reported,
\begin{eqnarray}
\delta_\nabla &=& \max_{T}\ \frac{\max\limits_{r,m,\bxi} \left| \partial_m\psi_r - \sum_{c} G_{crm}\,\phi_c \right|}{\max\limits_{r,m,\bxi} \left| \partial_m\psi_r \right|}, \label{eq:dgrad}\\
\delta_S &=& \max_{r,s}\ \left| \sum_{T}\sum_{c=1}^{N_U} \left( K_{cr1}\,G_{cs2} - K_{cr2}\,G_{cs1} \right) \right|, \label{eq:dS}\\
\delta_F &=& \max_{r,j}\ \left| \sum_{T}\sum_{c=1}^{N_U} K_{crj}\,e^c \right|, \qquad \sum_{d=1}^{N_U} D_{cd}\,e^d = \left< \phi_c, 1 \right>_T. \label{eq:dF}
\end{eqnarray}
The first one is the relative error of the reproduced gradient \eqref{eq:exact}, evaluated in the points of the Gauss formula
with $n+3$ points per direction, which are different from the quadrature points. The second one is the largest coefficient of a
degree of freedom $Z^s$ in the difference of the two sides of \eqref{eq:schwarz} for $j=1$ and $k=2$, taken over all $s$ and over
those $r$ whose basis function vanishes on the boundary of the mesh; by the paragraph after Corollary~\ref{cor:identities} it is
also the defect of the two identities \eqref{eq:rotgrad} and \eqref{eq:divrot}. The contributions of the individual elements to
$\delta_S$ are of the order of one. The third one is the largest entry of the dual discrete gradient \eqref{eq:freestream} of
the constant one, over the same rows $r$ and over $j\in\{1,2\}$; the coefficients $e^c$ are those of the projection of the
constant one onto $\cU_h(T)$ with the discrete scalar product, which reproduces the constant, since it belongs to $\cU_h(T)$.
The contributions of the individual elements to $\delta_F$ lie between $0.07$ and $0.2$, and the primary part
$\sum_s G_{csk}$ of \eqref{eq:freestream} is at most $2.8\cdot10^{-15}$ relative to the largest $|G_{csk}|$ on all four meshes.

Table~\ref{tab:compatible} contains the results for the DG space of Table~\ref{tab:spaces}, chosen element by element, for
$N\le 3$. The physical gradient is reproduced and the discrete Schwarz theorem holds up to rounding errors on all four meshes, with
$n=m+1$ as well as with $n=14$ points per direction, which confirms that the theorem does not rely on the accuracy of the
quadrature. The column of the values in the quadrature points refers to Remark~\ref{rem:points}, with $N+1$ points per
direction, and the last column confirms Corollary~\ref{cor:freestream}: the dual discrete gradient of the constant one vanishes
up to rounding errors on all four meshes, also on the curved elements.

\begin{table}[htbp]
\centering
\caption{DG space of Table~\ref{tab:spaces}, chosen element by element: numbers $N_W^{\textnormal{glob}}$ of degrees of freedom of
the continuous space and $N_U^{\textnormal{glob}}$ of DG functions per Cartesian component, error $\delta_\nabla$ of the
reproduced gradient \eqref{eq:dgrad} for $n=m+1$ and defect $\delta_S$ of the discrete Schwarz theorem \eqref{eq:dS} for
$n=m+1$ and for $n=14$ quadrature points per direction, and with the values in the quadrature points as DG degrees of freedom,
see Remark~\ref{rem:points}. Last column: free-stream defect $\delta_F$ \eqref{eq:dF} for $n=m+1$.}\label{tab:compatible}
\setlength{\tabcolsep}{4.5pt}
\begin{tabular}{ccrrccccc}
\toprule
 & & & & & \multicolumn{2}{c}{$\delta_S$, DG space of Table~\ref{tab:spaces}} & $\delta_S$, values in the & \\
\cmidrule(lr){6-7}
mesh & $N$ & $N_W^{\textnormal{glob}}$ & $N_U^{\textnormal{glob}}$ & $\delta_\nabla$ & $n=m+1$ & $n=14$ & quadrature points & $\delta_F$\\
\midrule
A & 0 & 25 & 64 & $7.9\cdot 10^{-16}$ & $2.8\cdot 10^{-16}$ & $5.6\cdot 10^{-16}$ & $5.6\cdot 10^{-17}$ & $1.2\cdot 10^{-16}$\\
 & 1 & 81 & 144 & $6.0\cdot 10^{-15}$ & $3.9\cdot 10^{-16}$ & $1.7\cdot 10^{-15}$ & $3.4\cdot 10^{-16}$ & $1.5\cdot 10^{-16}$\\
 & 2 & 169 & 256 & $2.1\cdot 10^{-14}$ & $2.0\cdot 10^{-15}$ & $2.5\cdot 10^{-15}$ & $1.4\cdot 10^{-15}$ & $9.3\cdot 10^{-16}$\\
 & 3 & 289 & 400 & $3.1\cdot 10^{-14}$ & $4.2\cdot 10^{-15}$ & $4.4\cdot 10^{-15}$ & $6.2\cdot 10^{-15}$ & $1.7\cdot 10^{-15}$\\
B & 1 & 81 & 256 & $5.1\cdot 10^{-15}$ & $1.3\cdot 10^{-15}$ & $1.6\cdot 10^{-15}$ & $3.3\cdot 10^{-16}$ & $2.2\cdot 10^{-16}$\\
 & 2 & 169 & 576 & $2.4\cdot 10^{-14}$ & $1.9\cdot 10^{-15}$ & $2.2\cdot 10^{-15}$ & $1.3\cdot 10^{-15}$ & $4.6\cdot 10^{-16}$\\
 & 3 & 289 & 1024 & $3.7\cdot 10^{-14}$ & $8.4\cdot 10^{-15}$ & $4.4\cdot 10^{-15}$ & $6.0\cdot 10^{-15}$ & $1.2\cdot 10^{-15}$\\
C & 1 & 81 & 192 & $6.5\cdot 10^{-15}$ & $1.1\cdot 10^{-15}$ & $2.4\cdot 10^{-15}$ & $5.6\cdot 10^{-16}$ & $3.1\cdot 10^{-16}$\\
 & 2 & 169 & 480 & $1.4\cdot 10^{-14}$ & $1.9\cdot 10^{-15}$ & $3.6\cdot 10^{-15}$ & $1.6\cdot 10^{-15}$ & $8.0\cdot 10^{-16}$\\
 & 3 & 289 & 896 & $4.2\cdot 10^{-14}$ & $6.0\cdot 10^{-15}$ & $6.0\cdot 10^{-15}$ & $5.3\cdot 10^{-15}$ & $1.0\cdot 10^{-15}$\\
D & 1 & 169 & 426 & $1.0\cdot 10^{-14}$ & $1.4\cdot 10^{-15}$ & $2.7\cdot 10^{-15}$ & $6.7\cdot 10^{-16}$ & $4.3\cdot 10^{-16}$\\
 & 2 & 361 & 960 & $3.5\cdot 10^{-14}$ & $2.3\cdot 10^{-15}$ & $3.4\cdot 10^{-15}$ & $1.6\cdot 10^{-15}$ & $1.1\cdot 10^{-15}$\\
 & 3 & 625 & 1710 & $5.7\cdot 10^{-14}$ & $9.1\cdot 10^{-15}$ & $6.7\cdot 10^{-15}$ & $6.2\cdot 10^{-15}$ & $2.2\cdot 10^{-15}$\\
\bottomrule
\end{tabular}

\end{table}

Table~\ref{tab:noncompatible} contains the same quantities for the two spaces of Section~\ref{sec:noncompatible}, computed with
14 Gauss points per direction, i.e. with more quadrature points than DG functions. The gradient is not reproduced, and on the
meshes B, C and D the defect of the discrete Schwarz theorem lies between $6.0\cdot10^{-7}$ and $9.5\cdot10^{-3}$, instead of at
the level of the rounding errors. On mesh A the polynomials which are not divided by $\dJ$ satisfy the theorem, in agreement with
Proposition~\ref{prop:straightquad}, since 14 Gauss points integrate their matrices exactly for $N\le 3$.

\begin{table}[htbp]
\centering
\caption{DG spaces which do not contain the physical gradient: polynomials of $\cR(\hT)$ which are not divided by $\dJ$, and space
of the straight element used on all elements, which on mesh A is the space of Table~\ref{tab:spaces}. Error $\delta_\nabla$ of
the gradient \eqref{eq:dgrad} and defect $\delta_S$ of the discrete Schwarz theorem \eqref{eq:dS}.}\label{tab:noncompatible}
\begin{tabular}{cccccc}
\toprule
 & & \multicolumn{2}{c}{not divided by $\det\mathbf{J}$} & \multicolumn{2}{c}{space of the straight element}\\
\cmidrule(lr){3-4}\cmidrule(l){5-6}
mesh & $N$ & $\delta_\nabla$ & $\delta_S$ & $\delta_\nabla$ & $\delta_S$\\
\midrule
A & 0 & $6.1\cdot 10^{-2}$ & $8.3\cdot 10^{-16}$ & -- & --\\
 & 1 & $6.5\cdot 10^{-2}$ & $2.0\cdot 10^{-15}$ & -- & --\\
 & 2 & $6.2\cdot 10^{-2}$ & $4.4\cdot 10^{-15}$ & -- & --\\
 & 3 & $6.6\cdot 10^{-2}$ & $8.4\cdot 10^{-15}$ & -- & --\\
B & 1 & $2.5\cdot 10^{-2}$ & $9.2\cdot 10^{-6\phantom{0}}$ & $6.6\cdot 10^{-2}$ & $2.3\cdot 10^{-4}$\\
 & 2 & $9.1\cdot 10^{-3}$ & $1.2\cdot 10^{-6\phantom{0}}$ & $8.1\cdot 10^{-2}$ & $4.9\cdot 10^{-4}$\\
 & 3 & $1.3\cdot 10^{-3}$ & $6.0\cdot 10^{-7\phantom{0}}$ & $7.4\cdot 10^{-2}$ & $8.7\cdot 10^{-4}$\\
C & 1 & $4.2\cdot 10^{-2}$ & $8.1\cdot 10^{-5\phantom{0}}$ & $1.2\cdot 10^{-1}$ & $5.0\cdot 10^{-3}$\\
 & 2 & $1.9\cdot 10^{-2}$ & $2.5\cdot 10^{-5\phantom{0}}$ & $1.1\cdot 10^{-1}$ & $7.1\cdot 10^{-3}$\\
 & 3 & $2.0\cdot 10^{-3}$ & $2.9\cdot 10^{-6\phantom{0}}$ & $8.7\cdot 10^{-2}$ & $9.5\cdot 10^{-3}$\\
D & 1 & $6.5\cdot 10^{-2}$ & $4.8\cdot 10^{-5\phantom{0}}$ & $1.1\cdot 10^{-1}$ & $2.1\cdot 10^{-3}$\\
 & 2 & $6.5\cdot 10^{-2}$ & $2.2\cdot 10^{-5\phantom{0}}$ & $9.7\cdot 10^{-2}$ & $3.7\cdot 10^{-3}$\\
 & 3 & $6.9\cdot 10^{-2}$ & $3.3\cdot 10^{-6\phantom{0}}$ & $8.4\cdot 10^{-2}$ & $7.6\cdot 10^{-3}$\\
\bottomrule
\end{tabular}

\end{table}

\FloatBarrier

\section{Verification of the discrete Schwarz theorem and of free-stream preservation in three space dimensions}\label{sec:numerics3d}

This appendix verifies Proposition~\ref{prop:gradient3d}, Theorem~\ref{thm:schwarz3d} and Corollary~\ref{cor:freestream} at the level
of the rounding errors.

\begin{figure}[htbp]
\centering
\includegraphics[width=\textwidth]{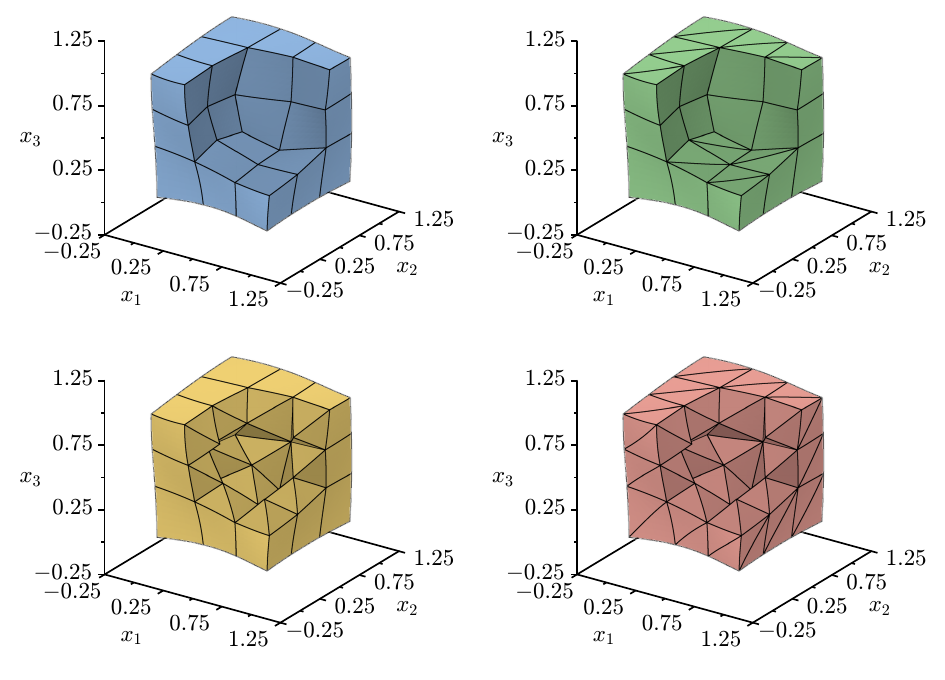}
\caption{The meshes E (top left), F (top right), G (bottom left) and H (bottom right) with curved isoparametric elements for
$N=2$, i.e. with a geometry of degree three. Hexahedra are shown in blue, prisms in green, pyramids in yellow and tetrahedra in
red. The elements whose centre lies in the octant $x_1>0.4$, $x_2<0.6$, $x_3>0.4$ are blanked in order to show the interior of
the mesh, and the faces which become visible in this way are drawn darker.}\label{fig:meshes3d}
\end{figure}

\begin{figure}[htbp]
\centering
\includegraphics[width=\textwidth]{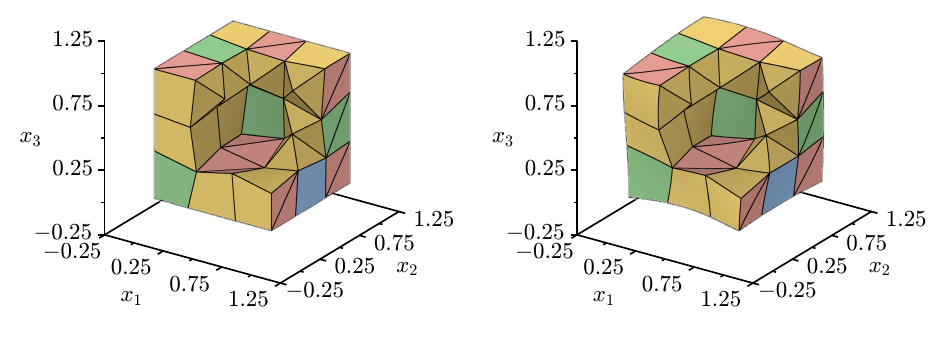}
\caption{The hybrid mesh I with straight elements (left) and with curved isoparametric elements for $N=2$ (right). Colours and
blanking as in Figure~\ref{fig:meshes3d}.}\label{fig:hybrid3d}
\end{figure}

Five meshes of the unit cube are used, which are obtained from $3\times 3\times 3$ hexahedral cells whose vertices are displaced
randomly by up to 15 per cent of the cell size, the vertices on the boundary only within the boundary, so that the faces of the
cells are bilinear and not planar. In mesh E each cell is one hexahedron, in mesh F it is split into two prisms, in mesh G into
six pyramids with a common apex close to the centre of the cell, and in mesh H each of these pyramids is split into two
tetrahedra. In the hybrid mesh I a cell is either a hexahedron, or two prisms, or six such pyramids, each of which is kept or
split into two tetrahedra, as the conformity with the adjacent cells requires and randomly otherwise.
Table~\ref{tab:meshes3d} lists the numbers of elements and Table~\ref{tab:faces3d} the pairs of element types which share a face
in mesh I: it contains all pairs which this construction can produce, in particular pyramids adjacent to tetrahedra across
triangular faces and to hexahedra and prisms across their bases; a pyramid and a prism with a common triangular face do not
occur. Each mesh is used with straight elements and with curved isoparametric elements. For the latter all nodes of the continuous
space are displaced by a smooth vector field with the amplitude $0.04$, which is 12 per cent of the cell size, and the element
mapping is the interpolant of degree $M=N+1$ through the displaced nodes. Figure~\ref{fig:meshes3d} shows the meshes E to H
with curved elements and Figure~\ref{fig:hybrid3d} the hybrid mesh I with straight and with curved elements; the elements in the
octant next to the observer are blanked there, so that the interior of the meshes is visible. The ratio \eqref{eq:theta} is
computed with $d$ of \eqref{eq:kappa}.

\begin{table}[htbp]
\centering
\caption{Numbers of elements of the five meshes in three space dimensions, number $N_W^{\textnormal{glob}}$ of degrees of freedom
of the continuous space for $N=2$ and smallest ratio \eqref{eq:theta}, computed with $d$, for the straight and for the curved
elements.}\label{tab:meshes3d}
\begin{tabular}{cccccccc}
\toprule
 & & & & & & \multicolumn{2}{c}{$\min\limits_T \vartheta_T$}\\
\cmidrule(l){7-8}
mesh & tetrahedra & hexahedra & prisms & pyramids & $N_W^{\textnormal{glob}}$ ($N=2$) & straight & curved\\
\midrule
E & 0 & 27 & 0 & 0 & 1000 & 0.38 & 0.30\\
F & 0 & 0 & 54 & 0 & 1000 & 0.43 & 0.36\\
G & 0 & 0 & 0 & 162 & 1729 & 0.55 & 0.43\\
H & 324 & 0 & 0 & 0 & 1729 & 1.00 & 0.59\\
I & 90 & 3 & 12 & 63 & 1486 & 0.63 & 0.48\\
\bottomrule
\end{tabular}

\end{table}

\begin{table}[htbp]
\centering
\caption{Hybrid mesh I: numbers of interior faces according to the types of the two adjacent elements.}\label{tab:faces3d}
\begin{tabular}{lc@{\qquad\qquad}lc}
\toprule
\multicolumn{2}{c}{quadrilateral faces} & \multicolumn{2}{c}{triangular faces}\\
\cmidrule(r){1-2}\cmidrule(l){3-4}
elements & number & elements & number\\
\midrule
hexahedron -- hexahedron & 1 & prism -- prism & 2\\
hexahedron -- prism & 1 & prism -- tetrahedron & 16\\
hexahedron -- pyramid & 8 & pyramid -- pyramid & 66\\
prism -- prism & 8 & pyramid -- tetrahedron & 120\\
prism -- pyramid & 12 & tetrahedron -- tetrahedron & 95\\
pyramid -- pyramid & 11 &  & \\
\bottomrule
\end{tabular}

\end{table}

The quantities \eqref{eq:dgrad}, \eqref{eq:dS} and \eqref{eq:dF} are reported for $N\le 2$, the first one for $k\in\{1,2,3\}$ and
evaluated in 40 random points of each element, the second one as the largest value over the three pairs of indices $j<k$ in the
place of the pair $1,2$, and the third one for $j\in\{1,2,3\}$. Table~\ref{tab:compatible3d} contains the results for the DG space of Table~\ref{tab:spaces3d}, chosen element by
element, with $n=n_{\min}$ of \eqref{eq:nmin} and with $n=n_{\min}+3$ Gauss points per direction, and for the variant of
Remark~\ref{rem:points3d}. The physical gradient is reproduced, and the discrete Schwarz theorem and free-stream preservation
hold up to rounding errors on all meshes, for straight and for curved elements; the contributions of the individual elements to
$\delta_S$ are of the order of $0.1$, those to $\delta_F$ lie between $0.02$ and $0.07$, and the primary part of
\eqref{eq:freestream} is at most $1.5\cdot10^{-14}$ relative to the largest $|G_{csk}|$.

\begin{table}[htbp]
\centering
\caption{Three space dimensions, DG space of Table~\ref{tab:spaces3d}, chosen element by element, on the meshes E to I with
straight ($M=1$) and with curved isoparametric elements ($M=N+1$): numbers $N_W^{\textnormal{glob}}$ of degrees of freedom of
the continuous space and $N_U^{\textnormal{glob}}$ of DG functions per Cartesian component, error $\delta_\nabla$ of the reproduced
gradient for $n=n_{\min}$ and defect $\delta_S$ of the discrete Schwarz theorem for $n=n_{\min}$ and for $n=n_{\min}+3$ Gauss points
per direction, and with the values in the quadrature points as DG degrees of freedom, see Remark~\ref{rem:points3d}. Last
column: free-stream defect $\delta_F$ \eqref{eq:dF} for $n=n_{\min}$.}\label{tab:compatible3d}
\setlength{\tabcolsep}{4.5pt}
\begin{tabular}{cccrrccccc}
\toprule
 & & & & & & \multicolumn{2}{c}{$\delta_S$, DG space of Table~\ref{tab:spaces3d}} & $\delta_S$, values in the & \\
\cmidrule(lr){7-8}
mesh & $M$ & $N$ & $N_W^{\textnormal{glob}}$ & $N_U^{\textnormal{glob}}$ & $\delta_\nabla$ & $n=n_{\min}$ & $n=n_{\min}+3$ & quadrature points & $\delta_F$\\
\midrule
E & $1$ & 0 & 64 & 729 & $1.8\cdot 10^{-15}$ & $8.3\cdot 10^{-17}$ & $1.2\cdot 10^{-16}$ & $4.9\cdot 10^{-17}$ & $7.3\cdot 10^{-17}$\\
 & $1$ & 1 & 343 & 1728 & $1.7\cdot 10^{-15}$ & $4.0\cdot 10^{-16}$ & $3.9\cdot 10^{-16}$ & $1.7\cdot 10^{-16}$ & $8.3\cdot 10^{-17}$\\
 & $1$ & 2 & 1000 & 3375 & $1.8\cdot 10^{-15}$ & $1.0\cdot 10^{-15}$ & $1.3\cdot 10^{-15}$ & $9.3\cdot 10^{-16}$ & $6.1\cdot 10^{-16}$\\
 & $N+1$ & 1 & 343 & 5832 & $3.6\cdot 10^{-15}$ & $3.2\cdot 10^{-16}$ & $5.7\cdot 10^{-16}$ & $1.7\cdot 10^{-16}$ & $1.7\cdot 10^{-16}$\\
 & $N+1$ & 2 & 1000 & 19683 & $3.1\cdot 10^{-14}$ & $7.5\cdot 10^{-15}$ & $7.2\cdot 10^{-15}$ & $8.0\cdot 10^{-15}$ & $1.8\cdot 10^{-15}$\\
F & $1$ & 0 & 64 & 486 & $3.0\cdot 10^{-15}$ & $1.0\cdot 10^{-16}$ & $1.4\cdot 10^{-16}$ & $6.2\cdot 10^{-17}$ & $6.9\cdot 10^{-17}$\\
 & $1$ & 1 & 343 & 1296 & $2.3\cdot 10^{-15}$ & $4.4\cdot 10^{-16}$ & $4.0\cdot 10^{-16}$ & $2.2\cdot 10^{-16}$ & $9.2\cdot 10^{-17}$\\
 & $1$ & 2 & 1000 & 2700 & $3.0\cdot 10^{-15}$ & $7.5\cdot 10^{-16}$ & $8.5\cdot 10^{-16}$ & $7.3\cdot 10^{-16}$ & $3.5\cdot 10^{-16}$\\
 & $N+1$ & 1 & 343 & 4860 & $5.5\cdot 10^{-15}$ & $6.7\cdot 10^{-16}$ & $8.0\cdot 10^{-16}$ & $1.9\cdot 10^{-16}$ & $1.3\cdot 10^{-16}$\\
 & $N+1$ & 2 & 1000 & 17496 & $5.1\cdot 10^{-14}$ & $3.5\cdot 10^{-15}$ & $3.2\cdot 10^{-15}$ & $3.3\cdot 10^{-15}$ & $8.6\cdot 10^{-16}$\\
G & $1$ & 0 & 91 & 648 & $2.6\cdot 10^{-15}$ & $9.5\cdot 10^{-17}$ & $1.7\cdot 10^{-16}$ & $5.6\cdot 10^{-17}$ & $4.9\cdot 10^{-17}$\\
 & $1$ & 1 & 559 & 2916 & $2.7\cdot 10^{-15}$ & $1.8\cdot 10^{-16}$ & $3.5\cdot 10^{-16}$ & $1.1\cdot 10^{-16}$ & $6.9\cdot 10^{-17}$\\
 & $1$ & 2 & 1729 & 7776 & $3.5\cdot 10^{-15}$ & $3.6\cdot 10^{-16}$ & $4.6\cdot 10^{-16}$ & $3.5\cdot 10^{-16}$ & $6.7\cdot 10^{-17}$\\
 & $N+1$ & 1 & 559 & 16200 & $6.7\cdot 10^{-15}$ & $3.3\cdot 10^{-16}$ & $5.8\cdot 10^{-16}$ & $1.7\cdot 10^{-16}$ & $1.0\cdot 10^{-16}$\\
 & $N+1$ & 2 & 1729 & 72576 & $3.8\cdot 10^{-14}$ & $1.1\cdot 10^{-15}$ & $1.1\cdot 10^{-15}$ & $1.2\cdot 10^{-15}$ & $2.8\cdot 10^{-16}$\\
H & $1$ & 0 & 91 & 324 & $2.7\cdot 10^{-15}$ & $9.7\cdot 10^{-17}$ & $1.5\cdot 10^{-16}$ & $8.3\cdot 10^{-17}$ & $5.7\cdot 10^{-17}$\\
 & $1$ & 1 & 559 & 1296 & $3.1\cdot 10^{-15}$ & $1.5\cdot 10^{-16}$ & $2.5\cdot 10^{-16}$ & $1.4\cdot 10^{-16}$ & $3.8\cdot 10^{-17}$\\
 & $1$ & 2 & 1729 & 3240 & $3.9\cdot 10^{-15}$ & $3.2\cdot 10^{-16}$ & $5.7\cdot 10^{-16}$ & $2.8\cdot 10^{-16}$ & $6.0\cdot 10^{-17}$\\
 & $N+1$ & 1 & 559 & 6480 & $6.0\cdot 10^{-15}$ & $2.5\cdot 10^{-16}$ & $3.1\cdot 10^{-16}$ & $1.4\cdot 10^{-16}$ & $6.2\cdot 10^{-17}$\\
 & $N+1$ & 2 & 1729 & 27216 & $4.8\cdot 10^{-14}$ & $6.5\cdot 10^{-16}$ & $8.2\cdot 10^{-16}$ & $6.9\cdot 10^{-16}$ & $1.9\cdot 10^{-16}$\\
I & $1$ & 0 & 82 & 531 & $3.1\cdot 10^{-15}$ & $1.3\cdot 10^{-16}$ & $1.4\cdot 10^{-16}$ & $9.0\cdot 10^{-17}$ & $5.2\cdot 10^{-17}$\\
 & $1$ & 1 & 487 & 1974 & $2.6\cdot 10^{-15}$ & $3.5\cdot 10^{-16}$ & $3.7\cdot 10^{-16}$ & $2.1\cdot 10^{-16}$ & $7.6\cdot 10^{-17}$\\
 & $1$ & 2 & 1486 & 4899 & $3.9\cdot 10^{-15}$ & $9.0\cdot 10^{-16}$ & $1.3\cdot 10^{-15}$ & $8.3\cdot 10^{-16}$ & $6.2\cdot 10^{-16}$\\
 & $N+1$ & 1 & 487 & 9828 & $7.9\cdot 10^{-15}$ & $3.3\cdot 10^{-16}$ & $6.2\cdot 10^{-16}$ & $1.9\cdot 10^{-16}$ & $1.2\cdot 10^{-16}$\\
 & $N+1$ & 2 & 1486 & 41859 & $5.0\cdot 10^{-14}$ & $6.8\cdot 10^{-15}$ & $6.7\cdot 10^{-15}$ & $6.8\cdot 10^{-15}$ & $1.6\cdot 10^{-15}$\\
\bottomrule
\end{tabular}

\end{table}

Table~\ref{tab:noncompatible3d} contains three modifications which violate the assumptions of Theorem~\ref{thm:schwarz3d}. The
first two are the spaces of Section~\ref{sec:noncompatible}, the polynomials of \eqref{eq:R3} which are not divided by $d$ and
the space of the straight element used on the curved elements; they are computed with $n=n_{\min}+3$, since with as many
quadrature points as DG functions every space reproduces the values of the gradient in the quadrature points. The third one is the
variant of Remark~\ref{rem:points3d} with one Gauss point per direction less than (Q2$'$) requires. On straight hexahedra and
prisms the polynomials which are not divided by $d$ lead to a defect between $2.5\cdot10^{-7}$ and $7.8\cdot10^{-7}$:
Proposition~\ref{prop:straightquad} has no counterpart there, because $d$ has the degree two in at least one of the coordinates.
On the straight pyramids of mesh G the defect is at the level of the rounding errors. Here the argument of
Proposition~\ref{prop:straightquad} applies, with the Gauss-Legendre formula with $N+2$ points in $\eta_1$ and in $\eta_2$ and the
Gauss-Jacobi formula with $N+1$ points for the weight $(1-\eta_3)^2$ in $\eta_3$, because $d$ has at most the degree one in $\eta_1$
and in $\eta_2$ and does not depend on $\eta_3$. On straight tetrahedra $d$ is constant. On the curved meshes
this defect decreases rapidly with $N$, because polynomials of the high degrees of Table~\ref{tab:spaces3d} approximate the
gradient well, and for $N=2$ on mesh E it is close to the rounding level. The space of the straight element leads to a defect
between $7.4\cdot10^{-7}$ and $5.1\cdot10^{-4}$ on the curved meshes. With one Gauss point less the defect of the variant of
Remark~\ref{rem:points3d} lies between $9.0\cdot10^{-5}$ and $1.1\cdot10^{-1}$, except for $N=0$ on the straight pyramids and
tetrahedra.

\begin{table}[htbp]
\centering
\caption{Three space dimensions, modifications which violate the assumptions of Theorem~\ref{thm:schwarz3d}: polynomials of
\eqref{eq:R3} which are not divided by $d$, and space of the straight element used on the curved elements, both with
$n=n_{\min}+3$; values in the quadrature points with one Gauss point per direction less than (Q2$'$) requires. Error
$\delta_\nabla$ of the gradient and defect $\delta_S$ of the discrete Schwarz theorem.}\label{tab:noncompatible3d}
\setlength{\tabcolsep}{4.5pt}
\begin{tabular}{cccccccc}
\toprule
 & & & \multicolumn{2}{c}{not divided by $d$} & \multicolumn{2}{c}{space of the straight element} & one point less\\
\cmidrule(lr){4-5}\cmidrule(lr){6-7}\cmidrule(l){8-8}
mesh & $M$ & $N$ & $\delta_\nabla$ & $\delta_S$ & $\delta_\nabla$ & $\delta_S$ & $\delta_S$\\
\midrule
E & $1$ & 0 & $7.0\cdot 10^{-3\phantom{0}}$ & $2.5\cdot 10^{-7\phantom{0}}$ & -- & -- & $7.0\cdot 10^{-3\phantom{0}}$\\
 & $1$ & 1 & $4.1\cdot 10^{-3\phantom{0}}$ & $3.9\cdot 10^{-7\phantom{0}}$ & -- & -- & $1.8\cdot 10^{-2\phantom{0}}$\\
 & $1$ & 2 & $3.4\cdot 10^{-3\phantom{0}}$ & $4.6\cdot 10^{-7\phantom{0}}$ & -- & -- & $2.4\cdot 10^{-2\phantom{0}}$\\
 & $N+1$ & 1 & $8.5\cdot 10^{-5\phantom{0}}$ & $5.4\cdot 10^{-11}$ & $3.0\cdot 10^{-3}$ & $7.4\cdot 10^{-7}$ & $2.0\cdot 10^{-2\phantom{0}}$\\
 & $N+1$ & 2 & $7.4\cdot 10^{-7\phantom{0}}$ & $2.8\cdot 10^{-14}$ & $4.0\cdot 10^{-3}$ & $3.0\cdot 10^{-6}$ & $3.0\cdot 10^{-4\phantom{0}}$\\
F & $1$ & 0 & $6.6\cdot 10^{-2\phantom{0}}$ & $5.9\cdot 10^{-7\phantom{0}}$ & -- & -- & $8.9\cdot 10^{-2\phantom{0}}$\\
 & $1$ & 1 & $3.1\cdot 10^{-2\phantom{0}}$ & $6.6\cdot 10^{-7\phantom{0}}$ & -- & -- & $7.0\cdot 10^{-2\phantom{0}}$\\
 & $1$ & 2 & $2.7\cdot 10^{-2\phantom{0}}$ & $7.8\cdot 10^{-7\phantom{0}}$ & -- & -- & $1.1\cdot 10^{-1\phantom{0}}$\\
 & $N+1$ & 1 & $4.7\cdot 10^{-4\phantom{0}}$ & $7.5\cdot 10^{-10}$ & $2.5\cdot 10^{-2}$ & $2.4\cdot 10^{-5}$ & $7.8\cdot 10^{-2\phantom{0}}$\\
 & $N+1$ & 2 & $6.5\cdot 10^{-6\phantom{0}}$ & $5.1\cdot 10^{-12}$ & $2.3\cdot 10^{-2}$ & $4.5\cdot 10^{-5}$ & $4.5\cdot 10^{-4\phantom{0}}$\\
G & $1$ & 0 & $6.2\cdot 10^{-2\phantom{0}}$ & $1.5\cdot 10^{-16}$ & -- & -- & $6.9\cdot 10^{-17}$\\
 & $1$ & 1 & $3.1\cdot 10^{-2\phantom{0}}$ & $3.7\cdot 10^{-16}$ & -- & -- & $2.9\cdot 10^{-2\phantom{0}}$\\
 & $1$ & 2 & $1.9\cdot 10^{-2\phantom{0}}$ & $6.6\cdot 10^{-16}$ & -- & -- & $2.9\cdot 10^{-2\phantom{0}}$\\
 & $N+1$ & 1 & $1.3\cdot 10^{-3\phantom{0}}$ & $1.3\cdot 10^{-9\phantom{0}}$ & $7.3\cdot 10^{-2}$ & $3.4\cdot 10^{-5}$ & $3.2\cdot 10^{-2\phantom{0}}$\\
 & $N+1$ & 2 & $2.0\cdot 10^{-5\phantom{0}}$ & $8.5\cdot 10^{-13}$ & $8.0\cdot 10^{-2}$ & $3.9\cdot 10^{-5}$ & $1.0\cdot 10^{-4\phantom{0}}$\\
H & $1$ & 0 & $2.4\cdot 10^{-15}$ & $1.4\cdot 10^{-16}$ & -- & -- & $9.4\cdot 10^{-17}$\\
 & $1$ & 1 & $2.1\cdot 10^{-15}$ & $3.6\cdot 10^{-16}$ & -- & -- & $3.0\cdot 10^{-2\phantom{0}}$\\
 & $1$ & 2 & $2.7\cdot 10^{-15}$ & $8.9\cdot 10^{-16}$ & -- & -- & $3.1\cdot 10^{-2\phantom{0}}$\\
 & $N+1$ & 1 & $3.6\cdot 10^{-4\phantom{0}}$ & $1.6\cdot 10^{-9\phantom{0}}$ & $7.7\cdot 10^{-2}$ & $5.0\cdot 10^{-4}$ & $3.4\cdot 10^{-2\phantom{0}}$\\
 & $N+1$ & 2 & $3.2\cdot 10^{-5\phantom{0}}$ & $4.4\cdot 10^{-11}$ & $8.5\cdot 10^{-2}$ & $4.1\cdot 10^{-4}$ & $9.0\cdot 10^{-5\phantom{0}}$\\
I & $1$ & 0 & $6.2\cdot 10^{-2\phantom{0}}$ & $2.5\cdot 10^{-7\phantom{0}}$ & -- & -- & $6.4\cdot 10^{-2\phantom{0}}$\\
 & $1$ & 1 & $3.1\cdot 10^{-2\phantom{0}}$ & $6.3\cdot 10^{-7\phantom{0}}$ & -- & -- & $5.1\cdot 10^{-2\phantom{0}}$\\
 & $1$ & 2 & $2.3\cdot 10^{-2\phantom{0}}$ & $6.3\cdot 10^{-7\phantom{0}}$ & -- & -- & $7.8\cdot 10^{-2\phantom{0}}$\\
 & $N+1$ & 1 & $4.5\cdot 10^{-4\phantom{0}}$ & $1.4\cdot 10^{-9\phantom{0}}$ & $8.6\cdot 10^{-2}$ & $5.1\cdot 10^{-4}$ & $5.6\cdot 10^{-2\phantom{0}}$\\
 & $N+1$ & 2 & $1.7\cdot 10^{-5\phantom{0}}$ & $1.1\cdot 10^{-11}$ & $8.5\cdot 10^{-2}$ & $4.8\cdot 10^{-4}$ & $3.2\cdot 10^{-4\phantom{0}}$\\
\bottomrule
\end{tabular}

\end{table}

\FloatBarrier

\bibliographystyle{elsarticle-num}
\bibliography{./biblio}

\end{document}